\documentclass[11pt,reqno]{amsart}

\usepackage[T1]{fontenc}
\usepackage{lmodern}
\usepackage{amsmath,amssymb,amscd,mathtools}
\usepackage{microtype}
\microtypesetup{expansion=false}
\usepackage{needspace}
\usepackage{enumitem}
\usepackage{array}
\usepackage{xcolor}
\usepackage[colorlinks=true,linkcolor=blue!55!black,citecolor=blue!55!black,
  urlcolor=blue!55!black]{hyperref}
\hypersetup{
  pdftitle={The cost of killing a degree-three cohomology class of a finite abelian group},
  pdfauthor={BaiXun Deng},
  pdfsubject={Least kernel orders of finite extensions killing one degree-three cohomology class},
  pdfkeywords={group cohomology, finite extension, inflation, finite abelian group, Koszul complex, anomaly resolution}
}

\numberwithin{equation}{section}

\newtheorem{theorem}[equation]{Theorem}
\newtheorem{proposition}[equation]{Proposition}
\newtheorem{lemma}[equation]{Lemma}
\newtheorem{corollary}[equation]{Corollary}
\theoremstyle{definition}
\newtheorem{definition}[equation]{Definition}
\newtheorem{example}[equation]{Example}
\theoremstyle{remark}
\newtheorem{remark}[equation]{Remark}

\newcommand{\T}{\mathbb T}
\newcommand{\C}{\mathbb C}
\newcommand{\Z}{\mathbb Z}
\newcommand{\F}{\mathbb F}
\newcommand{\im}{\operatorname{im}}
\newcommand{\res}{\operatorname{res}}
\newcommand{\cor}{\operatorname{cor}}
\newcommand{\Aut}{\operatorname{Aut}}
\newcommand{\Hom}{\operatorname{Hom}}
\newcommand{\Hol}{\operatorname{Hol}}
\newcommand{\Prim}{\operatorname{Prim}}
\newcommand{\Stab}{\operatorname{Stab}}
\newcommand{\crk}{\operatorname{crk}}
\newcommand{\Ann}{\operatorname{Ann}}

\newcommand{\ord}{\operatorname{ord}}
\newcommand{\Out}{\operatorname{Out}}
\newcommand{\Kos}{\operatorname{Kos}}
\newcommand{\SymBil}{\operatorname{SymBil}}
\newcommand{\alt}{\operatorname{alt}}
\newcommand{\sh}{\operatorname{sh}}
\newcommand{\pr}{\operatorname{pr}}
\newcommand{\VecCat}{\operatorname{Vec}}
\newcommand{\efin}{e_{\mathrm{fin}}}
\newcommand{\eab}{e_{\mathrm{ab}}}
\newcommand{\ecent}{e_{\mathrm{cent}}}
\newcommand{\etw}{e_{\mathrm{tw}}}
\newcommand{\ee}{\mathbf e}
\title[Killing a degree-three class of a finite abelian group]
{The cost of killing a degree-three cohomology class of a finite abelian group}
\author{BaiXun Deng}
\address{Independent researcher}
\email{\href{mailto:Riemann_rein@outlook.com}{\nolinkurl{Riemann_rein@outlook.com}}}
\begin{document}
\raggedbottom
\emergencystretch=3em
\begin{abstract}
We study the least kernel order of a finite extension that kills
\(\alpha\in H^3(G,\mathbb R/\mathbb Z)\) under inflation. For finite
abelian \(G\), the central-kernel cost is the Koszul index. The
restriction index, the least index of a subgroup on which \(\alpha\)
vanishes, is a lower bound for the cost over arbitrary kernels, and every
class attains it exactly when \(\Lambda^3G\) has squarefree exponent. We
prove that the cost over arbitrary finite kernels equals the Koszul index
for every class on every finite abelian group whose Sylow subgroups have
rank at most three. Consequently, on \((\mathbb Z/p^k)^3\) the largest
ratio of the cost to the restriction index is
\(p^{\lfloor(2k-1)/3\rfloor}\), except for \((p,k)=(2,3)\), where it is
\(4\); in particular this ratio is unbounded for each fixed prime. The
proof uses character twists of simple blocks to turn a cover with a smaller
kernel into a finite quotient of an augmentation ideal that is small
although a cohomological invariant of it is large. Such quotients are
excluded, for every prime, by counting the \(p\)-adic layers of cyclic
modules annihilated by a norm polynomial.
\end{abstract}
\maketitle
\setcounter{tocdepth}{1}
\tableofcontents

\newtheorem{mainthm}{Theorem}
\renewcommand{\themainthm}{\Alph{mainthm}}

\section{Introduction}
\label{intro:section}

\subsection{The question}

Let \(G\) be a finite group and \(\alpha\in H^3(G,\T)\), where
\(\T=\mathbb R/\Z\) has the trivial action. A surjection
\(\rho:E\twoheadrightarrow G\) of finite groups \emph{kills} \(\alpha\) if
\(\rho^*\alpha=0\). We study the least kernel order
\[
 \efin(G,\alpha)=\min_{\rho^*\alpha=0}|\ker\rho|,
\]
and the analogous minima \(\eab(G,\alpha)\) and \(\ecent(G,\alpha)\) over
covers with abelian, respectively central, kernel. We put
\(\ecent(G,\alpha)=+\infty\) if no central cover kills \(\alpha\).

Finite covers with abelian kernel exist for every class. For \(H^3(G,\T)\),
the existence of finite killing covers
goes back to Jones's work on group actions on the hyperfinite factor
\cite[Lemma~7.1.2]{JonesMemoir} (see
\cite[Proposition~3]{EvansGannonReconstruction}). Opolka showed that an
extension with abelian kernel kills a whole cohomology group
\cite{OpolkaExtensions1993,OpolkaExtensionsII1994}. D\'ecoppet gave a proof
through a free presentation, for torsion and twisted coefficients
\cite[Lemma~4.2.3]{Decoppet}; an expository account for arbitrary
coefficients is given in \cite{DeLazzerMeunier}.

In mathematical physics, \(\alpha\) is the 't~Hooft anomaly of a
\(G\)-symmetry in \(1+1\) dimensions. Killing it by an extension is the
symmetry-extension mechanism of Wang, Wen and Witten
\cite[\S5.1]{WangWenWitten}: the symmetry lifts to a non-anomalous
symmetry of \(E\), with gauge group \(K=\ker\rho\).
Tachikawa's construction kills \(\alpha\) by an extension with a finite
abelian kernel of order \(|\Omega|^{(|G|-1)^2}\), on which \(G\) acts in
general nontrivially; here \(\Omega\le\T\) is the subgroup generated by the
values of a normalized representing cocycle with values in \(\mathbb Q/\Z\)
\cite[\S2.7]{Tachikawa}. Robbins, Sharpe and
Vandermeulen refine this construction
\cite[\S4.4]{RobbinsSharpeVandermeulen} and work out examples
\cite[\S5]{RobbinsSharpeVandermeulen}. Vandermeulen asks for the least
\(|K|\) in the formulation where an anomaly in spacetime dimension \(d\) is
resolved by a finite abelian group \(K\), a class \(\mathfrak c\in H^2(G,K)\)
and \(B\in H^{d-1}(G,\widehat K)\) with \(\mathfrak c\smile B=\alpha\)
\cite[\S1.4 and footnote~5]{VandermeulenPerspectives}. Wang and You ask, in
every dimension, whether some extension \(\widetilde G\) of \(G\) trivializes
a given anomaly and, if so, what the minimal \(\widetilde G\) is
\cite[\S IV.D.2]{WangYou}. For fermionic anomalies in \(3+1\)
dimensions, Debray, Ye and Yu measure a trivializing cover \(E\to G\) by
\(|E|/|G|\) and leave its minimality open
\cite[Disclaimer~1.7, Remark~3.4 and Appendix~F]{DebrayYeYuBuild}; see also
\cite[\S3.3, Table~2]{DebrayYuYeGapped} and, for Weyl fermions with a
discrete abelian symmetry, \cite{WanWangFermionic}.

\subsection{The categorical lower bound}

We compare the cost with the \emph{restriction index}
\(\crk(G,\alpha)\), the least index of a subgroup on which \(\alpha\)
restricts to zero. Here and below, module categories are understood to be
finite semisimple. By Ostrik's classification, the indecomposable module
categories over \(\VecCat_G^{\alpha}\) are attached to subgroups \(H\) on
which \(\alpha\) restricts to zero, together with a trivialization, and the
one attached to \(H\) has rank \([G:H]\)
\cite[Example~2.1]{OstrikDouble}, \cite[Example~2.8]{Naidu}. So
\(\crk(G,\alpha)\) is the least rank of an indecomposable module category
over \(\VecCat_G^\alpha\); physically, it is the least number of vacua of a
gapped phase with \(G\)-symmetry and anomaly \(\alpha\)
\cite[Theorem~3]{ThorngrenWang}. Every killing cover respects this
categorical bound. More precisely, if \(\rho:E\to G\) kills \(\alpha\) and
\(\tau\) is a completion, then \(|\ker\rho|=\sum_j[G:L_j]d_j^2\), where \(G\)
permutes the simple blocks of the twisted group algebra of the kernel
defined by \(\tau\), the \(d_j\) are the degrees of representatives of the
orbits, and every stabilizer \(L_j\) kills \(\alpha\); in particular
\(\crk(G,\alpha)\le\efin(G,\alpha)\) for every finite group \(G\)
(Theorem~\ref{main:weighted-compression}).

The vanishing on the stabilizers is the subgroup condition of Ostrik's
classification. The size identity also records the orbit sizes and block
degrees of the given completion. In the same language,
\(\efin\) is the least dimension ratio of a surjective tensor functor onto
\(\VecCat_G^\alpha\) from an untwisted pointed fusion category
(Remark~\ref{block:categorical}), so the question compares two invariants of
\(\VecCat_G^\alpha\).

When equality holds, the cover is rigid: its kernel is abelian and it is a
\emph{twisted row completion}, in which \(\alpha\) is the cup product of a
crossed homomorphism into the dual of the kernel with the extension class
(Proposition~\ref{ab:rigidity}). We ask when this lower bound is attained and how large the gap can be.

\subsection{Central covers and the Koszul index}

From now on \(G\) is finite abelian. For \(H\le G\) with quotient
\(\pi:G\to Q=G/H\), cup product with \(\pi\) gives the \emph{cup map}
\(c_H:H^2(G,\widehat Q)\to H^3(G,\T)\), and every class in its image is
killed by a central extension of \(G\) by \(\widehat Q\). Let
\(\kappa_H:\Lambda^3G\to\Lambda^2G\otimes Q\) be the Koszul map
\(x\wedge y\wedge w\mapsto(y\wedge w)\otimes\pi x-(x\wedge w)\otimes\pi y
+(x\wedge y)\otimes\pi w\), and \(\alt\alpha:\Lambda^3G\to\T\) the
alternating trilinear form of \(\alpha\). The image of \(c_H\) consists
exactly of the classes that vanish on \(H\) and whose alternating form
vanishes on \(\ker\kappa_H\) (Theorem~\ref{ab:image}), and the quotient
\(\ker\res_H/\im c_H\) is dual to a Koszul homology group. The \emph{Koszul index} \(\Kos(G,\alpha)\) is the least
\([G:H]\) with \(\alpha\in\im c_H\).

\begin{mainthm}[Central covers]
\label{intro:A}
Let \(G\) be a finite abelian group and \(\alpha\in H^3(G,\T)\).
\begin{enumerate}[label=\textup{(\roman*)}]
\item \(\crk(G,\alpha)\le\efin(G,\alpha)\le\eab(G,\alpha)\le
 \ecent(G,\alpha)=\Kos(G,\alpha)\). Every class killed by a central cover
 with kernel \(K\) lies in \(\im c_H\) for a subgroup \(H\) with
 \([G:H]\le|K|\), and a central cover of least kernel order is isomorphic to
 a cup extension \(\widehat{G/H}\times_uG\).
\item A cover that kills \(\alpha\) with a kernel \(K\) of order less than
 \(\Kos(G,\alpha)\) induces a nontrivial homomorphism \(G\to\Out(K)\).
\item If the Sylow subgroups of \(G\) have rank at most three, then
 \(\Kos(G,\alpha)=\min\{[G:H]:\res_H\alpha=0,\ \exp(G/H)\,\alpha=0\}\). On
 \((\Z/p^k)^3\) the largest value of \(\Kos/\crk\) is
 \(p^{\lfloor(2k-1)/3\rfloor}\), except for \((p,k)=(2,3)\), where it is
 \(4\); for odd \(p\), \(\crk\) and \(\Kos\) are given there by the Jordan
 invariants of the symmetric part of the class and the order of its
 alternating part.
\end{enumerate}
\end{mainthm}

Part (i) is Corollaries~\ref{abc:ecent} and~\ref{abc:minimal}, part (ii) is
Corollary~\ref{abc:outer}, and part (iii) is
Corollary~\ref{gap:kos-formula} and Theorems~\ref{gap:max}
and~\ref{gap:jordan}. Part (i) answers the question of
\cite[footnote~5]{VandermeulenPerspectives} for \(d=2\), finite abelian
\(G\) and the trivial action of \(G\) on the kernel: in that formulation an
anomaly is resolved by a finite abelian \(K\), a class
\(\mathfrak c\in H^2(G,K)\) and \(B\in H^1(G,\widehat K)\) with
\(\mathfrak c\smile B=\alpha\), and for the trivial action the least \(|K|\)
is \(\Kos(G,\alpha)\) (Remark~\ref{abc:vandermeulen}); moreover, no central
extension has a smaller kernel, including those whose completions involve
the differential \(d_3^{0,2}\) of the Lyndon--Hochschild--Serre spectral
sequence. If \(G\) may act on \(K\), as in Tachikawa's construction, the
least \(|K|\) lies between \(\eab(G,\alpha)\) and \(\Kos(G,\alpha)\), and it
equals \(\Kos(G,\alpha)\) when the Sylow subgroups of \(G\) have rank at most
three (Theorem~\ref{intro:C}). The proof of part~(i)
uses the commutator character \(x\mapsto\tau(x,\cdot\,)-\tau(\cdot\,,x)\) of
a completion. Its restriction to the kernel is an alternating form with
radical \(R\), and the class is a cup product along a quotient of order at
most \(|R|\), because the alternating form of the killed class factors
through the Koszul map.

\subsection{When groups meet the categorical bound}

\begin{mainthm}[Classification]
\label{intro:B}
For a finite abelian group \(G\) the following are equivalent:
\textup{(i)} \(\efin(G,\alpha)=\crk(G,\alpha)\) for every
\(\alpha\in H^3(G,\T)\); \textup{(ii)} \(\Lambda^3G\) has squarefree exponent;
\textup{(iii)} every Sylow subgroup \(G_p\) has at most two invariant
factors of order at least \(p^2\); \textup{(iv)} \(\im c_H\) is the kernel of
restriction to \(H\) for every \(H\le G\). When they hold,
\(\efin=\eab=\ecent=\crk\) for every class, attained by a central extension
of \(G\) by \(\widehat{G/H}\) for any \(H\) of index \(\crk(G,\alpha)\)
killing \(\alpha\). When they fail, some class has
\(\crk(G,\alpha)=p^2<p^3=\efin(G,\alpha)=\eab(G,\alpha)=\ecent(G,\alpha)\).
\end{mainthm}

This is Theorem~\ref{ab:classification}. Thus group
extensions meet the categorical bound for every anomaly exactly when
\(\Lambda^3G\) has squarefree exponent. The smallest group outside this range
is \((\Z/4)^3\). There the class
\([t_{123}]+2[\psi_1\smile\beta\psi_3]+2[\psi_2\smile\beta\psi_2]\), with
\(t_{123}(g,h,l)=g_1h_2l_3/4\) and \(\beta\psi_i\) the carry cocycle of the
\(i\)-th coordinate, vanishes on a subgroup of index \(4\) but costs \(8\)
(Theorem~\ref{ab:converse-class}).

The squarefree range contains all groups of rank at most two. For instance,
Robbins, Sharpe and Vandermeulen consider an
anomaly \(\beta\) on \(\Z/2\times\Z/4=\langle a\rangle\times\langle b\rangle\)
that vanishes on \(\langle b\rangle\); their construction kills it with a
kernel of order four, and they expect an extension with a kernel of order
two reducing to the \(\langle b\rangle\)-orbifold
\cite[\S5.3.2]{RobbinsSharpeVandermeulen}. Theorem~\ref{intro:B} confirms
this: the central extension of \(G\) by \(\widehat{G/\langle b\rangle}\) of
Lemma~\ref{ab:central-rows} kills \(\beta\), and its block stabilizer is
\(\langle b\rangle\). The lower bound \(\crk\le\efin\) also shows
that the single-class extensions of order \(\crk\) in
\cite[Appendix~D]{WangWenWitten} and \cite{RobbinsSharpeVandermeulen} have
least kernel order.

\subsection{Arbitrary kernels}

Outside the squarefree range some classes have cost larger than the
restriction index, and the question becomes whether \(\efin=\Kos\).
In rank at most three the answer is yes.

\begin{mainthm}[Rank three]
\label{intro:C}
Let \(G\) be a finite abelian group whose Sylow subgroups have rank at
most three. Then, for every \(\alpha\in H^3(G,\T)\),
\[
 \efin(G,\alpha)=\eab(G,\alpha)=\ecent(G,\alpha)=\Kos(G,\alpha).
\]
\end{mainthm}

This is Theorem~\ref{urb:rank-three}. With Theorem~\ref{intro:A}(iii) it
gives
\(\efin(G,\alpha)=\min\{[G:H]:\res_H\alpha=0,\ \exp(G/H)\,\alpha=0\}\).
On \((\Z/p^k)^3\) the largest value of \(\efin/\crk\) is therefore
\(p^{\lfloor(2k-1)/3\rfloor}\), except for \((p,k)=(2,3)\), where it is
\(4\), and for odd \(p\) the Jordan formula of Theorem~\ref{gap:jordan}
gives \(\efin\) in closed form (Corollary~\ref{urb:homogeneous}). The
equality \(\eab=\Kos\) is Corollary~\ref{upm:abelian}; its proof does not
use the ring bound of Section~\ref{urb:section}. In rank at least four the
question is open (Section~\ref{ab:open}).

Across primes, \(\efin/\crk\) is already unbounded by
Theorem~\ref{intro:B}. The next result gives unboundedness for every
fixed prime.

\begin{mainthm}[The gap is unbounded]
\label{intro:D}
Let \(p\) be a prime.
\begin{enumerate}[label=\textup{(\roman*)}]
\item The ratio \(\efin/\crk\) is unbounded on the groups
 \((\Z/p^k)^3\), \(k\ge1\). For \(b\ge2\) there is a class \(\alpha_b\) on
 \((\Z/p^{3b-1})^3\) with \(\crk=p^{3b-1}\) and
 \(\efin=\Kos=p^{5b-2}\), so that \(\efin/\crk=p^{2b-1}\).
\item Some class on an abelian \(p\)-group of rank three has
 \(\efin=\eab=\ecent=\Kos=p^2\crk\). For \(p=2\) one can take a class on
 \((\Z/8)^3\) with \(\crk=8\) and \(\efin=32\).
\end{enumerate}
\end{mainthm}

Part (i) is Corollary~\ref{unb:unbounded} with
Corollary~\ref{urb:homogeneous}(iii), and part (ii) is
Corollary~\ref{unb:step-one} and Theorem~\ref{zc:main}. The proof of
Theorem~\ref{zc:main} is direct and does not use Theorem~\ref{intro:C}. On
\((\Z/8)^3\) the ratio \(4\) of (ii) is the largest possible. In
categorical terms, \(\efin\) can thus exceed the least rank of an
indecomposable module category over \(\VecCat_G^\alpha\) by an arbitrarily
large factor.

\subsection{Methods}

The lower bound \(\crk\le\efin\) comes from Wedderburn's formula for the
twisted group algebra of the kernel, combined with the Skolem--Noether
theorem on each block stabilizer. For central kernels we use instead the
commutator character of a completion; this part does not use the block
identity.

For arbitrary kernels we take the determinant of a simple module \(V\) of degree \(d\) of
the twisted kernel algebra: it turns any killing cover into a twisted row
completion of \(d\alpha\) whose crossed homomorphism vanishes on the block
stabilizer of \(V\) (Lemma~\ref{unb:det}). The crossed homomorphism is then
annihilated by norm elements \(N_{p^j}(B)=\sum_{i<p^j}B^i\), and the
cyclotomic factorization \(N_{p^j}(x)=\prod_{i\le j}\Phi_{p^i}(x)\), with the
discrete valuation rings \(\Z_p[\zeta_{p^i}]\), bounds its order
(Lemma~\ref{unb:levels}).

For a twisted row completion, the crossed
homomorphism makes the submodule of the dual of the kernel spanned by the
orbit of \(0\) a commutative nilpotent ring \(R\), and the acting group maps
homomorphically to its circle group \(U(R)\); for a regular orbit this is
the ring of \cite{CDVS,FCC}. The order of the crossed homomorphism is the
least \(n\ge1\) with \(nx=x\varphi\) for one \(\varphi\in R\) and all
\(x\in R\) (Lemma~\ref{tw3:ring}). A truncated logarithm and, for \(p=2\),
a square-zero lemma in the rings \(\Z_2[\zeta_{2^t}]\) show that \(n\)
divides \(\exp U(R)\) when \(U(R)\) has rank at most three
(Theorem~\ref{rr:all}); with the bound \(\exp(R,+)\mid p\exp U(R)\) this
bounds the Koszul index of the class by the order of the kernel
(Theorem~\ref{tw3:main}).
Character twists of the simple blocks refine this argument: the
stabilizers of the twist classes give the bound of Theorem~\ref{upm:twist},
which proves \(\eab=\Kos\) in rank at most three. A cover with kernel order
below \(\Kos\) yields a finite quotient \(R\) of an augmentation ideal for
which \(\mathfrak n(R)\) is bounded below and \(|R|\) is bounded above
(Proposition~\ref{upm:shape}). Section~\ref{urb:section} shows that no
such ring exists: if \(\mathfrak n(R)=p^n\) with \(n\ge a+2\), where
\(p^a\) bounds the exponent of the acting group, then \(|R|\ge p^{3n-5}\)
(Theorem~\ref{urb:ring-bound}). The proof counts the \(p\)-adic layers of
a cyclic module annihilated by a norm polynomial, and then descends along
one cyclic ideal of \(R\). For the class on \((\Z/8)^3\), kernels of order
\(8\) and \(16\) are excluded using affine groups of \(\Z/8\) and \(\Z/16\)
and a central lift of \(4x\) (Section~\ref{zc:section}).

\subsection{Relation to earlier work}

Huang, Liu, Yang and Ye work with explicit normalized three-cocycles on
finite abelian groups; they kill the classes without type-III part by a
cover with abelian total group and kernel of order \(|G|\), and show
that the other classes are never killed by a cover with abelian total group
\cite[Propositions~3.14, 3.15 and~3.17]{HLYYCrelle}; compare
\cite[Theorem~3.2]{AngionoGalindo}. The summands of the
normal form are the type~I, II and~III classes of discrete gauge theory
\cite{deWildPropitius}. The structure of \(H_3\) of an abelian group is due
to Eilenberg and Mac Lane and to Breen
\cite{EilenbergMacLaneII,BreenFunctorial}, and the alternating map is
studied by Davydov and Simmons \cite{DavydovSimmons}. The inflation kernel of
a group extension is described by Huebschmann's crossed pairs
\cite{HuebschmannCrossedPairs} and by the seven-term sequence of Dekimpe,
Hartl and Wauters \cite{DHWSevenTerm}, whose maps Huebschmann identifies with
spectral-sequence maps \cite{HuebschmannExact}; for central kernels,
Theorem~\ref{abc:main} adds that every killed class is a single
cup product along a quotient of order at most \(|K|\). For a finite
coefficient group \(A\) with trivial action and \(\kappa\in H^3(G,A)\), the
least kernel of a cover killing \(\kappa\) determines the order, in the sense
of Ellis and Le \cite{EllisLe}, of the homotopy \(2\)-type with
\(\pi_1=G\), \(\pi_2=A\) and \(k\)-invariant \(\kappa\), and \(\efin\) is
recovered from these fixed-coefficient costs
(Remark~\ref{block:crossed}). For a central kernel
whose completion comes from \(d_2^{1,1}\), Robbins, Sharpe and Vandermeulen
show that the class vanishes on the kernel of the corresponding homomorphism
\cite[(3.1)]{RSVDecomposition}; this is the central case of the
block-stabilizer bound. For abelian \(G\) and a cover with kernel of order
\(\crk(G,\alpha)\), the crossed homomorphism of
Proposition~\ref{ab:rigidity} induces a bijective \(1\)-cocycle from a
quotient of \(G\) onto \(\widehat K\) (Remark~\ref{ab:block-action}), in the
sense of Ben David and Ginosar \cite[Theorem~A]{BenDavidGinosar}; for an
extension of \(Q\) by an abelian group \(A\) of order \(|Q|\), they relate
the bijective classes in \(H^1(Q,\widehat A)\) whose cup product with the
extension class vanishes to non-degenerate classes in degree two. Opolka's abelian lifting index
\cite{OpolkaLifting} is, relative to a free profinite presentation, the
abelian cost \(\eab\), and an upper bound for it is given there. Single-class
extensions with kernel of order \(\crk\) appear in
\cite[Appendix~D]{WangWenWitten} and \cite{RobbinsSharpeVandermeulen}; by
the block identity, no finite extension has a smaller kernel.

\subsection{Organization and conventions}

Section~\ref{prelim:section} fixes conventions and twisted row completions,
and Section~\ref{block:section} proves the block identity and the rigidity at
\(\crk\) for every finite group. Section~\ref{ab:homology} describes
\(H_3\) of a finite abelian group and the image of the cup map, and
Section~\ref{abc:section} proves \(\ecent=\Kos\).
Section~\ref{ab:classif-section} proves Theorem~\ref{intro:B}, and
Section~\ref{zc:section} treats the class on \((\Z/8)^3\).
Section~\ref{gap:section} computes the Koszul index in rank three.
Sections~\ref{arb:section} and~\ref{tw:section} treat arbitrary kernels.
Section~\ref{upm:section} proves the twist-class bound and reduces the
rank-three equality to a bound on ring orders. Section~\ref{urb:section}
proves that bound and Theorem~\ref{intro:C}. Section~\ref{ab:open} states
further questions. We use
normalized inhomogeneous cochains and the conventions of
\cite[Chapters~III and~V]{Brown}.
\section{Costs, cochains and twisted row completions}
\label{prelim:section}

\subsection{Costs}
\label{prelim:costs}

Let \(G\) be a finite group and \(\T=\mathbb R/\Z\) with the trivial
action. A \emph{cover} of \(G\) is a surjection \(\rho:E\twoheadrightarrow G\)
of finite groups; its kernel is \(K=\ker\rho\). The cover \emph{kills}
\(\alpha\in H^3(G,\T)\) if \(\rho^*\alpha=0\). Equivalently, every normalized
representative \(\omega\) of \(\alpha\) has a normalized \(\tau\in C^2(E,\T)\)
with \(D\tau=\rho^*\omega\); such a \(\tau\) is a \emph{completion} of
\(\omega\). We put
\begin{equation}
 \efin(G,\alpha)=\min_{\substack{\rho:E\twoheadrightarrow G\\ \rho^*\alpha=0}}
 |\ker\rho|,
 \label{main:costs}
\end{equation}
and define \(\eab(G,\alpha)\) and \(\ecent(G,\alpha)\) in the same way, with the
minimum taken over covers whose kernel is abelian, respectively central.
If the latter family is empty, we put \(\ecent(G,\alpha)=+\infty\). The
identity cover is allowed, so all three costs equal \(1\) for \(\alpha=0\),
and
\(\efin\le\eab\le\ecent\) by definition. We compare the costs with the
\emph{restriction index}
\begin{equation}
 \crk(G,\alpha)=\min\{[G:H]:H\le G,\ \res_H\alpha=0\}.
 \label{main:restriction-index}
\end{equation}

\subsection{Conventions}
\label{ab:conventions}

We use normalized inhomogeneous cochains and the conventions of
\cite[Chapters~III and~V]{Brown}. Let \(B_*\) be the normalized bar complex:
\(B_n\) is free abelian on the symbols \([g_1|\cdots|g_n]\), a symbol with an
identity entry is zero, and
\[
 \begin{aligned}
 \partial[g_1|\cdots|g_n]&=[g_2|\cdots|g_n]
 +\sum_{i=1}^{n-1}(-1)^i[g_1|\cdots|g_ig_{i+1}|\cdots|g_n]\\
 &\qquad+(-1)^n[g_1|\cdots|g_{n-1}].
 \end{aligned}
\]
For an abelian group \(M\) with trivial action, \(H_n(G,M)\) is the homology
of \(B_*\otimes M\), and \(H_n(G)=H_n(G,\Z)\). The normalized cochains are
\(C^n(G,M)=\Hom(B_n,M)\), with \(D\varphi=\varphi\circ\partial\); in degree
two, \((D\tau)(g,h,l)=\tau(h,l)-\tau(gh,l)+\tau(g,hl)-\tau(g,h)\). We write
\(\langle\varphi,c\rangle\) for the value of a cochain on a chain, and
\(\langle\varphi,c\otimes m\rangle=\varphi(c)(m)\) when \(\varphi\) takes
values in \(\widehat M=\Hom(M,\T)\). When \(G\) is abelian it is written
additively. Coefficients \(\T\) are written additively except in
Section~\ref{block:section}.

\begin{lemma}
\label{ab:duality}
Let \(G\) be finite and let \(M\) be an abelian group with trivial action.
Evaluation induces an isomorphism
\(H^n(G,\widehat M)\cong\Hom(H_n(G,M),\T)\); in particular
\(H^3(G,\T)\cong\Hom(H_3(G),\T)\). For a homomorphism
\(\varphi:A\to B\) of finite abelian groups, the dual map
\(\widehat B\to\widehat A\) has image \(\Ann(\ker\varphi)\) and kernel
\(\Ann(\im\varphi)\).
\end{lemma}

\begin{proof}
We have \(C^n(G,\widehat M)=\Hom(B_n\otimes M,\T)\), compatibly with the
differentials. Since \(\T\) is divisible, \(\Hom(-,\T)\) is exact and
commutes with homology. A character of \(A\) that vanishes on
\(\ker\varphi\) factors through \(\varphi(A)\) and extends to \(B\), again
because \(\T\) is divisible.
\end{proof}

Under this isomorphism, restriction to a subgroup is dual to the map induced
on homology by the inclusion, and inflation is dual to the map induced by the
surjection. For \(n\ge1\) and finitely generated \(M\) the groups \(H_n(G,M)\)
are finite, so annihilators give an inclusion-reversing bijection between
their subgroups and the subgroups of their duals.

\begin{lemma}
\label{ab:sym-cob}
Let \(K\) be a finite abelian group. A symmetric normalized cocycle
\(\zeta\in Z^2(K,\T)\) is a coboundary: \(\zeta=D\nu\) for a normalized
\(\nu\in C^1(K,\T)\).
\end{lemma}

\begin{proof}
The product \((a,k)(b,k')=(a+b+\zeta(k,k'),k+k')\) makes \(\T\times K\) an
abelian group, an extension of \(K\) by \(\T\). It splits because \(\T\) is
divisible. A homomorphic section has the form \(k\mapsto(-\nu(k),k)\) with
\(\nu(0)=0\), and comparing first coordinates in
\((-\nu(k),k)(-\nu(k'),k')=(-\nu(k+k'),k+k')\) gives \(\zeta=D\nu\).
\end{proof}

\begin{lemma}[Reduction to \(p\)-groups]
\label{ab:primary}
Let \(G=\bigoplus_pG_p\) be the primary decomposition of a finite abelian
group, \(\pr_p:G\to G_p\) the projections, and, for
\(\alpha\in H^3(G,\T)\), put \(\alpha_p=\res_{G_p}\alpha\).
\begin{enumerate}[label=\textup{(\roman*)}]
\item \(\alpha=\sum_p\pr_p^*\alpha_p\), and
 \(\alpha\mapsto(\alpha_p)_p\) is an isomorphism
 \(H^3(G,\T)\cong\bigoplus_pH^3(G_p,\T)\).
\item \(\crk(G,\alpha)=\prod_p\crk(G_p,\alpha_p)\).
\item Let \(\rho:E\to G\) kill \(\alpha\), with kernel \(K\), and let \(S\)
 be a Sylow \(p\)-subgroup of \(\rho^{-1}(G_p)\). Then \(\rho(S)=G_p\), the
 kernel \(S\cap K\) of \(\rho|_S\) has order \(|K|_p\), and
 \(\rho|_S:S\to G_p\) kills \(\alpha_p\).
\item For \(e\in\{\efin,\eab,\ecent\}\),
 \(e(G,\alpha)=\prod_pe(G_p,\alpha_p)\). If \(G\) is a \(p\)-group, each
 of these costs is a power of \(p\) and is attained by a cover whose total
 group is a \(p\)-group.
\end{enumerate}
\end{lemma}

\begin{proof}
(i) Write \(X_{(p)}\) for the \(p\)-primary part of a finite abelian group
\(X\). Since \(\cor\circ\res_{G_p}\) is multiplication by \([G:G_p]\), which
is prime to \(p\), restriction is injective on \(H^3(G,\T)_{(p)}\). Since
\(\pr_p\) restricts to the identity of \(G_p\),
\(\res_{G_p}\circ\pr_p^*=\mathrm{id}\); and \(\pr_p^*\) takes values in
\(H^3(G,\T)_{(p)}\), because \(|G_p|\) kills \(H^3(G_p,\T)\). Hence
\(\res_{G_p}\) maps \(H^3(G,\T)_{(p)}\) isomorphically onto \(H^3(G_p,\T)\),
with inverse \(\pr_p^*\), and it kills \(H^3(G,\T)_{(q)}\) for \(q\ne p\).

(ii) A subgroup is \(H=\bigoplus_pH_p\) with \(H_p=H\cap G_p\), and
\([G:H]=\prod_p[G_p:H_p]\). By (i) for \(H\),
\(\res_H\alpha=\sum_p\pr_{H,p}^*\res_{H_p}\alpha_p\) vanishes exactly when
every \(\res_{H_p}\alpha_p\) vanishes, and the \(H_p\) can be chosen
independently.

(iii) We have \(|\rho^{-1}(G_p)|=|G_p||K|\), so \(|S|=|G_p||K|_p\). Since
\(S\cap K\) is a \(p\)-subgroup of \(K\),
\(|\rho(S)|=|S|/|S\cap K|\ge|G_p|\). Hence \(\rho(S)=G_p\) and
\(|S\cap K|=|K|_p\). Finally
\((\rho|_S)^*\alpha_p=\res^E_S\rho^*\alpha=0\).

(iv) If \(\rho_p:E_p\to G_p\) kills \(\alpha_p\) for every \(p\), then
\(\prod_pE_p\to G\) kills \(\alpha\) by (i), and its kernel is
\(\prod_p\ker\rho_p\); a product of abelian or central kernels is abelian or
central. Conversely, part (iii) turns a cover with kernel \(K\) into covers of
the \(G_p\) with kernels of order \(|K|_p\), abelian or central if \(K\) is,
and \(\prod_p|K|_p\le|K|\). If \(G\) is a \(p\)-group and a cover with
kernel \(K\) attains a cost, part (iii) gives a cover of the same kind by a
\(p\)-group with kernel of order \(|K|_p\le|K|\), so \(|K|=|K|_p\).
\end{proof}

\subsection{Twisted row completions}
\label{ab:twisted}

In this subsection \(G\) is any finite group, written multiplicatively. Let
\(K\) be a finite abelian group, written additively, with a left action
\((g,k)\mapsto g\cdot k\) of \(G\) by automorphisms, and let
\(f\in Z^2(G,K)\) be normalized. Put
\[
 E=K\times_fG,\qquad (a,g)(b,h)=(a+g\cdot b+f(g,h),gh),
 \qquad \rho(a,g)=g .
\]
The cocycle identity for \(f\) is associativity, and \(K=\{(a,1)\}\) is
normal, with \((0,g)(a,1)(0,g)^{-1}=(g\cdot a,1)\). Every extension of \(G\)
by an abelian normal subgroup \(K\) has this form: for a normalized section
\(s\), let \(G\) act on \(K\) by conjugation and put
\(f(g,h)=s(g)s(h)s(gh)^{-1}\); then \((a,g)\mapsto as(g)\) is an
isomorphism. For \(\tau\in C^2(E,\T)\) we write \(\tau_K=\tau|_{K\times K}\).

\begin{lemma}[Twisted row completions]
\label{ab:twisted-row}
In this setting the following hold.
\begin{enumerate}[label=\textup{(\roman*)}]
\item Let \(\eta:G\to\widehat K\) satisfy
 \begin{equation}
  \eta(gh)(k)=\eta(h)(k)+\eta(g)(h\cdot k)
  \qquad(g,h\in G,\ k\in K).
  \label{ab:crossed}
 \end{equation}
 Then the cochains
 \(\mathcal L_\eta(g,h,l)=\eta(g)\bigl(f(h,l)\bigr)\) and
 \(C_\eta\bigl((a,g),(b,h)\bigr)=\eta(g)(b)\)
 are normalized, \(DC_\eta=\rho^*\mathcal L_\eta\), and \(\mathcal L_\eta\) is a cocycle.
 Thus \(E\) kills \([\mathcal L_\eta]\); every normalized representative \(\omega\)
 of \([\mathcal L_\eta]\) has the completion \(C_\eta+\rho^*b_0\), where \(b_0\) is
 normalized and \(\omega-\mathcal L_\eta=Db_0\).
\item Conversely, let \(\omega\in Z^3(G,\T)\) and \(\tau\in C^2(E,\T)\) be
 normalized, with \(D\tau=\rho^*\omega\), and assume that \(\tau_K\) is a
 coboundary. Then there are a normalized \(c\in C^1(E,\T)\), a map \(\eta\)
 satisfying \eqref{ab:crossed}, and a normalized \(\tau_0\in C^2(G,\T)\)
 with \(\tau+Dc=\rho^*\tau_0+C_\eta\) and \(\omega=\mathcal L_\eta+D\tau_0\).
\item For \(\chi\in\widehat K\) and
 \(\eta'(g)(k)=\eta(g)(k)+\chi(k)-\chi(g\cdot k)\), the map \(\eta'\)
 satisfies \eqref{ab:crossed} and \(\mathcal L_{\eta'}-\mathcal L_\eta=D(\chi\circ f)\). In
 particular, if \(m\eta(g)(k)=\varphi(k)-\varphi(g\cdot k)\) for some
 \(\varphi\in\widehat K\), an integer \(m\) and all \(g,k\), then
 \(m[\mathcal L_\eta]=0\); and \(\exp(K)\,[\mathcal L_\eta]=0\).
\end{enumerate}
\end{lemma}

\begin{proof}
(i) Taking \(g=h=1\) in \eqref{ab:crossed} gives \(\eta(1)=0\), so
\(\mathcal L_\eta\) and \(C_\eta\) are normalized. For \(x=(a,g)\), \(y=(b,h)\),
\(z=(c,l)\) we have \(xy=(a+g\cdot b+f(g,h),gh)\) and
\(yz=(b+h\cdot c+f(h,l),hl)\), so
\[
 \begin{aligned}
 DC_\eta(x,y,z)
 &=\eta(h)(c)-\eta(gh)(c)+\eta(g)\bigl(b+h\cdot c+f(h,l)\bigr)-\eta(g)(b)\\
 &=\eta(g)\bigl(f(h,l)\bigr)
 \end{aligned}
\]
by \eqref{ab:crossed}. Since \(\rho\) is onto and \(D\rho^*\mathcal L_\eta=DDC_\eta=0\),
\(\mathcal L_\eta\) is a cocycle. The last assertion follows from
\(D(C_\eta+\rho^*b_0)=\rho^*(\mathcal L_\eta+Db_0)\).

(ii) Put \(s(g)=(0,g)\) and identify \(a\in K\) with \((a,1)\), so that
\((a,g)=as(g)\). Write \(\tau_K=D\nu\); then \(\nu\) is normalized, since
\(\nu(1)=D\nu(1,1)=\tau(1,1)=0\). Extend \(\nu\) by zero to a normalized
\(\tilde\nu\in C^1(E,\T)\). The cochain \(\tau_1=\tau-D\tilde\nu\) is
normalized, satisfies \(D\tau_1=\rho^*\omega\), and vanishes on
\(K\times K\). For \(k,k'\in K\) and \(x\in E\), the face
\(D\tau_1(k,k',x)=\omega(1,1,\rho x)=0\) and \(\tau_1(k,k')=0\) give
\(\tau_1(kk',x)=\tau_1(k',x)+\tau_1(k,k'x)\). Put
\(c_1(ks(g))=\tau_1(k,s(g))\), a normalized cochain. The identity at
\((k,k',s(g))\) gives \(\tau_1(k,y)=c_1(ky)-c_1(y)\) for every \(y\in E\).
Hence \(\tau'=\tau_1+Dc_1\) satisfies \(\tau'(k,y)=c_1(k)=0\) for all
\(k\in K\), \(y\in E\), and \(D\tau'=\rho^*\omega\). The faces of this
identity at \((k,x,y)\), \((x,k,y)\) and \((x,y,k)\), \(k\in K\), give
\begin{align}
 \tau'(kx,y)&=\tau'(x,y),
 \label{ab:R1}\\
 \tau'(x,ky)&=\tau'(xk,y)+\tau'(x,k)=\tau'(x,y)+\tau'(x,k),
 \label{ab:R2}\\
 \tau'(xy,k)&=\tau'(y,k)+\tau'(x,yky^{-1});
 \label{ab:R3}
\end{align}
in \eqref{ab:R2} we used \(xk=(xkx^{-1})x\) and \eqref{ab:R1}, and in
\eqref{ab:R3} we used \(yk=(yky^{-1})y\) and \eqref{ab:R2}. These three
identities use only that \(K\) is normal. By \eqref{ab:R2} with \(y\in K\),
\(k\mapsto\tau'(x,k)\) is a homomorphism, and by \eqref{ab:R1} it depends
only on \(\rho x\). Put \(\eta(g)(k)=\tau'(s(g),k)\). Since
\(s(g)s(h)=f(g,h)s(gh)\) and \(s(h)ks(h)^{-1}=h\cdot k\), \eqref{ab:R1} and
\eqref{ab:R3} give \eqref{ab:crossed}, and \eqref{ab:R1}, \eqref{ab:R2} give
\(\tau'(as(g),bs(h))=\tau'(s(g),s(h))+\eta(g)(b)\), that is,
\(\tau'=\rho^*\tau_0+C_\eta\) with \(\tau_0(g,h)=\tau'(s(g),s(h))\). Thus
\(c=c_1-\tilde\nu\) satisfies \(\tau+Dc=\rho^*\tau_0+C_\eta\), and by (i)
\(\rho^*\omega=\rho^*(D\tau_0+\mathcal L_\eta)\); as \(\rho\) is onto,
\(\omega=\mathcal L_\eta+D\tau_0\).

(iii) Adding \(\chi(k)-\chi(h\cdot k)\) to \(\eta(h)(k)\) and
\(\chi(h\cdot k)-\chi(gh\cdot k)\) to \(\eta(g)(h\cdot k)\) adds
\(\chi(k)-\chi(gh\cdot k)\) to their sum \(\eta(gh)(k)\), so \(\eta'\)
satisfies \eqref{ab:crossed}. By the cocycle identity
\(g\cdot f(h,l)=f(gh,l)-f(g,hl)+f(g,h)\),
\(\mathcal L_{\eta'}(g,h,l)-\mathcal L_\eta(g,h,l)=\chi(f(h,l))-\chi(g\cdot f(h,l))
=D(\chi\circ f)(g,h,l)\). If \(m\eta\) has the stated form, then \(m\eta\)
is the modification of the zero map by \(\chi=\varphi\), so
\(m\mathcal L_\eta=\mathcal L_{m\eta}=\mathcal L_0+D(\varphi\circ f)=D(\varphi\circ f)\), because
\(\mathcal L_\eta\) is additive in \(\eta\). Finally \(\exp(K)\,\eta=0\).
\end{proof}

Let \(G\) act on \(\widehat K\) by \((g\cdot\chi)(k)=\chi(g^{-1}\cdot k)\).
Then \eqref{ab:crossed} says that \(\lambda(g)=g\cdot\eta(g)\) is a crossed
homomorphism, \(\lambda(gh)=\lambda(g)+g\cdot\lambda(h)\), and
\(\mathcal L_\eta(g,h,l)=\lambda(g)\bigl(g\cdot f(h,l)\bigr)\) is the cup product of
\(\lambda\in Z^1(G,\widehat K)\) and \(f\) through the evaluation pairing.
Part (iii) says that \(\eta\mapsto\eta'\) is
\(\lambda\mapsto\lambda+(g\mapsto g\cdot\chi-\chi)\), so \([\mathcal L_\eta]\)
depends only on the class of \(\lambda\) in \(H^1(G,\widehat K)\), and
\(\ord[\mathcal L_\eta]\) divides the order of \([\lambda]\). In spectral-sequence
terms \([\mathcal L_\eta]\) is, up to sign, the image of \([\lambda]\) under the
differential \(d_2^{1,1}\) of the Lyndon--Hochschild--Serre spectral sequence
of \(K\to E\to G\); compare \cite[\S7]{DHWSevenTerm}. We call the covers
\(K\times_fG\) with \(\eta\) as in (i) \emph{twisted row completions}; for
the trivial action \eqref{ab:crossed} says that \(\eta\) is a homomorphism.

\subsection{The cup map}
\label{ab:cupmap}

\begin{definition}
\label{ab:cup-map}
Let \(G\) be finite abelian, \(H\le G\) and \(Q=G/H\), and let
\(\pi:G\to Q\) and \(i:H\to G\) be the projection and the inclusion. For
\(u\in C^n(G,\widehat Q)\) put
\((\pi\smile u)(g_0,g_1,\ldots,g_n)=u(g_1,\ldots,g_n)(\pi g_0)\).
The \emph{cup map} of \(H\) is
\[
 c_H:H^2(G,\widehat Q)\longrightarrow H^3(G,\T),\qquad
 [u]\longmapsto[\pi\smile u].
\]
\end{definition}

The cup map is well defined because \(D(\pi\smile u)=-\pi\smile Du\): in
\(D(\pi\smile u)(g_0,\ldots,g_{n+1})\) the first two faces combine, by
additivity of \(\pi\), to \(-u(g_2,\ldots,g_{n+1})(\pi g_0)\), and the
remaining faces are the other faces of \(-Du(g_1,\ldots,g_{n+1})\),
evaluated at \(\pi g_0\). Compare the source-factor cup map of
\cite[\S7 and \S10.4]{DHWSevenTerm}. Since \(\pi\circ i=0\), the cochain
\(\pi\smile u\) vanishes on \(H\); since \(\exp(Q)\,\pi=0\), the cochain
\(\exp(Q)(\pi\smile u)\) vanishes. Hence
\begin{equation}
 \im c_H\subseteq\ker\res_H\cap H^3(G,\T)[\exp Q].
 \label{ab:cup-elementary}
\end{equation}
If \(H'\le H\), then \(\pi_H\) factors through \(\pi_{H'}\), so
\(\im c_H\subseteq\im c_{H'}\).

\begin{lemma}[Central rows over an abelian base]
\label{ab:central-rows}
Let \(G\) be finite abelian, \(H\le G\) and \(Q=G/H\).
\begin{enumerate}[label=\textup{(\roman*)}]
\item If \(u\in Z^2(G,\widehat Q)\) is normalized, the central extension
 \(\widehat Q\times_uG\) kills \(c_H[u]\). Hence
 \(\ecent(G,\alpha)\le[G:H]\) for every \(\alpha\in\im c_H\).
\item Let \(K\) be a finite abelian group with trivial \(G\)-action,
 \(f\in Z^2(G,K)\) normalized, and \(\eta:G\to\widehat K\) a
 homomorphism. Then \([\mathcal L_\eta]\in\im c_{\ker\eta}\) and
 \([G:\ker\eta]\le|K|\).
\end{enumerate}
\end{lemma}

\begin{proof}
(i) Apply Lemma~\ref{ab:twisted-row}(i) with \(K=\widehat Q\), the trivial
action, \(f=u\) and \(\eta(g)(a)=a(\pi g)\). Then \(\mathcal L_\eta=\pi\smile u\),
and \(|\widehat Q|=[G:H]\).

(ii) Put \(H=\ker\eta\) and \(Q=G/H\). The map \(\eta\) induces an injection
\(\bar\eta:Q\to\widehat K\), so \([G:H]\le|K|\). Let
\(\eta^\vee:K\to\widehat Q\), \(\eta^\vee(k)(q)=\bar\eta(q)(k)\), and
\(u=\eta^\vee\circ f\). Then \(u\in Z^2(G,\widehat Q)\) is normalized and
\((\pi\smile u)(g,h,l)=\bar\eta(\pi g)(f(h,l))=\mathcal L_\eta(g,h,l)\).
\end{proof}
\section{The block identity and rigidity at the restriction index}
\label{block:section}

A completion of a killing cover gives a lower bound by a subgroup index,
with no hypothesis on the kernel. The quotient permutes the blocks of the
twisted group algebra of the kernel, and every block stabilizer kills the
class. In this section \(\T=U(1)\) is written multiplicatively.

\subsection{The quasi-algebra attached to a completion}
\label{sec:quasi}

For a normalized \(2\)-cochain \(q\) we write
\begin{equation}\label{eq:D-convention}
 (Dq)(g,h,k)=\frac{q(h,k)q(g,hk)}{q(gh,k)q(g,h)}.
\end{equation}
Let \(A\) be a finite group, let
\(1\to K\to E\xrightarrow{\pi}A\to1\) be an extension of finite groups with
\(D\tau=\pi^*\omega\) for normalized \(\omega\) and \(\tau\), and set
\(\gamma=\tau|_{K\times K}\). Since \(\omega\) is normalized, \(D\gamma=1\).
On \(\C[E]\), with basis \(\{U_g:g\in E\}\), define
\begin{equation}\label{eq:star-product}
 U_g\star U_h=\tau(g,h)^{-1}U_{gh}.
\end{equation}
A direct substitution into \eqref{eq:D-convention} gives
\((U_g\star U_h)\star U_k=\omega(\pi g,\pi h,\pi k)\,U_g\star(U_h\star U_k)\).
Thus \((\C[E],\star)\) is an \(A\)-graded quasi-algebra, and its neutral
component is the associative twisted group algebra
\(\mathcal B_\gamma=\C^{\gamma^{-1}}[K]\).

Choose a normalized section \(s:A\to E\) and put \(v_g=U_{s(g)}\). There are
unique \(T_g\in\Aut_\C(\mathcal B_\gamma)\) and
\(u(g,h)\in\mathcal B_\gamma^\times\) with
\begin{equation}\label{eq:weak-data}
 v_g\star b=T_g(b)\star v_g,
 \qquad
 v_g\star v_h=u(g,h)\star v_{gh}.
\end{equation}
Associators involving a neutral degree are trivial, so each \(T_g\) is an
algebra automorphism, and comparing the two ways of multiplying three
homogeneous generators yields
\begin{align}
 T_gT_h&=\operatorname{Ad}_{u(g,h)}T_{gh},
 \label{eq:weak-action}\\
 u(g,h)u(gh,k)&=\omega(g,h,k)T_g(u(h,k))u(g,hk).
 \label{eq:tensorator}
\end{align}
These are the crossed-system identities of \cite[Theorem~9]{BalanCrossed},
with \(H=\C[A]\) and \(R=\mathcal B_\gamma\). Replacing \(s(g)\) by
\(k_gs(g)\) changes \(T_g\) by an inner automorphism, and a gauge change of
\(\tau\) gives an isomorphic twisted algebra.

\subsection{Block stabilizers}
\label{sec:blocks}

The algebra \(\mathcal B_\gamma\) is semisimple; write
\(\mathcal B_\gamma\cong\bigoplus_{e\in\Omega_\gamma}M_{d_e}(\C)\) with
\(\Omega_\gamma=\Prim Z(\mathcal B_\gamma)\). Every \(T_g\) permutes the
primitive central idempotents, and inner automorphisms act trivially on the
center, so by \eqref{eq:weak-action} \(A\) acts on \(\Omega_\gamma\); up to
isomorphism this \(A\)-set does not depend on the section or on the gauge.

\begin{theorem}[Block-stabilizer vanishing]\label{thm:block-vanishing}
Let \(e\in\Omega_\gamma\) and \(L=\Stab_A(e)\). Then
\(\res_L^A[\omega]=0\) in \(H^3(L,\T)\).
\end{theorem}

\begin{proof}
For \(g\in L\), the restriction of \(T_g\) to the simple algebra
\(\mathcal B_e=e\mathcal B_\gamma\) is inner; by Skolem--Noether choose
\(V_g\in\mathcal B_e^\times\), with \(V_1=e\), such that
\(T_g|_{\mathcal B_e}=\operatorname{Ad}_{V_g}\). For \(g,h\in L\),
\eqref{eq:weak-action} implies that \(u(g,h)\) preserves \(e\), so
\(u_e(g,h)=eu(g,h)\in\mathcal B_e^\times\). The elements \(V_gV_h\) and
\(u_e(g,h)V_{gh}\) implement the same inner automorphism of \(\mathcal B_e\),
so there is a unique \(c(g,h)\in\C^\times\) with
\(V_gV_h=c(g,h)u_e(g,h)V_{gh}\). Comparing \((V_gV_h)V_k\) with
\(V_g(V_hV_k)\), using \(V_gb=T_g(b)V_g\) and the \(e\)-component of
\eqref{eq:tensorator}, the nonscalar factors cancel and
\(c(g,h)c(gh,k)\omega(g,h,k)=c(h,k)c(g,hk)\), that is, \(Dc=\omega|_L\).
Taking absolute values gives \(D|c|=1\); since \(\mathbb R_{>0}\) is uniquely
divisible, \(|c|=Db\) for a normalized positive \(1\)-cochain \(b\), and
replacing \(c\) by \(c/Db\) (and \(V_g\) by \(b(g)^{-1}V_g\)) makes \(c\)
unitary without changing \(Dc\). Thus \(\omega|_L\) is a coboundary.
\end{proof}

\begin{proposition}[Weighted block identity]\label{prop:weighted-blocks}
Let \(\mathcal O_1,\dots,\mathcal O_s\) be the \(A\)-orbits in
\(\Omega_\gamma\), choose \(e_j\in\mathcal O_j\), put \(L_j=\Stab_A(e_j)\),
and write \(e_j\mathcal B_\gamma\cong M_{d_j}(\C)\). Then
\begin{equation}\label{eq:weighted-blocks}
 |K|=\sum_{j=1}^s[A:L_j]d_j^2,
 \qquad
 \res_{L_j}^A[\omega]=0\quad(1\le j\le s).
\end{equation}
\end{proposition}

\begin{proof}
An algebra automorphism carries a simple block isomorphically onto its
image, so the matrix size is constant along orbits, and Wedderburn's formula
gives \(|K|=\dim\mathcal B_\gamma=\sum_j|\mathcal O_j|d_j^2\) with
\(|\mathcal O_j|=[A:L_j]\). The vanishing is
Theorem~\ref{thm:block-vanishing}.
\end{proof}

\begin{theorem}[Same-completion block identity]
\label{main:weighted-compression}
Let \(G\) be finite, \(\alpha=[\omega]\in H^3(G,\T)\), and let
\(\rho:E\twoheadrightarrow G\) be a finite cover with kernel \(K\) killing
\(\alpha\). For every completion \(\tau\) of \(\omega\) the action of \(G\)
on the simple blocks of \(\C^{\gamma^{-1}}[K]\), \(\gamma=\tau_K\), has orbit
representatives of degrees \(d_j\) and stabilizers \(L_j\) with
\begin{equation}
 |K|=\sum_j[G:L_j]d_j^2,
 \qquad \res_{L_j}^G\alpha=0.
 \label{main:weighted-identity}
\end{equation}
Consequently \(\crk(G,\alpha)\le\efin(G,\alpha)\).
\end{theorem}

\begin{proof}
Apply Proposition~\ref{prop:weighted-blocks} with \(A=G\). Every
stabilizer has index at least \(\crk(G,\alpha)\), and
\(|K|\ge[G:L_1]\ge\crk(G,\alpha)\).
\end{proof}

Stabilizer vanishing by itself is the subgroup condition in the
classification of module categories over pointed fusion categories
\cite[Example~2.1]{OstrikDouble}, \cite[Example~2.8]{Naidu}; for a central
kernel whose completion comes from \(d_2^{1,1}\), Robbins, Sharpe and
Vandermeulen show that the class restricts to zero on the kernel of the
corresponding homomorphism \cite[(3.1)]{RSVDecomposition}. In
Theorem~\ref{main:weighted-compression} the primitive on each stabilizer is
built from the given completion of the given extension, and the identity
records the sizes of both the orbits and the blocks.

\begin{lemma}[Block degrees]
\label{block:degrees}
In Theorem~\ref{main:weighted-compression}, every \(d_j\) divides \(|K|\).
In particular, if \(d_j>1\), then \(d_j\ge q\) for the least prime divisor
\(q\) of \(|K|\).
\end{lemma}

\begin{proof}
Put \(n=|K|\). Since \(n\) kills \(H^2(K,\T)\), \(\gamma^n=D\nu\) for a
normalized \(\nu\); choose a normalized \(\nu'\) with \(\nu'^n=\nu\).
Then \(\gamma'=\gamma/D\nu'\) takes values in the group \(\mu_n\) of
\(n\)-th roots of unity, and the elements \(\nu'(k)U_k\) of
\(\C^{\gamma^{-1}}[K]\) satisfy the defining relations of
\(\C^{\gamma'^{-1}}[K]\), so the two algebras are isomorphic. The set
\(\tilde K=\mu_n\times K\) with
\((a,k)(b,k')=(ab\,\gamma'(k,k')^{-1},kk')\) is a group of order \(n^2\), and
\((a,k)\mapsto aU_k\) is a homomorphism into the units of
\(\C^{\gamma'^{-1}}[K]\) whose image spans it. So every simple module of the
twisted algebra is an irreducible \(\C[\tilde K]\)-module. Since \(\gamma'\)
is normalized, \(\mu_n\times\{1\}\) is central in \(\tilde K\), so the
dimension of such a module divides \([\tilde K:Z(\tilde K)]\)
\cite[(3.12)]{Isaacs}, which divides \([\tilde K:\mu_n\times\{1\}]=n\).
\end{proof}

\subsection{Rigidity at the restriction index}
\label{ab:rigid}

\begin{proposition}[Rigidity at the restriction index]
\label{ab:rigidity}
Let \(G\) be a finite group, \(\alpha\in H^3(G,\T)\), and let
\(\rho:E\twoheadrightarrow G\) be a finite cover killing \(\alpha\) whose
kernel \(K\) has order \(\crk(G,\alpha)\).
\begin{enumerate}[label=\textup{(\roman*)}]
\item \(K\) is abelian, and for every completion \(\tau\) of every
 normalized representative of \(\alpha\), \(\tau_K\) is a coboundary.
\item Identify \(E\) with \(K\times_fG\) as in Subsection~\ref{ab:twisted},
 with \(G\) acting on \(K\) by conjugation. Then \(\alpha=[\mathcal L_\eta]\) for
 some \(\eta\) satisfying \eqref{ab:crossed}.
\item For such \(\eta\), \(g*\chi=g\cdot(\chi+\eta(g))\) is a transitive
 action of \(G\) on \(\widehat K\). The stabilizer of \(0\) is
 \(G_\eta=\{g\in G:\eta(g)=0\}\), and
 \([G:G_\eta]=|K|=\crk(G,\alpha)\), \(\res_{G_\eta}\alpha=0\).
\end{enumerate}
\end{proposition}

\begin{proof}
(i) Theorem~\ref{main:weighted-compression} gives
\(|K|=\sum_j[G:L_j]d_j^2\) with every \([G:L_j]\ge\crk(G,\alpha)=|K|\).
Hence there is exactly one orbit of simple blocks, it has \(|K|\) elements,
and its degree is \(1\); so \(\C^{\tau_K^{-1}}[K]\) is commutative. By
\eqref{eq:star-product}, \(U_k\star U_{k'}\) is a nonzero multiple of
\(U_{kk'}\); comparing it with \(U_{k'}\star U_k\) gives \(kk'=k'k\) and
\(\tau_K(k,k')=\tau_K(k',k)\). Thus \(K\) is abelian and \(\tau_K\) is
symmetric, hence a coboundary by Lemma~\ref{ab:sym-cob}.

(ii) Lemma~\ref{ab:twisted-row}(ii).

(iii) Put \(\lambda(g)=g\cdot\eta(g)\), a crossed homomorphism, so
\(g*\chi=g\cdot\chi+\lambda(g)\) is an action with stabilizer
\(\{g:\lambda(g)=0\}=G_\eta\) at \(0\). The cocycle \(\mathcal L_\eta\) vanishes on
\(G_\eta\), so \(\res_{G_\eta}\alpha=0\) and
\([G:G_\eta]\ge\crk(G,\alpha)=|K|=|\widehat K|\). So the orbit of \(0\) is
\(\widehat K\) and \([G:G_\eta]=|K|\).
\end{proof}

\begin{remark}
\label{ab:block-action}
The action in (iii) is the action on simple blocks. In the gauge
\(\tau+Dc=\rho^*\tau_0+C_\eta\) of Lemma~\ref{ab:twisted-row}(ii), the
completion vanishes on \(K\times E\), so the twisted algebra of \(K\) is
\(\C[K]\), with primitive idempotents
\(e_\chi=|K|^{-1}\sum_k\chi(k)^{-1}U_k\), \(\chi\in\widehat K\). With
\(v_g=U_{s(g)}\), \eqref{eq:star-product} gives
\(v_g\star U_k=\eta(g)(k)^{-1}U_{g\cdot k}\star v_g\), so
\(T_g(U_k)=\eta(g)(k)^{-1}U_{g\cdot k}\) and \(T_g(e_\chi)=e_{g*\chi}\). The
subgroup \(G_\eta\) is the block stabilizer of
Theorem~\ref{thm:block-vanishing}. If \(G\) is abelian and the action is
transitive, all point stabilizers equal \(G_\eta\); so \(G_\eta\) acts
trivially on \(\widehat K\), and \(\lambda\) induces a bijective crossed
homomorphism \(G/G_\eta\to\widehat K\): the group \(G/G_\eta\) acts simply
transitively on \(\widehat K\) by affine maps.
\end{remark}

\begin{remark}[A categorical description of \(\efin\)]
\label{block:categorical}
Let \(\VecCat_G^\omega\) be the fusion category of \(G\)-graded vector spaces
whose associativity constraint on simple objects
\(\delta_g\otimes\delta_h\otimes\delta_k\) is \(\omega(g,h,k)\), and let
\(\VecCat_E\) be untwisted. A tensor functor
\(F:\VecCat_E\to\VecCat_G^\omega\) sends each simple \(\delta_x\), which is
invertible, to an invertible, hence simple, object \(\delta_{\rho(x)}\), and
\(\rho:E\to G\) is a homomorphism. The tensor structure
\(F(\delta_x)\otimes F(\delta_y)\to F(\delta_{xy})\) is a scalar
\(J(x,y)\in\C^\times\), and the compatibility of \(J\) with the two
associativity constraints reads \(\rho^*\omega=D(J^{-1})\) in the convention
\eqref{eq:D-convention}. Since \(|\omega|=1\), \(|J|\) is a positive cocycle,
hence \(|J|=Db\) for a positive \(b\), as in the proof of
Theorem~\ref{thm:block-vanishing}; so \(J/|J|\) is unitary and satisfies the
same relation, and \(\rho\) kills \(\alpha=[\omega]\). Conversely, a homomorphism
\(\rho\) with \(\rho^*\omega=D(J^{-1})\) for a unitary \(J\) defines such a
functor. The functor is surjective (every simple object of
\(\VecCat_G^\omega\) is a subobject of some \(F(X)\)) if and only if \(\rho\)
is onto, and then the ratio of Frobenius--Perron dimensions is
\(|E|/|G|=|\ker\rho|\). Thus \(\efin(G,\alpha)\) is the least
Frobenius--Perron dimension ratio of a surjective tensor functor onto
\(\VecCat_G^\omega\) from an untwisted pointed fusion category, whereas
\(\crk(G,\alpha)\) is the least rank of an indecomposable module category
over \(\VecCat_G^\omega\) \cite[Example~2.1]{OstrikDouble},
\cite[Example~2.8]{Naidu}. Theorem~\ref{main:weighted-compression} compares
the two for every finite group, and for finite abelian groups
Theorem~\ref{ab:classification} decides when they agree for all classes,
while Corollary~\ref{unb:unbounded} shows that their ratio is unbounded at
every prime. This is a reformulation of the definitions, and it is not used
in the proofs.
\end{remark}

\begin{remark}[Crossed modules and the order of a homotopy \(2\)-type]
\label{block:crossed}
In this remark \(\T=\mathbb R/\Z\) is written additively, and \(\Z/m\) is
identified with \(\frac1m\Z/\Z\subset\T\). Let \(A\) be a finite abelian
group with trivial \(G\)-action, let \(\kappa\in H^3(G,A)\), and let
\(\rho:E\to G\) be a surjection of finite groups with kernel \(K\), with
\(E\) acting trivially on \(A\). By Huebschmann's eight-term exact sequence
\cite[Theorem~2]{HuebschmannCrossedPairs}, as recalled in
\cite[(1.9) and \S3.2]{HuebschmannExact}, the kernel of
\(\rho^*:H^3(G,A)\to H^3(E,A)\) consists of the classes of the crossed
\(2\)-fold extensions \(0\to A\to M\to B\to G\to1\) attached to crossed
pairs. Since \(K\) acts trivially on \(A\), the definitions in
\cite[\S3.2]{HuebschmannExact} show that \(B\) is isomorphic to \(E\) over
\(G\), and that, conversely, the action of \(E\) on \(M\) in a crossed
sequence \(0\to A\to M\xrightarrow{d}E\xrightarrow{\rho}G\to1\)
\cite[\S5]{BrownWensley} defines a crossed pair whose crossed \(2\)-fold
extension is the given sequence. Hence \(\rho^*\kappa=0\) if and only if
\(\kappa\) is the class of a crossed module \(d:M\to E\) with image \(K\),
kernel \(A\) and cokernel map \(\rho\); then \(|M|=|A||K|\). (Changing the
sign of the inclusion of \(A\) changes the sign of the class, so sign
conventions play no role.)

Write \(\efin(G,\kappa;A)\) for the least \(|\ker\rho|\) with
\(\rho^*\kappa=0\). It is finite, at most \(|A|^{|G|-1}\): if \(I\) is the
coinduced module of maps \(G\to A\), then \(H^3(G,I)=0\), so
\(\kappa=\partial\xi\) for some \(\xi\in H^2(G,I/A)\), where \(\partial\) is
the connecting map of \(0\to A\to I\to I/A\to0\), and the extension of \(G\)
by \(I/A\) with class \(\xi\) kills \(\xi\), hence \(\kappa\); see also
\cite{DeLazzerMeunier}. A crossed module \(d:M\to P\) of finite groups with
cokernel \(G\), kernel \(A\) and class \(\kappa\) has order
\(|M||P|=|G||A||d(M)|^2\) in the sense of Ellis and Le \cite{EllisLe}, and
\(P\to G\) kills \(\kappa\). Quasi-isomorphic crossed modules have the same
cokernel, kernel and class up to isomorphisms of \(G\) and \(A\), and
\(\efin(G,\kappa;A)\) is invariant under these. Hence the order of the
homotopy \(2\)-type with \(\pi_1=G\), \(\pi_2=A\) and \(k\)-invariant
\(\kappa\), the least order of a crossed module representing it
\cite{EllisLe}, is \(|G||A|\,\efin(G,\kappa;A)^2\). For example, for
\(G=C_2\), \(A=\Z/2\) and \(\kappa\ne0\), the crossed module
\(C_2\times C_2\to C_4\) of \cite[Example~5.6]{BrownWensley} with \(n=2\), a
case of \cite[Theorem~5.4]{BrownWensley}, gives
\(\efin(C_2,\kappa;\Z/2)=2\), and the order of this \(2\)-type is \(16\).

For \(\alpha\in H^3(G,\T)\) of order \(n\), \(\efin(G,\alpha)\) is the least
\(\efin(G,\kappa;\Z/m)\) over \(m\ge1\) and \(\kappa\in H^3(G,\Z/m)\) mapping
to \(\alpha\). One inequality is clear. Conversely, let \(\rho\) kill
\(\alpha\), let \(\kappa_0\in H^3(G,\Z/n)\) map to \(\alpha\) (it exists
since \(n\alpha=0\)), and let \(\partial_m\) be the connecting map of
\(0\to\Z/m\to\T\xrightarrow{m}\T\to0\). Then
\(\rho^*\kappa_0=\partial_n\beta\) for some \(\beta\in H^2(E,\T)\). If \(r\)
is the exponent of \(H^2(E,\T)\) and \(\iota:\Z/n\to\Z/nr\) the inclusion,
the map of sequences given by \(\iota\), \(\mathrm{id}_\T\) and
multiplication by \(r\) gives \(\rho^*\iota_*\kappa_0=\partial_{nr}(r\beta)=0\),
and \(\iota_*\kappa_0\) maps to \(\alpha\). This reformulation is not used
in the proofs.
\end{remark}
\section{Degree-three homology and the image of the cup map}
\label{ab:homology}

In this section \(G=\bigoplus_{i=1}^r\Z/n_i\) is a finite abelian group
with basis \(e_1,\ldots,e_r\), and \(g=\sum_ig_ie_i\) with \(g_i\in\Z/n_i\).
Put \(n_{ij}=\gcd(n_i,n_j)\) and \(n_{ijk}=\gcd(n_i,n_j,n_k)\). Then
\(\Lambda^2G=\bigoplus_{i<j}\Z/n_{ij}\,e_i\wedge e_j\) and
\(\Lambda^3G=\bigoplus_{i<j<k}\Z/n_{ijk}\,e_i\wedge e_j\wedge e_k\).

\subsection{Explicit cycles}

The structure of \(H_3\) of an abelian group is classical: \(\Lambda^3G\)
embeds in \(H_3(G)\) through the Pontryagin product, with a functorially
described cokernel \cite{EilenbergMacLaneII,BreenFunctorial}. Dually, the
alternating map \(H^3(G,\T)\to\Hom(\Lambda^3G,\T)\) is onto, and Davydov and
Simmons describe it and its kernel in terms of pointed fusion categories
\cite[Lemma~2.2.4 and Theorem~2.2.5]{DavydovSimmons}; explicit normalized
representatives are used in \cite[\S3]{HLYYCrelle}. The
proofs below need explicit cycles of the bar complex and a dual basis, which
we now record. The homology of cyclic groups \cite[Chapter~I, \S6]{Brown}
and the K\"unneth formula \cite[Chapter~V, \S6]{Brown} give
\(H_2(A\oplus\Z/n)\cong H_2(A)\oplus A\otimes\Z/n\) and
\(H_3(A\oplus\Z/n)\cong H_3(A)\oplus H_2(A)\otimes\Z/n
\oplus\operatorname{Tor}(A,\Z/n)\oplus\Z/n\) for finite abelian \(A\), hence
by induction
\begin{equation}
 |H_3(G)|=\prod_in_i\prod_{i<j}n_{ij}\prod_{i<j<k}n_{ijk}.
 \label{ab:order}
\end{equation}
For \(x,y,w\in G\) and \(m\ge1\) with \(mx=my=0\), consider the chains
\begin{equation}
 \begin{aligned}
 s_2(x,y)&=[x|y]-[y|x],\qquad
 s_3(x,y,w)=\sum_{\sigma\in S_3}\operatorname{sgn}(\sigma)\,
   [v_{\sigma1}|v_{\sigma2}|v_{\sigma3}],\\
 \gamma_m(x)&=\sum_{k=1}^{m-1}[x|kx|x],\\
 \theta_m(x,y)&=\sum_{k=1}^{m-1}\bigl([kx|x|y]-[kx|y|x]+[y|kx|x]\\
 &\qquad\qquad+[x|ky|y]-[ky|x|y]+[ky|y|x]\bigr),
 \end{aligned}
 \label{ab:chains}
\end{equation}
where \((v_1,v_2,v_3)=(x,y,w)\).

\begin{lemma}
\label{ab:cycles}
The chains \(s_2(x,y)\), \(s_3(x,y,w)\), \(\gamma_m(x)\) and
\(\theta_m(x,y)\) are cycles; \(s_3(x,y,w)\) is alternating in its arguments
and vanishes when two of them coincide; and
\begin{align}
 s_2(x+x',y)-s_2(x,y)-s_2(x',y)
  &=-\partial\bigl([x|x'|y]-[x|y|x']+[y|x|x']\bigr),
 \label{ab:s2-left}\\
 s_2(x,y+y')-s_2(x,y)-s_2(x,y')
  &=\partial\bigl([x|y|y']-[y|x|y']+[y|y'|x]\bigr).
 \label{ab:s2-right}
\end{align}
\end{lemma}

\begin{proof}
First, \(\partial s_2(x,y)=([y]-[x+y]+[x])-([x]-[y+x]+[y])=0\). In
\(\partial s_3\) the outer faces cancel under
\(\sigma\mapsto\sigma\circ(1\,2\,3)\), and the inner faces cancel in the pairs
\(\{\sigma,\sigma\circ(1\,2)\}\) and \(\{\sigma,\sigma\circ(2\,3)\}\),
because \(G\) is abelian; if two arguments coincide, the terms cancel in the
pairs \(\{\sigma,t\circ\sigma\}\), \(t\) the transposition of the two equal
arguments. The boundary of \(\gamma_m(x)\) telescopes to \(0\). Expanding the
faces gives, for \(a,b,c\in G\),
\(\partial([a|b|c]-[a|c|b]+[c|a|b])=s_2(b,c)-s_2(a+b,c)+s_2(a,c)\) and
\(\partial([a|b|c]-[b|a|c]+[b|c|a])=s_2(a,b+c)-s_2(a,b)-s_2(a,c)\), which
are \eqref{ab:s2-left} and \eqref{ab:s2-right}. The \(k\)-th summand of
\(\theta_m(x,y)\) is the first chain with \((a,b,c)=(kx,x,y)\) plus the second
with \((a,b,c)=(x,ky,y)\); summing over \(k\), the boundaries telescope to
\(s_2(x,my)-s_2(mx,y)=0\).
\end{proof}

For \(\psi\in\widehat G\) choose a lift \(\tilde\psi:G\to\mathbb R\) with
\(\tilde\psi(0)=0\), and put
\(\beta\psi(h,l)=\tilde\psi(h)+\tilde\psi(l)-\tilde\psi(h+l)\in\Z\), a
normalized symmetric integral two-cocycle. For \(\chi\in\widehat G\) the
cochain \((\chi\smile\beta\psi)(g,h,l)=\beta\psi(h,l)\chi(g)\) is a normalized
three-cocycle (Subsection~\ref{ab:cupmap}). For \(z\in H_3(G)\) put
\(b_z(\chi,\psi)=\langle\chi\smile\beta\psi,z\rangle\in\T\).

\begin{lemma}
\label{ab:bz}
\begin{enumerate}[label=\textup{(\roman*)}]
\item \(b_z(\chi,\psi)\) does not depend on the lift \(\tilde\psi\); it is
 bilinear in \((\chi,\psi)\) and additive in \(z\in H_3(G)\).
\item For a homomorphism \(\varphi:G'\to G\),
 \(b_{\varphi_*z}(\chi,\psi)=b_z(\chi\varphi,\psi\varphi)\).
\item Let \(x,y,w\in G\) and \(mx=my=0\). On cochains,
 \(\langle\chi\smile\beta\psi,s_3(x,y,w)\rangle=0\), and
 \[
  b_{\gamma_m(x)}(\chi,\psi)=m\tilde\psi(x)\,\chi(x),\qquad
  b_{\theta_m(x,y)}(\chi,\psi)=m\tilde\psi(x)\,\chi(y)+m\tilde\psi(y)\,\chi(x),
 \]
 where \(m\tilde\psi(x)\) and \(m\tilde\psi(y)\) are integers.
\end{enumerate}
\end{lemma}

\begin{proof}
(i) Another lift changes \(\beta\psi\) by \(Da\) with \(a:G\to\Z\), and
\(\chi\smile Da=-D(\chi\smile a)\) for \((\chi\smile a)(g,h)=a(h)\chi(g)\).
Additivity in \(\psi\) follows by using the lift \(\tilde\psi+\tilde\psi'\).
(ii) \(\varphi^*(\chi\smile\beta\psi)=(\chi\varphi)\smile\beta(\psi\varphi)\)
with the lift \(\tilde\psi\varphi\). (iii) In \(s_3\) the terms of \(\sigma\)
and \(\sigma\circ(2\,3)\) cancel, as \(\beta\psi\) is symmetric. Next,
\(\sum_{k=1}^{m-1}\beta\psi(kx,x)
=\sum_{k=0}^{m-1}(\tilde\psi(kx)+\tilde\psi(x)-\tilde\psi((k+1)x))
=m\tilde\psi(x)\), which gives the value on \(\gamma_m(x)\). In
\(\theta_m(x,y)\) the terms of \([kx|x|y]\) and \(-[kx|y|x]\) cancel, as do
those of \(-[ky|x|y]\) and \([ky|y|x]\), and what remains is
\(\chi(y)\sum_k\beta\psi(kx,x)+\chi(x)\sum_k\beta\psi(ky,y)\).
\end{proof}

\begin{proposition}
\label{ab:structure}
Let \(\psi_i(g)=g_i/n_i\), with lifts \(\tilde\psi_i(g)=\tilde g_i/n_i\),
\(\tilde g_i\in\{0,\ldots,n_i-1\}\); thus \(\beta\psi_i\) is the carry of the
\(i\)-th coordinate. For \(a<b<c\) let
\(t_{abc}(g,h,l)=g_ah_bl_c/n_{abc}\), a normalized trilinear cocycle, and put
\(\gamma_i=\gamma_{n_i}(e_i)\), \(s_{abc}=s_3(e_a,e_b,e_c)\) and
\(\theta_{ij}=\theta_{n_{ij}}((n_i/n_{ij})e_i,(n_j/n_{ij})e_j)\), \(i<j\).
\begin{enumerate}[label=\textup{(\roman*)}]
\item \(H_3(G)\) is the direct sum of the cyclic groups generated by the
 classes of the \(\gamma_i\), \(\theta_{ij}\) and \(s_{abc}\), of orders
 \(n_i\), \(n_{ij}\) and \(n_{abc}\), and the classes
 \([\psi_i\smile\beta\psi_j]\) \((i\le j)\) and \([t_{abc}]\) form the dual
 basis of \(H^3(G,\T)\).
\item \(b:z\mapsto b_z\) is a surjection of \(H_3(G)\) onto the group
 \(\SymBil(\widehat G)\) of symmetric bilinear maps
 \(\widehat G\times\widehat G\to\T\), with kernel generated by the classes of
 the \(s_{abc}\).
\item \(x\wedge y\wedge w\mapsto[s_3(x,y,w)]\) defines an injective
 homomorphism \(\sh:\Lambda^3G\to H_3(G)\), natural in \(G\), and
 \(0\to\Lambda^3G\xrightarrow{\sh}H_3(G)\xrightarrow{b}\SymBil(\widehat G)\to0\)
 is exact.
\item For every finite abelian group \(Q\), the rule
 \((x\wedge y)\otimes q\mapsto[s_2(x,y)\otimes q]\) defines an injective
 homomorphism \(\sh_2:\Lambda^2G\otimes Q\to H_2(G,Q)\).
\end{enumerate}
\end{proposition}

\begin{proof}
(i) By Lemma~\ref{ab:bz}(iii), \(b_{\gamma_i}(\psi_a,\psi_b)=1/n_i\) if
\(a=b=i\) and \(0\) otherwise. For \(\theta_{ij}\) put \(m=n_{ij}\),
\(x=(n_i/m)e_i\), \(y=(n_j/m)e_j\); then \(\tilde\psi_b(x)\equiv\delta_{bi}/m\)
and \(\tilde\psi_b(y)\equiv\delta_{bj}/m\) modulo \(1\), the integers
\(m\tilde\psi_b(x)\), \(m\tilde\psi_b(y)\) matter only modulo \(m\), and
\(b_{\theta_{ij}}(\psi_a,\psi_b)=(\delta_{ai}\delta_{bj}+\delta_{aj}\delta_{bi})/m\).
The symmetric classes vanish on the \(s_{abc}\). Each entry of a symbol of
\(\gamma_i\) or \(\theta_{ij}\) has at most one nonzero coordinate, whereas
\(t_{abc}(g,h,l)\ne0\) needs \(g_a,h_b,l_c\ne0\); so \(t_{abc}\) vanishes on
these chains; in \(\langle t_{abc},s_{a'b'c'}\rangle\) only the identity
permutation can contribute, so it is \(1/n_{abc}\) if
\((a,b,c)=(a',b',c')\) and \(0\) otherwise. Writing \(x_s\), \(y_s\), \(m_s\) for
the listed cycles, classes and orders, \(\langle y_s,x_t\rangle=\delta_{st}/m_s\),
so \(z\mapsto(\langle y_s,z\rangle)_s\) maps \(H_3(G)\) onto a group
containing \(\bigoplus_s(1/m_s)\Z/\Z\), of order \(\prod_sm_s=|H_3(G)|\) by
\eqref{ab:order}. It is therefore an isomorphism onto this group, which
proves (i), the dual statement following by Lemma~\ref{ab:duality}.

(ii) A symmetric bilinear map on \(\widehat G\) is determined by its values on
the pairs \((\psi_i,\psi_j)\), \(i\le j\), which lie in \((1/n_{ij})\Z/\Z\)
and may be prescribed freely; the forms \(b_{\gamma_i}\), \(b_{\theta_{ij}}\)
are a basis, and \(b\) vanishes on the \(s_{abc}\).

(iii) For each \(y_s\), \((x,y,w)\mapsto\langle y_s,s_3(x,y,w)\rangle\) is
trilinear (zero for the symmetric classes, an alternating sum of a trilinear
cochain for \(t_{abc}\)), and the \(y_s\) separate the points of \(H_3(G)\);
so the class of \(s_3(x,y,w)\) is trilinear, and alternating by
Lemma~\ref{ab:cycles}. Its image is generated by the \(s_{abc}\), which by
(ii) generate \(\ker b\), of order \(\prod n_{abc}=|\Lambda^3G|\); so \(\sh\)
is injective. Naturality holds on chains.

(iv) By \eqref{ab:s2-left} and \eqref{ab:s2-right}, \(\sh_2\) is a
well-defined homomorphism. An element
\(\sum_{a<b}(e_a\wedge e_b)\otimes q_{ab}\) vanishes exactly when every
\(q_{ab}\) lies in \(n_{ab}Q\). For \(a<b\) and \(\mu\in\widehat Q\) with
\(n_{ab}\mu=0\), the bilinear cocycle \(u(h,l)=h_al_b\,\mu\in
Z^2(G,\widehat Q)\) pairs to \(\mu(q_{ab})\) with
\(\sum_{i<j}s_2(e_i,e_j)\otimes q_{ij}\); these \(\mu\) separate the points
of \(Q/n_{ab}Q\).
\end{proof}

Every class therefore has a unique normal form
\begin{equation}
 \alpha=\sum_{i\le j}k_{ij}\,[\psi_i\smile\beta\psi_j]
 +\sum_{a<b<c}k_{abc}\,[t_{abc}],
 \qquad 0\le k_{ij}<n_{ij},\ 0\le k_{abc}<n_{abc}.
 \label{ab:normal-form}
\end{equation}
Following \cite{deWildPropitius}, the three kinds of summands are called
classes of type~I (\(i=j\)), type~II (\(i<j\)) and type~III. Put
\(\alt\alpha=\alpha\circ\sh\in\Hom(\Lambda^3G,\T)\); on cocycles,
\(\alt[\omega](x\wedge y\wedge w)=\sum_{\sigma}\operatorname{sgn}(\sigma)
\omega(v_{\sigma1},v_{\sigma2},v_{\sigma3})\), and
\(\alt\alpha(e_a\wedge e_b\wedge e_c)=k_{abc}/n_{abc}\). Dualizing (iii)
gives the exact sequence
\(0\to\Hom(\SymBil(\widehat G),\T)\to H^3(G,\T)\xrightarrow{\alt}
\Hom(\Lambda^3G,\T)\to0\), in which \(\ker\alt\) is spanned by the classes
\([\chi\smile\beta\psi]\); compare
\cite[Theorem~2.2.5]{DavydovSimmons}. If a finite abelian group maps onto
\(G\) and kills \(\alpha\), then \(\alt\alpha=0\), since \(\sh\) is natural
and \(\Lambda^3\) preserves surjections; compare
\cite[Theorem~3.2]{AngionoGalindo}.

\subsection{The image of the cup map}
\label{ab:image-sub}

Let \(H\le G\), with \(Q\), \(\pi\) and \(i\) as in
Definition~\ref{ab:cup-map}. The cap product
\(\pi\frown[g_1|g_2|\cdots|g_n]=[g_2|\cdots|g_n]\otimes\pi(g_1)\) satisfies
\((\partial\otimes1)(\pi\frown c)=-\pi\frown\partial c\) for \(n\ge2\) (the
first two faces combine by additivity of \(\pi\)) and
\(\langle u,\pi\frown c\rangle=\langle\pi\smile u,c\rangle\). So
\(\pi\frown\) induces a map \(H_3(G)\to H_2(G,Q)\), and \(c_H\) is its dual
under Lemma~\ref{ab:duality}. The \emph{Koszul map} is
\begin{equation}
 \kappa_H:\Lambda^3G\to\Lambda^2G\otimes Q,\qquad
 x\wedge y\wedge w\mapsto(y\wedge w)\otimes\pi x
 -(x\wedge w)\otimes\pi y+(x\wedge y)\otimes\pi w .
 \label{ab:koszul}
\end{equation}
Grouping the six terms of \(s_3(x,y,w)\) by their first entry gives
\begin{equation}
 \begin{gathered}
 \pi\frown s_3(x,y,w)=s_2(y,w)\otimes\pi x-s_2(x,w)\otimes\pi y
 +s_2(x,y)\otimes\pi w,\\
 \text{so}\quad(\pi\frown{})\circ\sh=\sh_2\circ\kappa_H .
 \end{gathered}
 \label{ab:cap-shuffle}
\end{equation}
The image of \(\Lambda^3i:\Lambda^3H\to\Lambda^3G\) lies in \(\ker\kappa_H\).

\begin{theorem}[The image of the cup map]
\label{ab:image}
Let \(G\) be finite abelian and \(H\le G\). Then
\(\ker(\pi\frown{}:H_3(G)\to H_2(G,Q))=i_*H_3(H)+\sh(\ker\kappa_H)\) and
\(i_*H_3(H)\cap\sh(\Lambda^3G)=\sh(\im\Lambda^3i)\). Consequently
\[
 \im c_H=\{\alpha\in H^3(G,\T):\ \res_H\alpha=0\ \text{and}\
 \alt\alpha\ \text{vanishes on}\ \ker\kappa_H\},
\]
and \(\ker\res_H/\im c_H\cong\Hom(\ker\kappa_H/\im\Lambda^3i,\T)\).
\end{theorem}

\begin{proof}
The inclusion \(\supseteq\) holds because \(\pi\frown i_*=0\) on chains and by
\eqref{ab:cap-shuffle}. Conversely let \(\pi\frown z=0\). For
\(\mu\in\widehat Q\) and \(\chi\in\widehat G\) put \(\psi=\mu\pi\);
the cocycle \(u(h,l)=\beta\chi(h,l)\,\mu\in Z^2(G,\widehat Q)\) has
\(\pi\smile u=\psi\smile\beta\chi\), so
\(b_z(\psi,\chi)=\langle u,\pi\frown z\rangle=0\). The characters
\(\mu\pi\) form \(H^\perp=\{\psi:\psi|_H=0\}\). Since \(b_z\) is
symmetric (Proposition~\ref{ab:structure}(ii)), it vanishes whenever one
argument lies in \(H^\perp\), so \(b_z(\chi,\psi)=b'(\chi|_H,\psi|_H)\) for a
symmetric bilinear \(b'\) on \(\widehat H\).
Proposition~\ref{ab:structure}(ii) for \(H\) and Lemma~\ref{ab:bz}(ii) give
\(w\in H_3(H)\) with \(b_{i_*w}=b_z\), and
Proposition~\ref{ab:structure}(iii) gives \(z-i_*w=\sh(y)\) with
\(y\in\Lambda^3G\). Then \(\sh_2\kappa_H(y)=\pi\frown(z-i_*w)=0\), and
\(\kappa_H(y)=0\) because \(\sh_2\) is injective.

For the intersection, let \(i_*w=\sh(y)\). Then
\(b_w(\chi|_H,\psi|_H)=b_{i_*w}(\chi,\psi)=0\), so \(b_w=0\), \(w=\sh(y')\)
with \(y'\in\Lambda^3H\), and \(i_*w=\sh(\Lambda^3i(y'))\).

Put \(A=i_*H_3(H)\) and \(B=\sh(\ker\kappa_H)\). Since \(c_H\) and
\(\res_H\) are dual to \(\pi\frown\) and \(i_*\),
\(\im c_H=\Ann(A)\cap\Ann(B)\), which is the displayed description, and
\(\ker\res_H/\im c_H=\Ann(A)/\Ann(A+B)\cong\Hom(B/(A\cap B),\T)\). Since
\(A\cap B\subseteq A\cap\sh(\Lambda^3G)=\sh(\im\Lambda^3i)\subseteq B\),
\(\sh\) induces \(B/(A\cap B)\cong\ker\kappa_H/\im\Lambda^3i\).
\end{proof}

\begin{definition}[Koszul index]
\label{ab:kos}
For a finite abelian group \(G\) and \(\alpha\in H^3(G,\T)\),
\(\Kos(G,\alpha)=\min\{[G:H]:H\le G,\ \alpha\in\im c_H\}\).
\end{definition}

By Theorem~\ref{ab:image}, \(\Kos(G,\alpha)\) is the least index of a
subgroup \(H\) with \(\res_H\alpha=0\) on whose Koszul kernel \(\alt\alpha\)
vanishes, and Lemma~\ref{ab:central-rows}(i) gives
\(\ecent(G,\alpha)\le\Kos(G,\alpha)\).

In the next corollary, the case of a cyclic quotient is the one needed for
the lower bound of Theorem~\ref{ab:converse-class}(iv): there a block
stabilizer with cyclic quotient that kills the class gives a cup class at
once.

\begin{corollary}
\label{ab:summand}
If \(H\) is a direct summand of \(G\), or if \(G/H\) is cyclic, then
\(\ker\kappa_H=\im\Lambda^3i\) and \(\im c_H=\ker\res_H\). In particular
\(\im c_0=H^3(G,\T)\), so \(\Kos(G,\alpha)\) is defined, and
\(\crk(G,\alpha)\le\Kos(G,\alpha)\le|G|\).
\end{corollary}

\begin{proof}
Let \(H\) be a direct summand, with a basis \(e_1,\ldots,e_r\) of \(G\) whose
first \(s\) elements span \(H\) and whose others span a complement; then the
\(\pi(e_c)\), \(c>s\), form a basis of \(Q\). Let
\(y=\sum_Iy_I\,e_I\in\ker\kappa_H\), \(I\) running over the triples
\(a<b<c\), and let \(I\) contain an index \(m>s\). A triple \(J\)
contributes to the component of \(\kappa_H(y)\) along
\(e_{I\setminus m}\otimes\pi(e_m)\) only if \(J=I\), and this component is
\(\pm y_I\in\Z/n_{I\setminus m}\otimes\Z/n_m\cong\Z/n_I\); so \(y_I=0\), and
\(y\in\im\Lambda^3i\).

Let \(G/H\) be cyclic of order \(q\), generated by \(\pi(x)\). Since
\(G=\langle x\rangle+H\), every \(y\in\Lambda^3G\) is
\(x\wedge\omega+\omega_3\) with \(\omega\) in the image of \(\Lambda^2H\) and
\(\omega_3\in\im\Lambda^3i\). By \eqref{ab:koszul},
\(\kappa_H(y)=\omega\otimes\pi x\), and
\(\Lambda^2G\otimes(G/H)\cong\Lambda^2G/q\Lambda^2G\) through
\(\pi x\mapsto1\); so \(y\in\ker\kappa_H\) iff \(\omega=q\omega'\) with
\(\omega'\in\Lambda^2G\). Write \(\omega'=x\wedge h_0+\omega''\), \(h_0\in H\),
\(\omega''\) in the image of \(\Lambda^2H\). Then
\(x\wedge\omega=(qx)\wedge\omega'=(qx)\wedge\omega''\in\im\Lambda^3i\),
because \(qx\in H\).

In both cases Theorem~\ref{ab:image} gives \(\im c_H=\ker\res_H\). For
\(H=0\), \(\ker\res_0=H^3(G,\T)\); the inequalities follow from
\eqref{ab:cup-elementary}.
\end{proof}

\begin{theorem}
\label{ab:squarefree}
For a finite abelian group \(G\) the following are equivalent.
\begin{enumerate}[label=\textup{(\alph*)}]
\item \(\im c_H=\ker\res_H\) for every subgroup \(H\le G\).
\item For every prime \(p\), the Sylow subgroup \(G_p\) has at most two
 invariant factors of order at least \(p^2\).
\item \(\Lambda^3G\) has squarefree exponent.
\end{enumerate}
\end{theorem}

\begin{proof}
(b)\(\Leftrightarrow\)(c). \(\Lambda^3G=\bigoplus_p\Lambda^3G_p\), and if
\(G_p=\bigoplus_i\Z/p^{k_i}\) with \(k_1\ge k_2\ge\cdots\), then
\(\Lambda^3G_p\) has exponent \(p^{k_3}\) (or is zero).

(c)\(\Rightarrow\)(a). By Theorem~\ref{ab:image} we must show
\(\ker\kappa_H=\im\Lambda^3i\). Everything splits over primes, so let \(G\)
be a \(p\)-group with \(p\Lambda^3G=0\). Put \(\bar G=G/pG\) and
\(\bar H=(H+pG)/pG\). The reduction \(r:\Lambda^3G\to\Lambda^3\bar G\) has
kernel \(pG\wedge\Lambda^2G=p\Lambda^3G=0\), and it carries \(\kappa_H\) to
the Koszul map \(\bar\kappa\) of \(\bar H\le\bar G\). Over \(\F_p\),
\(\bar H\) is a direct summand, so Corollary~\ref{ab:summand} gives
\(\ker\bar\kappa=\im(\Lambda^3\bar H\to\Lambda^3\bar G)=r(\im\Lambda^3i)\).
Hence \(\ker\kappa_H\subseteq\im\Lambda^3i\), as \(r\) is injective.

(a)\(\Rightarrow\)(b). If (b) fails for \(p\), then \(G=C\oplus C'\), where
\(C\) has a basis \(e_1,e_2,e_3\) of orders \(p^{a_1},p^{a_2},p^{a_3}\),
\(a_k\ge2\). Let \(H=\langle e_1,pe_2,pe_3\rangle\oplus C'\). Then
\(Q\cong(\Z/p)^2\), so \(y=p\,e_1\wedge e_2\wedge e_3\in\ker\kappa_H\), and
\(y\ne0\). The \(\Lambda^3C\)-component of \(\im\Lambda^3i\) is generated by
\(p^2\,e_1\wedge e_2\wedge e_3\), which does not generate \(y\), because
\(p^{\min_ka_k}\) does not divide \(p(1-pt)\) for any integer \(t\). By
Theorem~\ref{ab:image}, \(\im c_H\ne\ker\res_H\).
\end{proof}
\section{Central covers and the Koszul index}
\label{abc:section}

In this section \(G\) is a finite abelian group and
\(\rho:E\twoheadrightarrow G\) is a finite cover whose kernel \(K\) is
central in \(E\); we write \(K\) additively. Choose a section \(s\) with
\(s(0)=1\) and write \(s(g)s(h)=f(g,h)s(g+h)\), so that \(E=K\times_fG\)
with the trivial action. The commutator
\(c(g,h)=s(g)s(h)s(g)^{-1}s(h)^{-1}=f(g,h)-f(h,g)\in K\) does not depend on
\(s\), and it is an alternating bicharacter of \(G\). For a bicharacter
\(B\) of \(K\) we write \(B^\sharp(k)=B(k,\cdot\,)\in\widehat K\). We show
that every class killed by such a cover lies in \(\im c_H\) for a subgroup
\(H\) with \([G:H]\le|K|\), so that \(\ecent=\Kos\). The proofs do not use
the block identity of Section~\ref{block:section}.

\begin{lemma}[The commutator character of a completion]
\label{abc:xi}
For \(\tau\in C^2(E,\T)\), \(x\in E\) and \(k\in K\) put
\(\xi_\tau(x)(k)=\tau(x,k)-\tau(k,x)\). Let \(\tau\) be a completion of a
normalized \(\omega\in Z^3(G,\T)\).
\begin{enumerate}[label=\textup{(\roman*)}]
\item \(\xi_\tau:E\to\widehat K\) is a homomorphism.
\item \(B_\tau(k,k')=\tau(k,k')-\tau(k',k)\) is an alternating bicharacter
 of \(K\), and \(\xi_\tau|_K=B_\tau^\sharp\).
\item \(\xi_\tau\) is additive in \(\tau\), and
 \(\xi_{\tau+D\nu+\rho^*\tau_0}=\xi_\tau\) for normalized
 \(\nu\in C^1(E,\T)\) and \(\tau_0\in C^2(G,\T)\).
\item Let \(R_\tau\) be the radical of \(B_\tau\). Then
 \(B_\tau^\sharp(K)=\Ann(R_\tau)\), the commutator \(c\) takes values in
 \(R_\tau\), and \(\bar\ell_\tau(g)=\xi_\tau(s(g))|_{R_\tau}\) is a
 homomorphism \(G\to\widehat{R_\tau}\), independent of \(s\). Its kernel
 \(H_\tau\) equals \(\rho(\ker\xi_\tau)\), and
 \([G:H_\tau]=|\bar\ell_\tau(G)|\le|R_\tau|\le|K|\).
\end{enumerate}
\end{lemma}

\begin{proof}
(i) Since \(\omega\) is normalized, \(\rho^*\omega\) vanishes on every
triple with an entry in \(K\). Let \(k,k'\in K\), \(x,x'\in E\), and expand
\(D\tau(k,k',x)-D\tau(k,x,k')+D\tau(x,k,k')=0\). Since \(K\) is central,
the terms \(\tau(k,k'x)\) and \(-\tau(k,xk')\), \(\tau(kx,k')\) and
\(-\tau(xk,k')\), and \(-\tau(k,k')\) and \(\tau(k,k')\) cancel, and the
remaining six terms are \(\xi_\tau(x)(k+k')-\xi_\tau(x)(k)-\xi_\tau(x)(k')\),
where \(k+k'\) is the product \(kk'\) in \(E\). In the same way the
expansion of \(D\tau(x,x',k)-D\tau(x,k,x')+D\tau(k,x,x')=0\) leaves
\(\xi_\tau(x)(k)+\xi_\tau(x')(k)-\xi_\tau(xx')(k)\). This uses only that
\(K\) is central and \(\omega\) is normalized; \(G\) need not be abelian.

(ii) By (i), \(B_\tau(k,k')=\xi_\tau(k)(k')\) is biadditive, and
\(B_\tau(k,k)=0\).

(iii) For \(x\in E\), \(k\in K\) we have \(xk=kx\), so
\(D\nu(x,k)-D\nu(k,x)=0\), and \(\rho^*\tau_0(x,k)=0=\rho^*\tau_0(k,x)\).

(iv) The dual of \(B_\tau^\sharp\) is \(-B_\tau^\sharp\), so by
Lemma~\ref{ab:duality} the image of \(B_\tau^\sharp\) is
\(\Ann(\ker B_\tau^\sharp)=\Ann(R_\tau)\). As \(\widehat K\) is abelian,
\(\xi_\tau\) kills commutators, so \(B_\tau^\sharp(c(g,h))=0\). From
\(s(g)s(h)=f(g,h)s(g+h)\) and (i),
\(\xi_\tau(s(g))+\xi_\tau(s(h))-\xi_\tau(s(g+h))=B_\tau^\sharp(f(g,h))\),
which vanishes on \(R_\tau\); so \(\bar\ell_\tau\) is a homomorphism.
Replacing \(s(g)\) by \(a\,s(g)\) changes \(\xi_\tau(s(g))\) by
\(B_\tau^\sharp(a)\in\Ann(R_\tau)\); an element \(a\,s(g)\) lies in
\(\ker\xi_\tau\) iff \(\xi_\tau(s(g))=-B_\tau^\sharp(a)\), and such an \(a\)
exists iff \(\bar\ell_\tau(g)=0\). Finally
\(G/H_\tau\cong\bar\ell_\tau(G)\le\widehat{R_\tau}\).
\end{proof}

\begin{lemma}[Central rows]
\label{abc:central-row}
Let \(\omega\) and \(\tau\) be as in Lemma~\ref{abc:xi}, and assume that
\(\tau_K\) is a coboundary. Then \(\xi_\tau\) vanishes on \(K\),
\(\eta(g)=\xi_\tau(s(g))\) is a homomorphism \(G\to\widehat K\), and
\(\omega-\mathcal L_\eta\) is a coboundary.
\end{lemma}

\begin{proof}
Lemma~\ref{ab:twisted-row}(ii), with the trivial action, gives \(\nu\),
a homomorphism \(\eta'\) and \(\tau_0\) with
\(\tau+D\nu=\rho^*\tau_0+C_{\eta'}\) and \(\omega=\mathcal L_{\eta'}+D\tau_0\). By
Lemma~\ref{abc:xi}(iii), \(\xi_\tau=\xi_{C_{\eta'}}\), and
\(\xi_{C_{\eta'}}(a\,s(g))(k)=\eta'(g)(k)-\eta'(0)(a)=\eta'(g)(k)\). Hence
\(\xi_\tau\) vanishes on \(K\) and \(\eta'=\eta\).
\end{proof}

\begin{lemma}[Normal form of the killed classes]
\label{abc:normal}
Let \(B\) be an alternating bicharacter of \(K\), \(\gamma\) a bicharacter
of \(K\) with \(\gamma(k,k')-\gamma(k',k)=B(k,k')\), and \(\ell:G\to\widehat K\)
with \(\ell_0=0\) and
\begin{equation}
 \ell_g+\ell_h-\ell_{g+h}=B^\sharp\bigl(f(g,h)\bigr)\qquad(g,h\in G).
 \label{abc:ell}
\end{equation}
Put
\[
 \begin{aligned}
 \sigma\bigl(a\,s(g),b\,s(h)\bigr)&=\ell_g(b)+\gamma(a,b)
  +\gamma\bigl(a+b,f(g,h)\bigr),\\
 \Theta(g,h,l)&=\ell_g\bigl(f(h,l)\bigr)+\gamma\bigl(f(h,l),f(g,h+l)\bigr)\\
  &\qquad-\gamma\bigl(f(g,h),f(g+h,l)\bigr).
 \end{aligned}
\]
\begin{enumerate}[label=\textup{(\roman*)}]
\item \(\sigma\) and \(\Theta\) are normalized, \(D\sigma=\rho^*\Theta\),
 \(\Theta\) is a cocycle, \(\sigma_K=\gamma\), and
 \(\xi_\sigma(a\,s(g))=\ell_g+B^\sharp(a)\). Thus \(E\) kills \([\Theta]\).
\item If \(\omega\) and \(\tau\) are as in Lemma~\ref{abc:xi}, \(B=B_\tau\)
 and \(\ell_g=\xi_\tau(s(g))\), then \eqref{abc:ell} holds and
 \(\omega-\Theta\) is a coboundary.
\end{enumerate}
Such a \(\gamma\) exists: in a basis \(e_1,\ldots,e_m\) of \(K\) put
\(\gamma(\sum_ax_ae_a,\sum_by_be_b)=\sum_{a<b}x_ay_bB(e_a,e_b)\).
\end{lemma}

\begin{proof}
(i) Normalization follows from \(\ell_0=0\) and \(f(0,h)=f(g,0)=0\). On
\(K\times K\), \(\sigma=\gamma\), and
\(\xi_\sigma(a\,s(g))(k)=\ell_g(k)+\gamma(a,k)-\gamma(k,a)\). For
\(x=a\,s(g)\), \(y=b\,s(h)\), \(z=c'\,s(l)\) write \(f_1=f(g,h)\),
\(f_2=f(h,l)\), \(f_3=f(g+h,l)\), \(f_4=f(g,h+l)\); the cocycle identity is
\(f_1+f_3=f_2+f_4\), and \(xy=(a+b+f_1)s(g+h)\), \(yz=(b+c'+f_2)s(h+l)\).
Expanding
\(D\sigma(x,y,z)=\sigma(y,z)-\sigma(xy,z)+\sigma(x,yz)-\sigma(x,y)\)
bilinearly: the terms in \(\ell\) give \(B(f_1,c')+\ell_g(f_2)\) by
\eqref{abc:ell}; the terms \(\gamma(a,b)\), \(\gamma(a,c')\),
\(\gamma(b,c')\) cancel; the terms with first argument \(a\) or \(b\) and
second argument among the \(f_i\) add up to multiples of
\(f_2+f_4-f_1-f_3=0\); the terms containing \(c'\) and an \(f_i\) add up to
\(\gamma(c',f_2-f_3+f_4)-\gamma(f_1,c')=-B(f_1,c')\); and the remaining
terms are \(\gamma(f_2,f_4)-\gamma(f_1,f_3)\). Hence \(D\sigma=\rho^*\Theta\),
and \(\Theta\) is a cocycle because \(\rho\) is onto.

(ii) Equation \eqref{abc:ell} is the computation in the proof of
Lemma~\ref{abc:xi}(iv). The cochain \(\tau-\sigma\) is normalized,
\(D(\tau-\sigma)=\rho^*(\omega-\Theta)\), and \((\tau-\sigma)_K\) is a
normalized cocycle of \(K\) with alternation \(B_\tau-B=0\), hence symmetric
and a coboundary (Lemma~\ref{ab:sym-cob}). By
Lemma~\ref{abc:central-row}, \(\omega-\Theta-\mathcal L_\eta\) is a coboundary with
\(\eta(g)=\xi_{\tau-\sigma}(s(g))=\ell_g-\ell_g=0\).

For the last assertion, \(\gamma(x,y)-\gamma(y,x)=B(x,y)\), and \(\gamma\) is
well defined because \(B(e_a,e_b)\) is killed by the orders of \(e_a\) and of
\(e_b\).
\end{proof}

Lemma~\ref{abc:normal} is a cochain-level form of the description of the
inflation kernel of a central extension through the differentials
\(d_2^{1,1}\) and \(d_3^{0,2}\) of the Lyndon--Hochschild--Serre spectral
sequence \cite{HochschildSerreOriginal}. Explicitly, with
\([f]\in H^2(G,K)\) the class of the extension,
\(d_2^{1,1}\colon\Hom(G,\widehat K)\to H^3(G,\T)\) sends \(\ell\) to
\(-[f]\smile\ell\), formed with the evaluation pairing
\(K\otimes\widehat K\to\T\) \cite[(2.4)]{BenDavidGinosar}, and
\(d_2^{0,2}\colon H^2(K,\T)\to H^2(G,\widehat K)\) sends the class of a
bicharacter with alternation \(B\) to the image of \([f]\) under
\(-B^\sharp\colon K\to\widehat K\)
\cite[Lemma~6.4 and Remark~6.5]{SawinWood} (stated there with coefficients
\(\Z/n\), where \(\exp(K)\mid n\); the second term of that lemma vanishes because
\(G\) acts trivially on \(K\)); both formulas hold up to a sign that depends
on the conventions. The alternating bicharacters
\(B\) of \(K\) form \(E_2^{0,2}=H^2(K,\T)\), and those admitting \(\ell\) with
\eqref{abc:ell} form \(E_3^{0,2}=\ker d_2^{0,2}\); for \(B=0\), \(\ell\) is a
homomorphism and, for \(\gamma=0\), \(\Theta=\mathcal L_\ell\). Thus
Lemma~\ref{abc:normal} shows directly that the inflation kernel consists of
the classes \([\Theta]\) attached to the \(B\in E_3^{0,2}\) and the \(\ell\)
of \eqref{abc:ell}, a cochain form of the statement that it is spanned by the
images of \(d_2^{1,1}\) and \(d_3^{0,2}\). For general extensions the
inflation kernel is described by
Huebschmann's crossed pairs \cite[Theorems~2 and~3]{HuebschmannCrossedPairs}
and by the seven-term sequence of Dekimpe, Hartl and Wauters
\cite{DHWSevenTerm}, whose maps Huebschmann identifies with spectral-sequence
maps \cite{HuebschmannExact}. We show below that every killed class is a
\emph{single} class \([\Theta]\), not a sum of such classes, and that it
lies in the image of one cup map \(c_H\) with \([G:H]\le|K|\).

\begin{lemma}[Alternation of \(\Theta\)]
\label{abc:alt}
In the setting of Lemma~\ref{abc:normal}(i), the commutator \(c\) takes
values in the radical of \(B\), and for \(x,y,w\in G\)
\[
 \sum_{\pi\in S_3}\operatorname{sgn}(\pi)\,\Theta(v_{\pi1},v_{\pi2},v_{\pi3})
 =\ell_x\bigl(c(y,w)\bigr)+\ell_y\bigl(c(w,x)\bigr)+\ell_w\bigl(c(x,y)\bigr),
\]
where \((v_1,v_2,v_3)=(x,y,w)\).
\end{lemma}

\begin{proof}
The left side of \eqref{abc:ell} is symmetric in \(g,h\), so
\(B^\sharp(c(g,h))=0\). In the sum, pair \(\pi\) with \(\pi\circ(2\,3)\)
for the first two terms of \(\Theta\) and with \(\pi\circ(1\,2)\) for the
third. Summing over the even \(\pi\), the first term gives the right side,
and the other two give \(\sum_{\mathrm{cyc}}\gamma(c(y,w),c(x,y+w))\), the sum
over the cyclic permutations of \((x,y,w)\). With \(A=c(x,y)\),
\(A'=c(y,w)\), \(A''=c(w,x)\), bilinearity gives \(c(x,y+w)=A-A''\),
\(c(y,w+x)=A'-A\), \(c(w,x+y)=A''-A'\), and the sum is
\(B(A',A)+B(A'',A')+B(A,A'')=0\), since \(A,A',A''\) lie in the radical of
\(B\).
\end{proof}

\begin{theorem}[Classes killed by central covers]
\label{abc:main}
Let \(\rho:E\twoheadrightarrow G\) be a finite cover with central kernel
\(K\) that kills \(\alpha=[\omega]\), and let \(\tau\) be a completion of
\(\omega\). Put \(H=H_\tau\), \(Q=G/H\), and let
\(\bar\ell_Q:Q\to\widehat{R_\tau}\) be the injection induced by
\(\bar\ell_\tau\). Then:
\begin{enumerate}[label=\textup{(\roman*)}]
\item \(\res_H\alpha=0\);
\item \(\alt\alpha=\psi\circ\kappa_H\), where
 \(\psi((y\wedge w)\otimes q)=\bar\ell_Q(q)\bigl(c(y,w)\bigr)\);
\item \(\alpha\in\im c_H\), and \([G:H]\le|R_\tau|\le|K|\).
\end{enumerate}
\end{theorem}

\begin{proof}
(i) Put \(N=\ker\xi_\tau\). By Lemma~\ref{abc:xi}(iv), \(\rho(N)=H\) and
\(N\cap K=R_\tau\), so \(\rho|_N:N\to H\) is a cover with central kernel
\(R_\tau\), completed by the restriction \(\tau_N\) of \(\tau\). On
\(R_\tau\), \(\tau_N\) is symmetric, hence a coboundary
(Lemma~\ref{ab:sym-cob}), and \(\xi_{\tau_N}=\xi_\tau|_N=0\); so
Lemma~\ref{abc:central-row}, applied to \(\rho|_N\), shows that
\(\omega|_H\) is a coboundary.

(ii) The map \((y,w,q)\mapsto\bar\ell_Q(q)(c(y,w))\) is additive in each
variable and vanishes for \(y=w\), so \(\psi\) is well defined. By
Lemma~\ref{abc:normal}(ii), \(\alpha=[\Theta]\) for \(B=B_\tau\) and
\(\ell_g=\xi_\tau(s(g))\). Since \(\alt\alpha=\alpha\circ\sh\), Lemma~\ref{abc:alt}
and \(c(G,G)\subseteq R_\tau\) give
\(\alt\alpha(x\wedge y\wedge w)=\bar\ell_\tau(x)(c(y,w))-\bar\ell_\tau(y)(c(x,w))
+\bar\ell_\tau(w)(c(x,y))=\psi(\kappa_H(x\wedge y\wedge w))\) by
\eqref{ab:koszul}.

(iii) By (ii), \(\alt\alpha\) vanishes on \(\ker\kappa_H\); with (i),
Theorem~\ref{ab:image} gives \(\alpha\in\im c_H\). The bound is
Lemma~\ref{abc:xi}(iv).
\end{proof}

\begin{corollary}
\label{abc:ecent}
For every finite abelian group \(G\) and every \(\alpha\in H^3(G,\T)\),
\(\ecent(G,\alpha)=\Kos(G,\alpha)\). In particular
\(\ecent(G,\alpha)=\crk(G,\alpha)\) if and only if
\(\Kos(G,\alpha)=\crk(G,\alpha)\).
\end{corollary}

\begin{proof}
Lemma~\ref{ab:central-rows}(i) gives \(\ecent\le\Kos\), and
Theorem~\ref{abc:main} gives \(\Kos(G,\alpha)\le|K|\) for every central cover
with kernel \(K\) killing \(\alpha\).
\end{proof}

\begin{corollary}[Minimal central covers are cup extensions]
\label{abc:minimal}
Let \(\rho:E\to G\) have central kernel \(K\) and kill \(\alpha\).
\begin{enumerate}[label=\textup{(\roman*)}]
\item If \(B_\tau\ne0\) for some completion \(\tau\), then
 \(\Kos(G,\alpha)\le|R_\tau|\le|K|/4\).
\item If \(|K|=\ecent(G,\alpha)\), then for every completion \(\tau\),
 \(\tau_K\) is a coboundary, \(\eta=\xi_\tau\circ s\) is a surjective
 homomorphism \(G\to\widehat K\), \(\alpha=[\mathcal L_\eta]\), and
 \(\alpha\in\im c_{\ker\eta}\) with \([G:\ker\eta]=|K|=\Kos(G,\alpha)\).
\item In the situation of (ii) put \(H=\ker\eta\) and \(Q=G/H\). Then
 \(\eta^\vee:K\to\widehat Q\), \(\eta^\vee(k)(\pi g)=\eta(g)(k)\), is an
 isomorphism, \(u=\eta^\vee\circ f\) satisfies \(c_H[u]=\alpha\), and
 \((a,g)\mapsto(\eta^\vee(a),g)\) is an isomorphism of extensions
 \(K\times_fG\to\widehat Q\times_uG\).
\end{enumerate}
\end{corollary}

\begin{proof}
(i) \(B_\tau\) induces a nondegenerate alternating bicharacter on
\(K/R_\tau\), and an alternating bicharacter of a cyclic group is zero, so
\(|K/R_\tau|\ge4\); apply Theorem~\ref{abc:main}. (ii) By (i) and
Corollary~\ref{abc:ecent}, \(B_\tau=0\), so \(\tau_K\) is symmetric, hence a
coboundary, and \(R_\tau=K\); Lemma~\ref{abc:central-row} gives
\(\alpha=[\mathcal L_\eta]\), and \(\bar\ell_\tau=\eta\), so
\(\Kos\le[G:\ker\eta]\le|K|=\Kos\). (iii) \(\eta^\vee\) is the transpose of
the isomorphism \(Q\to\widehat K\) induced by \(\eta\). The proof of
Lemma~\ref{ab:central-rows}(ii) gives \(\pi\smile u=\mathcal L_\eta\), and the
bijection \((a,g)\mapsto(\eta^\vee(a),g)\) carries the product of
\(K\times_fG\) to that of \(\widehat Q\times_uG\).
\end{proof}

\begin{corollary}[Covers with trivial outer action]
\label{abc:outer}
Let \(\rho:E\twoheadrightarrow G\) be a finite cover with kernel \(K\),
not necessarily abelian, that kills \(\alpha\in H^3(G,\T)\). Let
\(C=C_E(K)\) and \(G_1=\rho(C)\).
\begin{enumerate}[label=\textup{(\roman*)}]
\item \(G/G_1\) is isomorphic to a subgroup of \(\Out(K)\).
\item \(\Kos(G_1,\res_{G_1}\alpha)\le|Z(K)|\).
\item If \(E\) acts on \(K\) by inner automorphisms, that is, if
 \(E=CK\), then \(\Kos(G,\alpha)\le|Z(K)|\le|K|\).
\end{enumerate}
\end{corollary}

\begin{proof}
(i) Conjugation gives \(E\to\Aut(K)\) with kernel \(C\), mapping \(K\) onto
the inner automorphisms, so \(G/G_1\cong E/CK\) embeds in \(\Out(K)\).
(ii) \(\rho|_C:C\to G_1\) is onto, its kernel \(C\cap K=Z(K)\) is central in
\(C\), and it kills \(\res_{G_1}\alpha\); apply Theorem~\ref{abc:main}.
(iii) If \(E=CK\), then \(G_1=G\).
\end{proof}

Thus a cover that kills \(\alpha\) with a kernel of order less than
\(\Kos(G,\alpha)\) induces a nontrivial homomorphism \(G\to\Out(K)\); for
abelian \(K\), a nontrivial action of \(G\) on \(K\).

\begin{remark}[Vandermeulen's question for \(d=2\)]
\label{abc:vandermeulen}
In the formulation of \cite[\S1.4, (1.12)--(1.13), and footnote~5]{VandermeulenPerspectives}
an anomaly \(\alpha\in H^3(G,\T)\) is resolved by a triple
\((K,\mathfrak c,B)\): a finite abelian group \(K\), a class
\(\mathfrak c\in H^2(G,K)\) and \(B\in H^1(G,\widehat K)\) with
\(\mathfrak c\smile B=\alpha\); footnote~5 there asks for the least
\(|K|\). For finite abelian \(G\) acting trivially on \(K\), so that
\(B\in\Hom(G,\widehat K)\), this least order is \(\Kos(G,\alpha)\):
given such a triple, \(\mathfrak c\smile B\) is the class
\([\mathcal L_B]\) of Lemma~\ref{ab:twisted-row}(i) for a representative
\(f\) of \(\mathfrak c\), so \(\alpha\in\im c_{\ker B}\) with
\([G:\ker B]\le|K|\) by Lemma~\ref{ab:central-rows}(ii); conversely
\(\alpha=c_H[u]\) gives the triple \((\widehat{G/H},[u],\pi)\).
Corollary~\ref{abc:ecent} shows further that no central extension has a
smaller kernel, including those whose completions involve \(d_3^{0,2}\).

On the sign: with the usual formula
\((u\smile v)(g_1,\ldots,g_{a+b})=u(g_1,\ldots,g_a)\otimes
(g_1\cdots g_a)\,v(g_{a+1},\ldots,g_{a+b})\) for inhomogeneous cochains
\cite[Chapter~V, \S3]{Brown}, the cochain
\(\mathcal L_B(g,h,l)=B(g)\bigl(f(h,l)\bigr)\) is \(B\smile f\), formed
with the evaluation pairing \(\widehat K\otimes K\to\T\), and by graded
commutativity \(f\smile B\), formed with \(K\otimes\widehat K\to\T\), is
cohomologous to \((-1)^{2\cdot1}B\smile f=B\smile f\). So
\(\mathfrak c\smile B=[\mathcal L_B]\) in either order. A convention that
introduces a sign replaces \(\alpha\) by \(-\alpha\), and
\(\Kos(G,-\alpha)=\Kos(G,\alpha)\) because every \(\im c_H\) is a subgroup.

The formulation of \cite[\S1.4]{VandermeulenPerspectives} does not require
\(G\) to act trivially on \(K\), and the kernel of the triple constructed in
\cite[\S2.7]{Tachikawa} carries a nontrivial action in general. Allowing an
action, a triple amounts to an extension \(K\times_fG\) and a map \(\eta\)
satisfying \eqref{ab:crossed} with \([\mathcal L_\eta]=\alpha\), namely
\(\eta(g)(k)=b(g)(g\cdot k)\) for a crossed homomorphism \(b\) representing
\(B\) (Lemma~\ref{ab:twisted-row}), so the least \(|K|\) is
\(\etw(G,\alpha)\), defined before Proposition~\ref{arb:abelian-reduction}.
Thus \(\eab(G,\alpha)\le\etw(G,\alpha)\le\Kos(G,\alpha)\), with equality
\(\etw=\Kos\) when the Sylow subgroups of \(G\) have rank at most three
(Theorem~\ref{urb:rank-three}).
\end{remark}
\section{When the restriction index is the cost}
\label{ab:classif-section}

\subsection{The positive range}
\label{ab:positive-sub}

\begin{theorem}
\label{ab:positive}
Let \(G\) be finite abelian, \(\alpha\in H^3(G,\T)\), and let \(H\le G\)
satisfy \(\res_H\alpha=0\) and \([G:H]=\crk(G,\alpha)\). Assume that
\(\Lambda^3G\) has squarefree exponent, or that \(\alt\alpha=0\), or that
\(H\) is a direct summand of \(G\) or has cyclic quotient. Then
\(\alpha\in\im c_H\), and
\[
 \efin(G,\alpha)=\eab(G,\alpha)=\ecent(G,\alpha)=\crk(G,\alpha)=\Kos(G,\alpha),
\]
attained by a central extension of \(G\) by \(\widehat{G/H}\). If
\(\Lambda^3G\) has squarefree exponent, this holds for every class.
\end{theorem}

\begin{proof}
In the first and last cases \(\im c_H=\ker\res_H\) by
Theorem~\ref{ab:squarefree} and Corollary~\ref{ab:summand}; if
\(\alt\alpha=0\), the second condition of Theorem~\ref{ab:image} is empty.
So \(\alpha\in\im c_H\), and Lemma~\ref{ab:central-rows}(i) gives a central
extension by \(\widehat{G/H}\) that kills \(\alpha\). Now
\(\crk\le\efin\le\eab\le\ecent\le\Kos\le[G:H]=\crk\) by
Theorem~\ref{main:weighted-compression}, the definitions, and
Corollary~\ref{abc:ecent}.
\end{proof}

By Theorem~\ref{ab:squarefree} the squarefree range contains the cyclic
groups, the groups of rank at most two, the elementary abelian groups, the
groups \(\Z/p^a\oplus\Z/p^b\oplus(\Z/p)^k\), and their direct sums over
distinct primes. Outside it, \(\im c_H\ne\ker\res_H\) for some \(H\), but a
class in the difference may still cost its restriction index.

\begin{example}
\label{ab:smallest}
Let \(G=(\Z/p^2)^3\) with standard basis \(e_1,e_2,e_3\), so that
\(\Lambda^3G=\Z/p^2\,e_{123}\), \(e_{123}=e_1\wedge e_2\wedge e_3\), and
\(x\wedge y\wedge w=\det(x,y,w)\,e_{123}\). For \(H\le G\),
\eqref{ab:koszul} gives \(\ker\kappa_H=\{ye_{123}:yG\le H\}\). For
\(H=\langle e_1,pe_2,pe_3\rangle\), of index \(p^2\), the cocycle
\(t_{123}\) vanishes on \(H\), but \([t_{123}]\) has order \(p^2\) while
\(\im c_H\) is killed by \(p\) \eqref{ab:cup-elementary}; so
\([t_{123}]\in\ker\res_H\setminus\im c_H\). Nevertheless \([t_{123}]\) costs
\(\crk=p^2\): for the direct summand \(H'=\langle e_2,e_3\rangle\) and
\(\pi'(g)=g_1\), \(t_{123}=\pi'\smile u\) with \(u(h,l)=h_2l_3\), so
Theorem~\ref{ab:positive} applies. For \(p=2\) this is the smallest group
outside the squarefree range.
\end{example}

\subsection{Three invariant factors of order at least \texorpdfstring{\(p^2\)}{p\^{}2}}
\label{ab:converse}

Let \(p\) be a prime, \(2\le a_1\le a_2\le a_3\), \(n_k=p^{a_k}\), and
\(C=\Z/n_1\,e_1\oplus\Z/n_2\,e_2\oplus\Z/n_3\,e_3\). For \(x\in C\) we use the
representatives \(x_k\in\{0,\ldots,n_k-1\}\) and the reduction
\(\bar x\in\F_p^3\), and \(\beta\psi_k\) is the carry of the \(k\)-th
coordinate (Section~\ref{ab:homology}). Put
\begin{equation}
 w_C(x,y,z)=\frac{x_1y_2z_3}{p^2}
 +\frac{\bar x_1\,\beta\psi_3(y,z)+\bar x_2\,\beta\psi_2(y,z)}{p},
 \qquad \alpha_C=[w_C],
 \label{ab:converse-cocycle}
\end{equation}
a normalized cocycle; in the basis of Proposition~\ref{ab:structure},
\(\alpha_C=p^{a_1-2}[t_{123}]+p^{a_1-1}[\psi_1\smile\beta\psi_3]
+p^{a_2-1}[\psi_2\smile\beta\psi_2]\). Define \(q_C:\F_p^3\to\F_p\) by
\(q_C(x)=x_1x_3\) if \(a_2<a_3\); \(x_1x_3+x_2^2\) if \(a_2=a_3\) and
\(C\ne(\Z/4)^3\); and \(x_1x_3+x_2^2+x_1x_2x_3\) if \(C=(\Z/4)^3\). For
\(g\in C\) of order \(M\) put \(\Gamma(g)=\langle w_C,\gamma_M(g)\rangle\). If
\(g\) lies in a subgroup \(H\), then
\(\Gamma(g)=\langle\res_H\alpha_C,[\gamma_M(g)]\rangle\), so \(\Gamma(g)\ne0\)
implies \(\res_H\alpha_C\ne0\).

\begin{lemma}
\label{ab:converse-cyclic}
Let \(g\in C\) have order \(M\), and put \(\mu_k(g)=Mg_k/n_k\in\Z\). Then
\(\Gamma(g)=(\bar g_1\mu_3(g)+\bar g_2\mu_2(g))/p+\vartheta(g)\), where
\(\vartheta(g)=\bar g_1\bar g_2\bar g_3/2\) if \(C=(\Z/4)^3\) and
\(\vartheta(g)=0\) otherwise. Moreover:
\begin{enumerate}[label=\textup{(\roman*)}]
\item if \(g_ke_k\) has order less than \(M\), then \(p\mid\mu_k(g)\); if
 \(p\nmid g_k\) and \(M=n_k\), then \(\mu_k(g)=g_k\);
\item if \(\bar g_3\ne0\), then \(M=n_3\) and \(\Gamma(g)=q_C(\bar g)/p\).
\end{enumerate}
\end{lemma}

\begin{proof}
If \(g_k=p^vb\) with \(p\nmid b\), then \(g_ke_k\) has order \(p^{a_k-v}\),
which divides \(M\), and \(\mu_k(g)=(M/p^{a_k-v})b\); this gives (i). The
trilinear term contributes \(\binom M2g_1g_2g_3/p^2\). If \(M\le p\), every
\(g_k\) is divisible by \(p\) and the term is an integer; if \(p\) is odd and
\(M\ge p^2\), or \(p=2\) and \(M\ge8\), then \(p^2\mid\binom M2\); if \(p=2\)
and \(M=4\), the term is \(g_1g_2g_3/2\) modulo \(1\), and every \(g_k\) is
even unless \(n_k=4\). So it contributes \(\vartheta(g)\). By
Lemma~\ref{ab:bz}(iii), with \(\chi(x)=x_1/p\) and
\(\tilde\psi_3(x)=x_3/n_3\), the second term contributes
\(\bar g_1\mu_3(g)/p\), and likewise the third \(\bar g_2\mu_2(g)/p\).
(ii) If \(\bar g_3\ne0\), then \(g_3e_3\) has order \(n_3\), so \(M=n_3\)
and \(\mu_3(g)=g_3\); and \(\mu_2(g)=(n_3/n_2)g_2\) is \(g_2\) if
\(a_2=a_3\) and divisible by \(p\) otherwise.
\end{proof}

\begin{proposition}
\label{ab:converse-quotients}
If \(H\le C\) and \(C/H\) is cyclic of order \(p^2\), then
\(\res_H\alpha_C\ne0\).
\end{proposition}

\begin{proof}
The homomorphisms \(C\to\Z/p^2\) are \(\chi_c(g)=c_1g_1+c_2g_2+c_3g_3\bmod
p^2\), \(c\in\Z^3\), onto iff \(\bar c\ne0\); so \(H=\ker\chi_c\). Reduction
modulo \(p\) maps \(H\) onto the plane
\(P=\{x:\bar c_1x_1+\bar c_2x_2+\bar c_3x_3=0\}\): for \(x\in P\), choose
\(k\) with \(\bar c_k\ne0\), lifts \(x_l\) with \(\sum c_lx_l=ps\), and
\(c'c_k\equiv1\pmod p\); then \(\sum_lx_le_l-psc'e_k\in H\) reduces to
\(x\). It suffices to find \(g\in H\) with \(\Gamma(g)\ne0\).

\emph{Case 1: \(P\) is not \(\{x_3=0\}\), not \(\{x_1=0\}\) when
\(a_2<a_3\), and not \(\{x_1=x_2\}\) when \(p=2\) and \(a_2=a_3\ge3\).}
Then \(P\cap\{x_3=0\}=\F_pv\), and the vectors of \(P\) with \(x_3=1\) are
the \(w+\xi v\), \(\xi\in\F_p\). By Lemma~\ref{ab:converse-cyclic}(ii) it suffices to find
\(x\in P\) with \(x_3\ne0\) and \(q_C(x)\ne0\). (a) If \(a_2<a_3\),
\(q_C=x_1x_3\); \(P\) meets \(\{x_1=0\}\) and \(\{x_3=0\}\) in lines, with
\(2p-1<p^2\) points together. (b) If \(a_2=a_3\) and \(p\) is odd, the polar
form of \(q_C\) has determinant \(-2\ne0\); a nondegenerate ternary form has
no totally isotropic plane, so
\(f(\xi)=q_C(w+\xi v)=q_C(w)+\xi\,b_C(v,w)+\xi^2q_C(v)\) is a
nonzero polynomial of degree at most two and has a non-root in \(\F_p\).
(c) If \(p=2\) and \(a_2=a_3\ge3\), \(q_C(x)=x_1+x_2\) when \(x_3=1\); if it
vanished at \(w\) and \(w+v\), then \(v=(1,1,0)\), \(w_1=w_2\) and
\(P=\{x_1=x_2\}\). (d) If \(C=(\Z/4)^3\), \(q_C(x)=x_1+x_2+x_1x_2\) when
\(x_3=1\), which vanishes only at \(x_1=x_2=0\), so not at both \(w\) and
\(w+v\).

\emph{Case 2: \(P=\{x_3=0\}\)}, that is, \(p\mid c_1,c_2\), \(p\nmid c_3\).
Write \(c_i\equiv pr_i\pmod{p^2}\), \(r_i\in\{0,\ldots,p-1\}\), \(i=1,2\),
and \(c'c_3\equiv1\pmod{p^2}\). If \(a_3\le a_2+1\), put
\(g=e_2-pr_2c'e_3\): then \(\chi_c(g)=0\), \(M=n_2\), \(\mu_2(g)=1\),
\(\bar g_1=0\), and \(\Gamma(g)=1/p\). If \(a_3\ge a_2+2\) and \(r_2=0\),
\(g=e_2\in H\) has \(\Gamma(g)=1/p\). If \(a_3\ge a_2+2\) and \(r_2\ne0\),
choose \(t\in\{0,1\}\) with \(r_1+r_2t\not\equiv0\) and
\(s\in\{1,\ldots,p-1\}\) with \(sc_3\equiv-(r_1+r_2t)\pmod p\), and put
\(g=e_1+te_2+pse_3\in H\); then \(M=n_3/p>n_2\), \(\mu_3(g)=s\),
\(p\mid\mu_2(g)\), \(\vartheta(g)=0\), and \(\Gamma(g)=s/p\ne0\).

\emph{Case 3: \(a_2<a_3\) and \(P=\{x_1=0\}\).} Write
\(c_2\equiv pr_2\pmod{p^2}\) and choose \(t\) with \(tc_1\equiv-r_2\pmod p\);
then \(g=e_2+pte_1\in H\), \(M=n_2\), \(\mu_2(g)=1\), \(\bar g_1=0\), and
\(\Gamma(g)=1/p\).

\emph{Case 4: \(p=2\), \(a_2=a_3\ge3\), \(P=\{x_1=x_2\}\)}, so \(c_1,c_2\) are
odd and \(c_3\) even. Write \(c_1+c_2\equiv2r\pmod4\) and put
\(g=e_1+(1+2r)e_2\); then \(\chi_c(g)\equiv2r(1+c_2)\equiv0\pmod 4\),
\(M=n_2\), \(\mu_2(g)\) is odd, \(\mu_3(g)=0\), and \(\Gamma(g)=1/2\).
\end{proof}

The lower bound uses the following elementary lemma.

\begin{lemma}[Elementary groups acting on cyclic groups]
\label{arb:cyclic-module}
Let \(P\) be an elementary abelian \(p\)-group acting on a cyclic
\(p\)-group \(N\), and \(\lambda\in Z^1(P,N)\). Then \(p[\lambda]=0\) in
\(H^1(P,N)\).
\end{lemma}

\begin{proof}
Each \(g\in P\) acts by a unit \(w(g)\) with \(w(g)^p=1\), and
\(0=\lambda(pg)=\sum_{i<p}w(g)^i\lambda(g)\). Let \(p\) be odd. The
\(p\)-elements of \((\Z/p^k)^\times\) lie in \(1+p\Z\); for \(w=1+pt\),
\(\sum_{i<p}w^i=\sum_{j\ge0}\binom p{j+1}(pt)^j\equiv p\pmod{p^2}\), because
\(p\mid\binom p2\). So \(p\lambda(g)=0\) for every \(g\). Let \(p=2\). If
\(w(g)\equiv1\pmod4\) for all \(g\), then \(1+w(g)=2\cdot\)unit and
\(2\lambda(g)=0\). Otherwise choose \(x\) with \(w(x)\equiv3\pmod4\);
comparing \(\lambda(x+g)\) with \(\lambda(g+x)\) gives
\((w(x)-1)\lambda(g)=(w(g)-1)\lambda(x)\), and \(w(x)-1=2u\) with \(u\) a
unit, so \(2\lambda(g)=w(g)\varphi-\varphi\) with
\(\varphi=u^{-1}\lambda(x)\).
\end{proof}

\begin{theorem}[Three invariant factors of order at least \(p^2\)]
\label{ab:converse-class}
Let \(p\) be a prime and \(2\le a_1\le a_2\le a_3\). Then
\(\ord\alpha_C=\crk(C,\alpha_C)=p^2\) and
\(\efin(C,\alpha_C)=\eab(C,\alpha_C)=\ecent(C,\alpha_C)=\Kos(C,\alpha_C)=p^3\).
More precisely:
\begin{enumerate}[label=\textup{(\roman*)}]
\item \(w_C\) vanishes identically on \(H_0=\langle pe_1,pe_2,e_3\rangle\),
 a subgroup of index \(p^2\);
\item \(\alpha_C\notin\im c_H\) whenever \([C:H]\le p^2\);
\item \(H_1=\langle p^2e_1,pe_2,e_3\rangle\) is the kernel of
 \(\pi_1:C\to Q_1=\Z/p^2\times\Z/p\), \(\pi_1(g)=(g_1\bmod p^2,g_2\bmod p)\);
 identifying \(\widehat{Q_1}\) with \(Q_1\) through
 \(\langle(q_1,q_2),(s,t)\rangle=sq_1/p^2+tq_2/p\), the cochain
 \begin{equation}
  u(h,l)=\bigl(h_2l_3+p\,\beta\psi_3(h,l),\ \beta\psi_2(h,l)\bigr)
  \label{ab:converse-u}
 \end{equation}
 is a normalized cocycle with \(\pi_1\smile u=w_C\), so
 \(\alpha_C=c_{H_1}[u]\);
\item \(p^3\) divides the kernel order of every finite cover of \(C\)
 killing \(\alpha_C\).
\end{enumerate}
\end{theorem}

\begin{proof}
\emph{The order.} The carry terms vanish on \(s_3(e_1,e_2,e_3)\)
(Lemma~\ref{ab:bz}(iii)), so \(\langle w_C,s_3(e_1,e_2,e_3)\rangle=1/p^2\);
and \(p^2w_C=0\).

\emph{(i) and \(\crk\).} On \(H_0\) the integers \(x_1,y_2\) are divisible
by \(p\) and \(\bar x_1=\bar x_2=0\). Conversely \(\res_H\alpha_C=0\) gives
\([C:H]\alpha_C=\cor\res_H\alpha_C=0\), so \(p^2\mid[C:H]\).

\emph{(ii)} If \(\alpha_C\in\im c_H\) and \([C:H]\le p^2\), then
\([C:H]=p^2\); if \(C/H\cong(\Z/p)^2\), \eqref{ab:cup-elementary} gives
\(p\alpha_C=0\), and if \(C/H\) is cyclic,
Proposition~\ref{ab:converse-quotients} gives \(\res_H\alpha_C\ne0\).

\emph{(iii)} The first coordinate of \(u\) is a bilinear form modulo \(p^2\)
plus \(p\) times an integral cocycle, the second an integral cocycle modulo
\(p\), and \((\pi_1\smile u)(g,h,l)=g_1(h_2l_3+p\,\beta\psi_3(h,l))/p^2
+g_2\,\beta\psi_2(h,l)/p=w_C(g,h,l)\). With (ii), \(\Kos(C,\alpha_C)=p^3\).

\emph{(iv) and the costs.} Let a cover with kernel \(K\) kill \(\alpha_C\).
By Lemma~\ref{ab:primary}(iii) a Sylow \(p\)-subgroup of the total group
gives a cover \(\rho':E'\to C\) killing \(\alpha_C\) with kernel \(K'\) of
order \(|K|_p\), and \(|K|_p\ge\crk=p^2\) by
Theorem~\ref{main:weighted-compression}. Suppose \(|K'|=p^2\). By
Proposition~\ref{ab:rigidity} and Remark~\ref{ab:block-action}, \(K'\) is
abelian, \(\alpha_C=[\mathcal L_\eta]\), the stabilizer \(L\) of \(0\) has index
\(p^2\) and kills \(\alpha_C\), and \(P=C/L\) acts simply transitively on
\(N=\widehat{K'}\), with a bijective crossed homomorphism
\(\bar\lambda:P\to N\) induced by \(\lambda(g)=g\cdot\eta(g)\). If \(P\) is
cyclic, Corollary~\ref{ab:summand} gives \(\alpha_C\in\im c_L\), contrary to
(ii). If \(P\cong(\Z/p)^2\), then \(p[\bar\lambda]=0\) in \(H^1(P,N)\), by
Lemma~\ref{arb:cyclic-module} if \(N\) is cyclic and because \(pN=0\)
otherwise. (For odd \(p\) the cyclic case does not occur: identifying \(N\)
with \(\Z/p^2\), the element of \(P\) sending \(0\) to \(1\) is
\(x\mapsto ux+1\) with \(u\equiv1\pmod p\), as \(P\) is a \(p\)-group,
and its \(p\)-th power sends \(0\) to \(\sum_{i<p}u^i\equiv p\pmod{p^2}\), as
in the proof of Lemma~\ref{arb:cyclic-module}; so it has order \(p^2\).
Thus Lemma~\ref{arb:cyclic-module} is needed here only for \(p=2\).)
Inflating to \(C\), \(p\lambda\) is principal, and
\(p\alpha_C=0\) by Lemma~\ref{ab:twisted-row}(iii), a contradiction. Hence
\(|K|_p\ge p^3\). So \(\efin(C,\alpha_C)\ge p^3\), and
\(\efin\le\eab\le\ecent\le\Kos=p^3\).
\end{proof}

\begin{lemma}
\label{ab:summand-reduction}
Let \(G=C\oplus C'\) be finite abelian, \(\alpha'\in H^3(C,\T)\) and
\(\alpha=\pr_C^*\alpha'\). Then \(\crk(G,\alpha)=\crk(C,\alpha')\),
\(\Kos(G,\alpha)=\Kos(C,\alpha')\), and \(e(G,\alpha)=e(C,\alpha')\) for
\(e\in\{\efin,\eab,\ecent\}\).
\end{lemma}

\begin{proof}
If \(H\le C\) kills \(\alpha'\), then \(H\oplus C'\) kills \(\alpha\), with
the same index; if \(H'\le G\) kills \(\alpha\), then \(H'\cap C\) kills
\(\alpha'=\res_C\alpha\), and \([C:H'\cap C]\le[G:H']\). A cover
\(\rho:E\to G\) killing \(\alpha\) restricts to \(\rho^{-1}(C)\to C\), with
the same kernel, killing \(\alpha'\); conversely \(E_C\to C\) killing
\(\alpha'\) gives \(E_C\times C'\to G\). These constructions preserve
abelian and central kernels. For \(\Kos\), use \(\ecent=\Kos\)
(Corollary~\ref{abc:ecent}).
\end{proof}

\begin{theorem}[Classification]
\label{ab:classification}
For a finite abelian group \(G\) the following are equivalent.
\begin{enumerate}[label=\textup{(\roman*)}]
\item \(\efin(G,\alpha)=\crk(G,\alpha)\) for every \(\alpha\in H^3(G,\T)\).
\item \(\Lambda^3G\) has squarefree exponent.
\item For every prime \(p\), the Sylow subgroup \(G_p\) has at most two
 invariant factors of order at least \(p^2\).
\item \(\im c_H=\ker\res_H\) for every subgroup \(H\le G\).
\end{enumerate}
When they hold, \(\efin=\eab=\ecent=\crk=\Kos\) for every class. When
(iii) fails for a prime \(p\), some \(\alpha\) has
\(\crk(G,\alpha)=p^2<p^3=\efin(G,\alpha)=\eab(G,\alpha)=\ecent(G,\alpha)
=\Kos(G,\alpha)\).
\end{theorem}

\begin{proof}
Theorem~\ref{ab:squarefree} gives (ii)\(\Leftrightarrow\)(iii)\(\Leftrightarrow\)(iv),
and Theorem~\ref{ab:positive} gives (ii)\(\Rightarrow\)(i) with the equalities.
If (iii) fails for \(p\), then \(G=C\oplus C'\) with \(C\) as in
Subsection~\ref{ab:converse}, and \(\alpha=\pr_C^*\alpha_C\) has the stated
invariants by Lemma~\ref{ab:summand-reduction} and
Theorem~\ref{ab:converse-class}; in particular (i) fails.
\end{proof}
\section{A class on \texorpdfstring{\((\Z/8)^3\)}{(Z/8)\^{}3} whose cost is four times its restriction index}
\label{zc:section}

In this section \(G=(\Z/8)^3\) with basis \(e_1,e_2,e_3\), and
\(\beta\psi_j\) is the carry of the \(j\)-th coordinate. For an odd integer
\(u\) put
\begin{equation}
 \begin{gathered}
 \alpha_u=u[t_{123}]+4\sum_{1\le i\le j\le3}[\psi_i\smile\beta\psi_j],\\
 \omega_u(g,h,l)=\frac{u\,g_1h_2l_3}{8}
 +\frac12\sum_{1\le i\le j\le3}g_i\,\beta\psi_j(h,l),
 \end{gathered}
 \label{zc:class}
\end{equation}
so that \(\omega_u\) is a normalized representative of \(\alpha_u\) and
\(\alt\alpha_u(x\wedge y\wedge z)=u\det(x,y,z)/8\); in particular
\(\alpha_u\) and \(\alt\alpha_u\) have order \(8\). We show that these
classes cost four times their restriction index
(Theorem~\ref{zc:main}). The proof is by hand and illustrates, for
\(p=2\), the methods of Sections~\ref{block:section}
and~\ref{abc:section}.

\begin{lemma}
\label{zc:killers}
\begin{enumerate}[label=\textup{(\roman*)}]
\item For \(g\in G\) of order \(m\), \(\langle\omega_u,\gamma_m(g)\rangle\)
 is \(1/2\) if \(g\notin2G\) and \(0\) if \(g\in2G\).
\item If \(\res_H\alpha_u=0\), then \(H\le2G\). Hence
 \(\crk(G,\alpha_u)=8\), \(2G\) is the only subgroup of index \(8\) killing
 \(\alpha_u\), and every subgroup of index at most \(16\) killing
 \(\alpha_u\) contains \(4G\).
\item \(\Kos(G,\alpha_u)=32\).
\end{enumerate}
\end{lemma}

\begin{proof}
(i) For \(g\notin2G\), \(m=8\). By Lemma~\ref{ab:bz}(iii) the second term
of \(\omega_u\) contributes \(4\sum_{i\le j}g_ig_j/8\), and the first
contributes \(\binom82ug_1g_2g_3/8\equiv g_1g_2g_3/2\). Modulo \(2\),
\(\sum_{i\le j}g_ig_j+g_1g_2g_3=1-\prod_i(1-g_i)=1\), as some \(g_i\) is odd.
If \(g\in2G\), all \(g_i\) are even, \(m\le4\), and both contributions are
integers.

(ii) If \(g\in H\setminus2G\), (i) gives \(\res_H\alpha_u\ne0\). The cocycle
\(\omega_u\) vanishes on \((2G)^3\), and an index-two subgroup of
\(2G\cong(\Z/4)^3\) contains \(4G\).

(iii) Let \(\pi(g)=(g_1\bmod8,g_2\bmod2,g_3\bmod2)\in
Q=\Z/8\times\Z/2\times\Z/2\), identify \(\widehat Q\) with \(Q\) by
\(\langle(q_1,q_2,q_3),(s,t,v)\rangle=sq_1/8+tq_2/2+vq_3/2\), and put
\(U=\bigl(uh_2l_3+4(\beta\psi_1+\beta\psi_2+\beta\psi_3),\,
\beta\psi_2+\beta\psi_3,\,\beta\psi_3\bigr)\). As in
Theorem~\ref{ab:converse-class}(iii), \(U\) is a normalized cocycle and
\(\pi\smile U=\omega_u\); so \(\Kos\le[G:\ker\pi]=32\). Conversely, if
\(\alpha_u\in\im c_H\) with \([G:H]\le16\), then \(4G\le H\) by (ii), and
\eqref{ab:cup-elementary} gives \(4\alpha_u=0\), a contradiction.
\end{proof}

\begin{lemma}
\label{zc:aut}
Let \(K=\Z/8\,e\oplus\Z/2\,f\). Every automorphism \(A\) of \(K\) satisfies
\(A^4=1\) and acts on \(2K=\langle2e\rangle\) as \(\pm1\). Put
\(N_4(A)=1+A+A^2+A^3\). Then \(N_4(A)=4\) if \(A|_{2K}=1\) and
\(N_4(A)=0\) if \(A|_{2K}=-1\). The same holds for the transposed
automorphism of \(\widehat K\).
\end{lemma}

\begin{proof}
Let \(A|_{2K}=1\) and \(M=A-1\). Then \(2M=0\), so \(M(K)\le K[2]\) and
\(M(2K)=0\). Writing \(A(e)=ae+\delta_1f\), \(A(f)=4\delta_2e+f\) with
\(a\equiv1\pmod4\), one finds \(M^2(e)=4\delta_1\delta_2e\), \(M^2(f)=0\), so
\(M^3=0\), \(N_4(A)=4+6M+4M^2+M^3=4\) and \(A^4=1\). If \(A|_{2K}=-1\), then
\(C=-A\) is of the first kind, \(C^2=1+M^2\) with \(M=C-1\), and
\(N_4(A)=(1-C)(1+C^2)=-M(2+M^2)=0\), \(A^4=C^4=1\). Finally
\(N_4(A^{\mathsf T})=N_4(A)^{\mathsf T}\).
\end{proof}

\begin{lemma}
\label{zc:affine}
\begin{enumerate}[label=\textup{(\alph*)}]
\item No abelian group of exponent dividing \(4\) acts simply transitively
 on \(\Z/16\) by affine maps \(x\mapsto vx+b\).
\item An elementary abelian group of affine maps of \(\Z/16\) acting freely
 has order at most \(4\).
\item No elementary abelian group acts simply transitively on \(\Z/8\) by
 affine maps.
\end{enumerate}
\end{lemma}

\begin{proof}
(a) Let \(r_b\) be the element with \(r_b(0)=b\). If
\(r_1=(x\mapsto v_1x+1)\), then \(r_1^4(0)=(1+v_1)(1+v_1^2)\equiv0\pmod{16}\),
and \(1+v_1^2\equiv2\pmod8\) forces \(v_1\equiv7\pmod8\). The map
\(x\mapsto vx+2\) commutes with \(r_1\) only if \(v=2v_1-1\equiv13\pmod{16}\),
and then \(r_2^4(0)=2(1+13)(1+13^2)\equiv8\pmod{16}\), so \(r_2\) has order
\(8\). (b) A fixed-point-free affine involution of \(\Z/16\) is
\(x\mapsto x+8\) or \(x\mapsto-x+b\) with \(b\) odd (the involutions
\(x\mapsto7x+b\) and \(x\mapsto9x+b\) have fixed points), and the product of
\(x\mapsto-x+b\) and \(x\mapsto-x+b'\) is \(x\mapsto x+(b-b')\), which must
be the identity or \(x\mapsto x+8\). (c) The elements sending \(0\) to \(1\)
and to \(3\) are involutions \(x\mapsto ux+b\) with \(b\) odd, which forces
\(u=-1\); but \(x\mapsto-x+1\) and \(x\mapsto-x+3\) do not commute.
\end{proof}

\begin{lemma}[A central lift of \(4x\)]
\label{zc:trick}
Let \(\alpha\in H^3(G,\T)\) with \(\alt\alpha\) of order \(8\), and let
\(\rho:E\twoheadrightarrow G\) be a finite cover with abelian kernel \(K\),
on which \(G\) acts by conjugation, \(h\mapsto A_h\). Assume that for every
normalized section \(s\), with factor set \(f\), there is \(\eta\)
satisfying \eqref{ab:crossed} with \(\alpha=[\mathcal L_\eta]\) and \(\eta(4G)=0\).
Then \(N_4(A_x)\ne0\) for every \(x\in G\setminus2G\).
\end{lemma}

\begin{proof}
Suppose \(x\notin2G\) and \(N_4(A_x)=0\). Then \(x\) is part of a basis
\(x,y,z\) of \(G\), and \(A_x^4=1+(A_x-1)N_4(A_x)=1\). Choose a normalized
section with \(s(4x)=s(x)^4\), and \(f\), \(\eta\) as in the hypothesis. For
\(e'\in E\) the commutator \(d=[s(x),e']\) lies in \(K\), and induction gives
\(s(x)^me's(x)^{-m}=(\sum_{t<m}A_x^td)e'\); so
\([s(x)^4,e']=N_4(A_x)d=0\), and \(s(4x)\) is central in \(E\). Put
\(c(a,b)=f(a,b)-f(b,a)=[s(a),s(b)]\). Grouping the six terms of
\(\langle \mathcal L_\eta,s_3(4x,y,z)\rangle\) by their first entry,
\[
 \alt\alpha(4x\wedge y\wedge z)=\eta(4x)\bigl(c(y,z)\bigr)
 +\eta(y)\bigl(c(z,4x)\bigr)+\eta(z)\bigl(c(4x,y)\bigr)=0,
\]
since \(\eta(4x)=0\) and \(s(4x)\) is central. But
\(\alt\alpha(4x\wedge y\wedge z)=4\alt\alpha(x\wedge y\wedge z)\ne0\),
because \(x\wedge y\wedge z\) generates \(\Lambda^3G\cong\Z/8\).
\end{proof}

\begin{proposition}
\label{zc:sixteen}
Let \(\alpha\in H^3(G,\T)\) be a class such that \(\alt\alpha\) has order
\(8\), \(\crk(G,\alpha)\ge8\), and every subgroup of index at most \(16\)
killing \(\alpha\) contains \(4G\). Let \(\rho:E\twoheadrightarrow G\) be a
finite cover with kernel \(K\) of order \(16\) killing \(\alpha\). Then
\(K\cong\Z/16\), and the action \(g*\chi=g\cdot(\chi+\eta(g))\) of
Remark~\ref{ab:block-action} has two orbits of size \(8\).
\end{proposition}

\begin{proof}
\emph{Reduction to twisted rows.} For every completion \(\tau\),
Theorem~\ref{main:weighted-compression} gives \(16=\sum_j[G:L_j]d_j^2\) with
\([G:L_j]\ge8\), so all \(d_j=1\); as in the proof of
Proposition~\ref{ab:rigidity}(i), \(K\) is abelian and \(\tau_K\) is a
coboundary. Hence, for every normalized section, with factor set \(f\),
Lemma~\ref{ab:twisted-row}(ii) gives \(\eta\) with \(\alpha=[\mathcal L_\eta]\). By
Lemma~\ref{ab:twisted-row}(i), \(C_\eta+\rho^*b_0\) is a completion; by
Remark~\ref{ab:block-action} and Theorem~\ref{thm:block-vanishing} the
stabilizers of \(g*\chi\) kill \(\alpha\). They have index at most \(16\),
so they contain \(4G\); in particular \(\eta(4G)=0\). Since
\(\exp(K)\alpha=0\) and \(\alpha\) has order \(8\), \(K\) is \(\Z/16\) or
\(\Z/8\times\Z/2\).

\emph{The case \(K\cong\Z/8\times\Z/2\).} Let \(A_h\) be the action of \(h\)
on \(K\) and \(h^{\mathsf T}\) the transposed action on \(\widehat K\), so
that \eqref{ab:crossed} reads \(\eta(g+h)=\eta(h)+h^{\mathsf T}\eta(g)\) and
\(\eta(4g)=N_4(g^{\mathsf T})\eta(g)\). By Lemma~\ref{zc:aut},
\(\sigma(h)=A_h|_{2K}\) is a homomorphism \(G\to\{\pm1\}\), trivial on
\(2G\). If \(\sigma\) were trivial, Lemma~\ref{zc:aut} would give
\(4\eta(g)=\eta(4g)=0\), hence \(4\alpha=0\). So \(\sigma(x)=-1\) for some
\(x\notin2G\), and \(N_4(A_x)=0\), contrary to Lemma~\ref{zc:trick}.

\emph{The case \(K\cong\Z/16\).} If the action were transitive,
\(G/G_\eta\), of exponent dividing \(4\) because \(4G\le G_\eta\), would act
simply transitively on \(\widehat K\cong\Z/16\) by affine maps, contrary to
Lemma~\ref{zc:affine}(a). The orbits have at least \(\crk(G,\alpha)\ge8\)
points, so there are two orbits of size \(8\).
\end{proof}

\begin{theorem}
\label{zc:main}
For every odd \(u\), \(\crk(G,\alpha_u)=8\) and
\(\efin(G,\alpha_u)=\eab(G,\alpha_u)=\ecent(G,\alpha_u)=\Kos(G,\alpha_u)=32\).
\end{theorem}

\begin{proof}
By Lemma~\ref{ab:primary}(iv), Corollary~\ref{abc:ecent} and
Lemma~\ref{zc:killers}, \(\efin\) is \(8\), \(16\) or \(32\) and is attained
by a cover by a \(2\)-group; it suffices to exclude kernels of order \(8\)
and \(16\).

\emph{Order \(8\).} By Proposition~\ref{ab:rigidity}, \(K\) is abelian,
\(\alpha_u=[\mathcal L_\eta]\), and the stabilizer \(G_\eta\) has index \(8\) and
kills \(\alpha_u\), so \(G_\eta=2G\). Since \(\exp(K)\alpha_u=0\),
\(K\cong\Z/8\). By Remark~\ref{ab:block-action}, \((\Z/2)^3\cong G/2G\) acts
simply transitively on \(\Z/8\) by affine maps, contrary to
Lemma~\ref{zc:affine}(c).

\emph{Order \(16\).} By Lemma~\ref{zc:killers}(ii) and
Proposition~\ref{zc:sixteen}, \(K\cong\Z/16\) with two orbits of size \(8\).
Their stabilizers have index \(8\) and kill \(\alpha_u\), so they equal
\(2G\), and \(G/2G\cong(\Z/2)^3\) acts freely on \(\Z/16\) by affine maps,
contrary to Lemma~\ref{zc:affine}(b).
\end{proof}

The function \(\bar g\mapsto\sum_{i\le j}g_ig_j+g_1g_2g_3\) of
Lemma~\ref{zc:killers}(i) is nonzero on all of \(\F_2^3\setminus0\), which
forces every killer of index at most \(16\) into \(2G\). Its cubic term
comes from the trilinear part, because \(\binom82/8\) is not an integer; for
odd moduli the trilinear part contributes nothing to these invariants. By
Lemma~\ref{ab:summand-reduction}, the ratio \(\efin/\crk=4\) occurs on every
finite abelian group having \((\Z/8)^3\) as a direct summand.
\section{The Koszul index in rank at most three}
\label{gap:section}

By Corollary~\ref{abc:ecent}, \(\Kos(G,\alpha)\) is the cost of \(\alpha\)
over central kernels. In this section we compute it when the Sylow
subgroups of \(G\) have rank at most three, and compare it with
\(\crk(G,\alpha)\). When \(G\) is a \(p\)-group of rank three we fix a basis
\(e_1,e_2,e_3\) of orders \(n_1\mid n_2\mid n_3\), put \(n_1=p^{k_1}\) and
\(e_{123}=e_1\wedge e_2\wedge e_3\); then \(\Lambda^3G=\Z/n_1\,e_{123}\) and
\(\exp\Lambda^3G=p^{k_1}\). For a class \(\alpha\) we write
\(o(\alpha)=\ord(\alt\alpha)\), and for \(H\le G\) we write
\(e(H)=\exp(G/H)\).

\subsection{The cup image is cut out by an exponent}

\begin{lemma}[The Koszul kernel in rank three]
\label{gap:koszul-kernel}
Let \(G\) be an abelian \(p\)-group of rank three and \(H\le G\). Then
\(\ker\kappa_H=\gcd(n_1,e(H))\,\Lambda^3G\).
\end{lemma}

\begin{proof}
Put \(Q=G/H\), \(e=e(H)\), \(g=\gcd(n_1,e)\). By \eqref{ab:koszul}, for
\(y\in\Z/n_1\), \(\kappa_H(ye_{123})\) has the components \(y\pi(e_1)\),
\(-y\pi(e_2)\), \(y\pi(e_3)\) in the summands \(Q/n_{bc}Q\) of
\(\Lambda^2G\otimes Q\). If \(g\mid y\), then either \(g=e\) and every
\(y\pi(e_a)\) vanishes, or \(g=n_1\) and \(y=0\). Conversely let
\(ye_{123}\in\ker\kappa_H\) with \(g\nmid y\), let \(p^v\) be the exact power
of \(p\) dividing \(y\), and \(o=p^{v+1}\). Then \(o\mid g\), so \(Q\) maps
onto \(\Z/o\); let \(\chi\) be the composite \(G\to Q\to\Z/o\). Every
\(n_{bc}\) is divisible by \(o\), so \(y\chi(e_a)=0\) in \(\Z/o\) for all
\(a\), and some \(\chi(e_a)\) is a unit; hence \(o\mid y\), a contradiction.
\end{proof}

\begin{theorem}[The cup image in rank at most three]
\label{gap:image3}
Let \(G\) be a finite abelian group whose Sylow subgroups have rank at most
three. Then \(\im c_H=\ker\res_H\cap H^3(G,\T)[\exp(G/H)]\) for every
\(H\le G\).
\end{theorem}

\begin{proof}
The inclusion \(\subseteq\) is \eqref{ab:cup-elementary}. Let \(G\) be a
\(p\)-group. In rank at most two, \(\Lambda^3G=0\) and
Theorem~\ref{ab:image} gives \(\im c_H=\ker\res_H\). In rank three, if
\(\res_H\alpha=0\) and \(e(H)\alpha=0\), then \(\gcd(n_1,e(H))\) kills
\(\alt\alpha\), which therefore vanishes on \(\ker\kappa_H\)
(Lemma~\ref{gap:koszul-kernel}), and Theorem~\ref{ab:image} applies. In
general, write \(\alpha=\sum_p\pr_p^*\alpha_p\) (Lemma~\ref{ab:primary}),
\(H=\bigoplus_pH_p\), \(Q_p=G_p/H_p\). The hypotheses pass to
\((G_p,H_p,\alpha_p)\), so \(\alpha_p=c_{H_p}[u_p]\); with
\(\iota_p:\widehat{Q_p}\to\widehat Q\) dual to \(Q\to Q_p\),
\(\pi\smile(\iota_p\circ\pr_p^*u_p)=\pr_p^*(\pi_p\smile u_p)\) on the nose, so
\(\pr_p^*\alpha_p\in\im c_H\) for every \(p\).
\end{proof}

\begin{remark}
\label{gap:rank-four}
The rank hypothesis is necessary. On \(G=(\Z/p^2)^4\) let
\(H=\langle e_1,pe_2,pe_3\rangle\) and \(\alpha=[t_{123}]\). Then
\(\res_H\alpha=0\) and \(e(H)\alpha=p^2\alpha=0\), but
\(pe_{123}\in\ker\kappa_H\) and \(\alt\alpha(pe_{123})=1/p\ne0\), so
\(\alpha\notin\im c_H\).
\end{remark}

\begin{corollary}[Formulas for the Koszul index in rank three]
\label{gap:kos-formula}
Let \(G\) be a finite abelian group whose Sylow subgroups have rank at most
three, and \(\alpha\in H^3(G,\T)\).
\begin{enumerate}[label=\textup{(\alph*)}]
\item \(\Kos(G,\alpha)=\min\{[G:H]:\res_H\alpha=0,\ \exp(G/H)\,\alpha=0\}\),
 and \(\Kos(G,\alpha)=\prod_p\Kos(G_p,\alpha_p)\).
\end{enumerate}
Let now \(G\) be a \(p\)-group of rank at most three and \(o=o(\alpha)\).
\begin{enumerate}[label=\textup{(\alph*)},resume]
\item If \(\res_H\alpha=0\), then \(\alpha\in\im c_H\) if and only if
 \(o\mid e(H)\).
\item \(\Kos(G,\alpha)=\min\bigl\{[G:H]\cdot\max(1,o/e(H)):\ \res_H\alpha=0
 \bigr\}\).
\item \(\Kos(G,\alpha)=o\cdot\min\{\crk(\ker\chi,\res_{\ker\chi}\alpha):\
 \chi:G\twoheadrightarrow\Z/o\}\).
\end{enumerate}
\end{corollary}

\begin{proof}
(a) Theorem~\ref{gap:image3}; by its proof, \(\alpha\in\im c_H\) iff
\(\alpha_p\in\im c_{H_p}\) for every \(p\), and the \(H_p\) are independent.
(b) In rank at most two \(o=1\). In rank three, \(\alpha\in\im c_H\) gives
\(o\mid e(H)\); conversely \(o\mid e(H)\) and \(o\mid n_1\) give
\(o\mid\gcd(n_1,e(H))\), and Lemma~\ref{gap:koszul-kernel} and
Theorem~\ref{ab:image} apply. (c) Let \(\res_H\alpha=0\) and \(e=e(H)<o\).
Let \(\varphi:G\to\Z/e\) be the composite of \(G\to G/H\) with a surjection
\(G/H\to\Z/e\), and lift it to \(\chi:G\to\Z/o\) (possible since \(o\) divides
every \(n_i\)); \(\chi\) is onto, and \(\chi(H)\subseteq e\Z/o\). Thus
\(H'=H\cap\ker\chi\) has \([H:H']\le o/e\), \(\res_{H'}\alpha=0\) and
\(o\mid e(H')\), so \(\alpha\in\im c_{H'}\) by (b), and
\(\Kos\le[G:H]\,o/e\). Conversely a subgroup realizing \(\Kos\) has term
\([G:H]\). (d) By (b), \(\Kos=\min[G:H]\) over the \(H\) with
\(\res_H\alpha=0\) and \(H\le\ker\chi\) for a surjection \(\chi:G\to\Z/o\),
and \([G:H]=o\,[\ker\chi:H]\).
\end{proof}

\begin{corollary}[The gap in rank three]
\label{gap:bound3}
Let \(G\) be an abelian \(p\)-group of rank three, \(\alpha\in H^3(G,\T)\),
and \(H\) a subgroup with \(\res_H\alpha=0\) and \([G:H]=\crk(G,\alpha)\).
Then
\[
 \frac{\Kos(G,\alpha)}{\crk(G,\alpha)}\le\max\Bigl(1,\frac{o(\alpha)}{e(H)}\Bigr)
 =\ord\bigl(\alpha+\im c_H\bigr)\le\Bigl|\frac{\ker\kappa_H}{\im\Lambda^3i}\Bigr|,
\]
and \(\Kos(G,\alpha)\le p^{\lfloor 2k_1/3\rfloor}\crk(G,\alpha)\).
\end{corollary}

\begin{proof}
The first inequality is Corollary~\ref{gap:kos-formula}(c). Under the
isomorphism of Theorem~\ref{ab:image}, the class of \(\alpha\) in
\(\ker\res_H/\im c_H\) is the restriction of \(\alt\alpha\) to
\(\ker\kappa_H=g\Lambda^3G\), \(g=\gcd(n_1,e(H))\), of order
\(o/\gcd(o,g)=\max(1,o/e(H))\). Put \(e=e(H)=p^c\). Then
\(o\le\ord\alpha\le[G:H]\le e^3\) and \(o\le p^{k_1}\), so the ratio is at
most \(p^{\min(k_1-c,2c)}\le p^{2k_1/3}\) when \(o>e\).
\end{proof}

\begin{proposition}[A bound in arbitrary rank]
\label{gap:general-rank}
Let \(G=\bigoplus_{i=1}^r\Z/n_i\,e_i\) be an abelian \(p\)-group with
\(n_1\mid\cdots\mid n_r\), \(r\ge3\), let \(o=o(\alpha)\) and
\(\res_H\alpha=0\). Then
\(\Kos(G,\alpha)\le[G:H]\cdot o\cdot\prod_{i=1}^{r-3}\min(o,n_i)
\le[G:H]\,(\exp\Lambda^3G)^{r-2}\).
\end{proposition}

\begin{proof}
Let \(I=\{1,\dots,r-2\}\), \(o_i=\min(o,n_i)\), \(\chi_i:G\to\Z/o_i\) the
\(i\)-th coordinate modulo \(o_i\), and
\(H'=H\cap\bigcap_{i\in I}\ker\chi_i\); then
\([H:H']\le\prod_{i\in I}o_i\), and \(o_{r-2}=o\) because
\(o\mid\exp\Lambda^3G=n_{r-2}\). Let
\(y=\sum y_{abc}e_a\wedge e_b\wedge e_c\in\ker\kappa_{H'}\). For \(i\in I\),
\(1\otimes\bar\chi_i\) sends \(\kappa_{H'}(y)=0\) to
\(\sum\pm y_{ibc}(e_b\wedge e_c)\otimes1\in\Lambda^2G\otimes\Z/o_i\), over the
pairs \(b<c\) not containing \(i\); so \(\gcd(n_{ibc},o)\) divides
\(y_{ibc}\). The value of \(\alt\alpha\) on \(e_a\wedge e_b\wedge e_c\) has
order dividing \(\gcd(n_{abc},o)\), and every triple meets \(I\); so
\(\alt\alpha(y)=0\), and Theorem~\ref{ab:image} gives
\(\alpha\in\im c_{H'}\).
\end{proof}

\subsection{Symmetric classes and the alternating part}

For a finite abelian group \(A\) let \(S^2A\) be its symmetric square, with
\(xy\) the image of \(x\otimes y\); for \(B,C\le A\) let \(B\cdot C\le S^2A\)
be generated by the products \(bc\). Right exactness of \(S^2\) gives
\(\ker(S^2A\to S^2(A/B))=B\cdot A\).

\begin{lemma}[Symmetric classes and their restrictions]
\label{gap:dual}
Let \(G\) be finite abelian. The rule \(\chi\psi\mapsto[\chi\smile\beta\psi]\)
defines an isomorphism \(S^2\widehat G\to\ker\alt\), \(\sigma\mapsto
S_\sigma\), natural for restriction. For \(K\le G\),
\(\res_KS_\sigma=0\) iff \(\sigma\in K^\perp\cdot\widehat G\). Consequently
\(\crk(G,S_\sigma)=\min\{|B|:B\le\widehat G,\ \sigma\in B\cdot\widehat G\}\),
and every such \(B\) has \(\exp(B)\,\sigma=0\).
\end{lemma}

\begin{proof}
The pairing \((\chi,\psi)\mapsto[\chi\smile\beta\psi]\) is bilinear
(Lemma~\ref{ab:bz}) and symmetric (Proposition~\ref{ab:structure}(ii)), with
image \(\ker\alt\); with \(\widehat G=\bigoplus_a\Z/n_a\psi_a\),
\(S^2\widehat G=\bigoplus_{a\le b}\Z/n_{ab}\psi_a\psi_b\) has order
\(|\ker\alt|\), so the map is an isomorphism. Restriction sends
\(S_\sigma\) to \(S_{\bar\sigma}\), \(\bar\sigma\) the image in
\(S^2(\widehat G/K^\perp)\); this vanishes iff
\(\sigma\in K^\perp\cdot\widehat G\). As \(|K^\perp|=[G:K]\), the formula for
\(\crk\) follows; and \(\sigma=\sum b_i\chi_i\) with \(b_i\in B\) is killed
by \(\exp B\).
\end{proof}

Let now \(G=\Z/n_1e_1\oplus\Z/n_2e_2\oplus\Z/n_3e_3\) be an abelian
\(p\)-group of rank three, \(n_1\mid n_2\mid n_3\), \(n_1=p^{k_1}\), and write
\(\alpha=s[t_{123}]+S_\sigma\), \(\sigma\in S^2\widehat G\); thus
\(o=o(\alpha)=\ord(s/n_1)\).

\begin{proposition}[Splitting off the alternating part]
\label{gap:split}
Assume that \(p\) is odd or \(s\) is even. Then for every \(H\le G\):
\begin{enumerate}[label=\textup{(\alph*)}]
\item \(\res_H\alpha=0\) iff \(\res_HS_\sigma=0\) and \(o\mid[G:H+n_1G]\);
\item \(\alpha\in\im c_H\) iff \(\res_HS_\sigma=0\) and \(o\mid\exp(G/H)\).
\end{enumerate}
Consequently \(\crk(G,\alpha)=\max(o,\crk(G,S_\sigma))\),
\(\Kos(G,\alpha)=\min\{|B|:\sigma\in B\cdot\widehat G,\ \exp B\ge o\}\), and
\(\Kos(G,\alpha)\le\crk(G,S_\sigma)\cdot\max(1,o/\ord\sigma)\).
\end{proposition}

\begin{proof}
(a) \(H_3(H)\) is generated by the cycles \(\gamma\), \(\theta\), \(s_3\) of
a basis of \(H\), and \(S_\sigma\) vanishes on every \(s_3\). For a trilinear
cocycle \(T\) and \(mx=my=0\), \(\langle T,\gamma_m(x)\rangle=\binom m2T(x,x,x)\)
and \(\langle T,\theta_m(x,y)\rangle=\binom m2T'\), where \(mT(x,x,x)=0=mT'\);
for odd \(p\) these vanish, and for \(p=2\) they have order at most \(2\) and
\(s\) is even. So \(\res_H\alpha=0\) iff \(\res_HS_\sigma=0\) and
\(\alt\alpha\) vanishes on \(\im(\Lambda^3H\to\Lambda^3G)\). With
\(\bar G=G/n_1G\) and \(\bar H=(H+n_1G)/n_1G\), \(\Lambda^3G\to\Lambda^3\bar G\)
is an isomorphism and \(\Lambda^3H\to\Lambda^3\bar H\) is onto; in a stacked
basis \(\bar H=\bigoplus p^{c_a}\Z f_a\) the image of \(\Lambda^3\bar H\) is
\(p^{c_1+c_2+c_3}\Lambda^3\bar G\), of index
\(\min(n_1,[G:H+n_1G])\), and the character \(\alt\alpha\) of order
\(o\mid n_1\) vanishes on it iff \(o\mid[G:H+n_1G]\).
(b) By Corollary~\ref{gap:kos-formula}(b), \(\alpha\in\im c_H\) iff
\(\res_H\alpha=0\) and \(o\mid\exp(G/H)\); and if \(o\mid\exp(G/H)\), then
\(G/(H+n_1G)\) has exponent \(\min(n_1,\exp(G/H))\ge o\). Use (a).

For the consequences pass to \(B=H^\perp\) (Lemma~\ref{gap:dual}):
\([G:H]=|B|\), \(\exp(G/H)=\exp B\), and \([G:H+n_1G]=|B[n_1]|\). This gives
\(\Kos\). For \(\crk\), \(\ge\) follows from (a). Let \(B_0\) realize
\(\crk(G,S_\sigma)\). If \(|B_0|\ge o\), then \(|B_0[n_1]|\ge o\) and
\(B_0^\perp\) kills \(\alpha\). If \(|B_0|<o\le n_1\), then
\(B_0\le\widehat G[n_1]\cong(\Z/n_1)^3\), and any \(B\) with
\(B_0\le B\le\widehat G[n_1]\), \(|B|=o\), gives a killer of index \(o\).
For the last inequality let \(e_0=\exp B_0\), so \(\ord\sigma\mid e_0\). If
\(e_0<o\), an element \(\psi_0\in B_0\) of order \(e_0\) is
\((o/e_0)\chi\) with \(\ord\chi=o\), and \(B=B_0+\langle\chi\rangle\) has
\(\exp B\ge o\) and \(|B|\le|B_0|\,o/e_0\).
\end{proof}

\subsection{Homogeneous groups}

Let \(G=(\Z/p^k)^3\). Every class is \(\alpha=s[t_{123}]+S_q\) with
\(S_q=\sum_{a\le b}k_{ab}[\psi_a\smile\beta\psi_b]\) and the quadratic form
\(q(x)=\sum_{a\le b}k_{ab}x_ax_b\) over \(\Z/p^k\); write
\(B_q(x,y)=q(x+y)-q(x)-q(y)\), \(\Pi(x)=x_1x_2x_3\) and
\(\partial\Pi(x,y)=\Pi(x+y)-\Pi(x)-\Pi(y)\) (on integer representatives, modulo
\(2\)). Every subgroup has the form \(H=\bigoplus_ap^{c_a}\Z f_a\) for a basis
\(f_1,f_2,f_3\) and \(0\le c_a\le k\); then \([G:H]=p^{c_1+c_2+c_3}\) and
\(e(H)=p^{\max c_a}\).

\begin{lemma}[Restriction in an adapted basis]
\label{gap:adapted}
Put \(\delta=1\) if \(p=2\) and \(s\) is odd, and \(\delta=0\) otherwise.
Then \(\res_H\alpha=0\) if and only if
\begin{enumerate}[label=\textup{(\roman*)}]
\item \(q(f_a)+\delta\,2^{k-1}\Pi(f_a)\equiv0\pmod{p^{k-c_a}}\) for every \(a\);
\item \(B_q(f_a,f_b)+\delta\,2^{k-1}\partial\Pi(f_a,f_b)\equiv0
 \pmod{p^{k-\max(c_a,c_b)}}\) for \(a<b\);
\item \(o(\alpha)\mid[G:H]\).
\end{enumerate}
The \(\delta\)-terms matter only at \(c_a=0\) in \textup{(i)} and at
\(c_a=c_b=0\) in \textup{(ii)}.
\end{lemma}

\begin{proof}
Let \(\varphi\in\Aut G\) send \(e_a\) to \(f_a\), and
\(H_0=\bigoplus_ap^{c_a}\Z e_a=\varphi^{-1}H\). By bilinearity and symmetry
(Lemma~\ref{gap:dual}), \(\varphi^*S_q=S_{q\circ\varphi}\), whose
coefficients are \(q(f_a)\) and \(B_q(f_a,f_b)\). With \(n=p^k\),
\(\langle t_{123},\gamma_n(f_a)\rangle=\binom n2\Pi(f_a)/n\),
\(\langle t_{123},\theta_n(f_a,f_b)\rangle=\binom n2T_{ab}/n\) with
\(T_{ab}\equiv\partial\Pi(f_a,f_b)\pmod2\), and
\(\langle t_{123},s_3(f_1,f_2,f_3)\rangle=\det\varphi/n\); the first two vanish
for odd \(p\) and are \(\Pi(f_a)/2\), \(\partial\Pi(f_a,f_b)/2\) modulo \(1\)
for \(p=2\). Hence \(\varphi^*\alpha=s\det\varphi[t_{123}]+S_{q\circ\varphi}
+\delta2^{k-1}(\sum_a\Pi(f_a)[\psi_a\smile\beta\psi_a]
+\sum_{a<b}\partial\Pi(f_a,f_b)[\psi_a\smile\beta\psi_b])\). Evaluate on the
generating cycles \(\gamma(p^{c_a}e_a)\), \(\theta(p^{c_a}e_a,p^{c_b}e_b)\),
\(s_3(p^{c_1}e_1,p^{c_2}e_2,p^{c_3}e_3)\) of \(H_3(H_0)\) using
Lemma~\ref{ab:bz}(iii): \([\psi_c\smile\beta\psi_d]\) takes the value
\(\delta_{ca}\delta_{da}/p^{k-c_a}\) on the first and
\(\delta_{ca}\delta_{db}/p^{k-\max(c_a,c_b)}\) on the second, and
\(t_{123}\) vanishes on the first two and takes \(p^{c_1+c_2+c_3}/p^k\) on
the third.
\end{proof}

For \(p=2\) and odd \(s\) the terms \(2^{k-1}\Pi\) are a cubic correction,
visible only on elements of order \(2^k\); it causes the exceptional case
\((p,k)=(2,3)\) below.

\begin{proposition}[The Koszul index through the symmetric part]
\label{gap:closed}
Let \(G=(\Z/p^k)^3\) and \(\alpha=s[t_{123}]+S_q\), with \(p\) odd or \(s\)
even. Put \(o=o(\alpha)\) and \(p^b=\ord(S_q)\). Then
\(\crk(G,\alpha)=\max(o,\crk(G,S_q))\) and
\(\Kos(G,\alpha)=\crk(G,S_q)\cdot\max(1,o/p^b)\).
\end{proposition}

\begin{proof}
Proposition~\ref{gap:split} gives the formula for \(\crk\) and \(\le\) for
\(\Kos\). Conversely let \(\alpha\in\im c_H\),
\(H=\bigoplus p^{c_a}\Z f_a\) with \(c_1=\max c_a\); then \(\res_HS_q=0\)
and \(o\mid p^{c_1}\). The subgroup \(H+p^bG=\bigoplus p^{\min(c_a,b)}\Z f_a\)
also kills \(S_q\) (Lemma~\ref{gap:adapted} with \(\delta=0\): every
coefficient of \(q\) is divisible by \(p^{k-b}\)), so
\([G:H+p^bG]\ge\crk(G,S_q)\), and
\([H+p^bG:H]\ge\max(1,p^{c_1-b})\ge\max(1,o/p^b)\).
\end{proof}

\begin{lemma}[The restriction index of the symmetric part]
\label{gap:sym-crk}
Let \(q\) be a ternary quadratic form over \(\Z/p^k\), and let \(w(m)\) be the
largest rank of a direct summand \(P\le G\) with \(q(P)\subseteq p^m\Z/p^k\)
and \(B_q(P,P)\subseteq p^m\Z/p^k\).
\begin{enumerate}[label=\textup{(\alph*)}]
\item \(\crk(G,S_q)\ge p^{W(q)}\), \(W(q)=\sum_{m=1}^k(3-w(m))\).
\item If \(\ord(S_q)=p^b\ge p\), then \(p^b\le\crk(G,S_q)\le p^{3b-1}\).
\end{enumerate}
\end{lemma}

\begin{proof}
(a) Let \(H=\bigoplus p^{c_a}\Z f_a\) kill \(S_q\), and for \(0\le t<k\) let
\(P_t\) be spanned by the \(f_a\) with \(c_a\le t\), of rank \(3-r_t\),
\(r_t=\#\{a:c_a>t\}\). By Lemma~\ref{gap:adapted}, \(q(P_t)\) and
\(B_q(P_t,P_t)\) lie in \(p^{k-t}\Z/p^k\), so \(3-r_t\le w(k-t)\), and
\(\log_p[G:H]=\sum_tr_t\ge W(q)\). (b) The lower bound is
Lemma~\ref{gap:dual}. Write \(q=p^{k-b}q_0\) with \(q_0\not\equiv0\pmod p\);
by Chevalley--Warning \(q_0\bmod p\) has a nonzero zero, which we lift to
\(f_1\) and complete to a basis. The subgroup
\(p^{b-1}\Z f_1\oplus p^b\Z f_2\oplus p^b\Z f_3\) kills \(S_q\).
\end{proof}

\begin{lemma}[A one-line zero locus]
\label{gap:family}
Let \(q_0\) be a ternary quadratic form over \(\Z_p\) whose reduction has
exactly one zero in \(\mathbb P^2(\F_p)\), with \(v_p(q_0(x))=1\) for every
\(x\) reducing to it, for instance \(q_0=x^2-ry^2+pz^2\) (\(p\)
odd, \(r\) a non-square) or \(q_0=x^2+y^2+z^2+xz+yz\) (\(p=2\)).
Let \(1\le b\le k\), \(q=p^{k-b}q_0\) and \(\alpha=s[t_{123}]+S_q\) with \(s\)
a unit, on \(G=(\Z/p^k)^3\). If \(p=2\), assume \(b\ge2\) and that the zero of
\(q_0\) has a coordinate equal to \(0\), as it does for the displayed example. Then
\(\crk(G,\alpha)=p^{\max(k,3b-1)}\) and \(\Kos(G,\alpha)=p^{k+2b-1}\).
\end{lemma}

\begin{proof}
For the examples: if \(p\) is odd, the zero is \(\langle e_3\rangle\) and a
lift has \(q_0\equiv pz^2\not\equiv0\pmod{p^2}\); if \(p=2\), the zero is
\((1,1,0)\) and \(q_0(1+2u,1+2v,2w)\equiv2\pmod4\). Let \(f_0\) be a primitive
vector reducing to the zero, and \(a=k-b\). Then \(w(m)=3\) for \(m\le a\),
\(w(a+1)=1\) (a plane on which \(q_0\) vanished mod \(p\) would contain more
than one zero, and \(\langle f_0\rangle\) works), and \(w(m)=0\) for
\(a+2\le m\le k\). If \(p=2\), the cubic correction does not change this: at
\(m=k\ge a+2\) it adds \(2^{b-1}\Pi\), and \(2^{b-1}\Pi(x)\equiv0\pmod4\) for
\(x\) reducing to the specified zero, since that zero has a zero coordinate
and hence \(\Pi(x)\) is even. The proof of
Lemma~\ref{gap:sym-crk}(a), applied to a subgroup killing \(\alpha\), gives
\(\log_p[G:H]\ge3b-1\); with Lemma~\ref{gap:adapted}(iii),
\(\crk\ge p^{\max(k,3b-1)}\). Conversely, complete \(f_0\) to a basis
\(f_0,f_2,f_3\) and put \(H_0=p^{b-1}\Z f_0\oplus p^b\Z f_2\oplus p^b\Z f_3\).
Then \([G:H_0]=p^{3b-1}\) and \(\res_{H_0}S_q=0\) by
Lemma~\ref{gap:adapted}(i),(ii) with \(s=0\).
If \(3b-1\ge k\), take \(H'=H_0\). Otherwise choose \(H'\le H_0\)
of index \(p^{k-(3b-1)}\), so \([G:H']=p^k\).
In both cases \(p^k\mid[G:H']\); for \(p=2\) we also have \(H'\le H_0\le2G\)
since \(b\ge2\), so no cubic correction occurs. Lemma~\ref{gap:adapted}
therefore gives \(\res_{H'}\alpha=0\).

\emph{Kos.} The subgroup \(H=p^b\Z f_2\oplus p^{b-1}\Z f_0\) (levels
\((k,b,b-1)\) in a basis \(f_1,f_2,f_0\)) kills \(\alpha\) and has
\(e(H)=p^k\), so \(\Kos\le p^{k+2b-1}\) by
Corollary~\ref{gap:kos-formula}(b). For the lower bound use
Corollary~\ref{gap:kos-formula}(d) with \(o=p^k\): \(\ker\chi\) is a direct
summand \(P\cong(\Z/p^k)^2\), and by the computation of
Lemma~\ref{gap:adapted}, \(\res_P\alpha\) is the symmetric class of a binary
form (with the cubic correction of that lemma if \(p=2\)) whose levels satisfy
\(w_P(a+1)\le1\) and \(w_P(m)=0\) for \(m\ge a+2\), the correction changing
nothing as above; so the rank-two version of Lemma~\ref{gap:sym-crk}(a) gives
\(\crk(P,\res_P\alpha)\ge p^{2b-1}\).
\end{proof}

\begin{theorem}
\label{gap:max}
For every prime \(p\) and \(k\ge1\), the largest value of \(\Kos/\crk\) on
\(H^3((\Z/p^k)^3,\T)\) is \(p^{\lfloor(2k-1)/3\rfloor}\), except for
\((p,k)=(2,3)\), where it is \(4\). In particular \(\Kos/\crk\) is unbounded
on the groups \((\Z/p^k)^3\) for every prime \(p\).
\end{theorem}

\begin{proof}
Note \(\lfloor(2k-1)/3\rfloor=\lfloor2k/3\rfloor\) unless \(3\mid k\), when it
is \(2k/3-1\).
\emph{Upper bound.} Corollary~\ref{gap:bound3} gives
\(p^{\lfloor2k/3\rfloor}\). Let \(k=3j\), \((p,k)\ne(2,3)\), and
\(\alpha=s[t_{123}]+S_q\). If \(p\) is odd or \(s\) is even, put
\(\mu=\log_po\), \(W=\log_p\crk(S_q)\), \(p^b=\ord S_q\). If \(b=0\),
\(\Kos=\crk=o\). If \(b\ge1\), then \(b\le W\le3b-1\)
(Lemma~\ref{gap:sym-crk}(b)), and Proposition~\ref{gap:closed} gives
\(\log_p(\Kos/\crk)=\max(0,\min(\mu,W)-b)\). This is \(0\) if
\(\mu\le b\). If \(\mu>b\), then \(b<\mu\le k'\), where \(k'=k\) for odd
\(p\) and \(k'=k-1\) for \(p=2\) (as \(\mu\le k-1\) when \(s\) is even), and
\(\log_p(\Kos/\crk)=\min(\mu,W)-b\le\min(k',3b-1)-b
\le\lfloor(2k'-1)/3\rfloor\le2j-1\): if \(3b-1\le k'\), then
\(2b-1\le(2k'-1)/3\), and otherwise \(k'-b<(2k'-1)/3\). Let \(p=2\)
and \(s\) odd, so \(o=2^k\le\crk\), and let \(H\) be \(\crk\)-minimizing
with \(e(H)=2^c\). Since \(2^{3j}\le[G:H]\le2^{3c}\), \(c\ge j\). If
\(c\ge j+1\), Corollary~\ref{gap:bound3} gives a ratio
\(\le2^{k-c}\le2^{2j-1}\). If \(c=j\), then \(H=2^jG\), and
Lemma~\ref{gap:adapted} at the levels \(c_a=j\ge2\) gives \(q=2^{k-j}q_0\);
lift a nonzero zero of \(q_0\bmod2\) to \(f_3\), complete to a basis, and
note that \(2^j\Z f_2\oplus2^{j-1}\Z f_3\) satisfies
Lemma~\ref{gap:adapted} and has \(e=2^k\), so
\(\Kos\le2^{k+2j-1}=2^{2j-1}\crk\).

\emph{Lower bound.} For \(k\ge3\), \((p,k)\ne(2,3)\), take
Lemma~\ref{gap:family} with \(b=\lfloor k/3\rfloor+1\ge2\): the ratio is
\(p^{\min(2b-1,k-b)}\), which is \(p^{2m}\), \(p^{2m+1}\), \(p^{2m-1}\) for
\(k=3m+1,3m+2,3m\). For \(k=1\) the ratio is \(1\) by
Theorem~\ref{ab:squarefree}; for \(k=2\), \(\alpha_C\) of
Theorem~\ref{ab:converse-class} has ratio \(p\); for \((p,k)=(2,3)\),
\(\alpha_u\) of Section~\ref{zc:section} has ratio \(4\)
(Lemma~\ref{zc:killers}).
\end{proof}

\subsection{The Jordan formula for odd \texorpdfstring{\(p\)}{p}}

For a quadratic form \(q\) on \(G=(\Z/p^k)^3\) and \(r=1,2,3\) put
\(d_r(q)=\max\{m\in\{0,\dots,k\}:w(m)\ge r\}\), with \(w(0)=3\). Thus
\(d_3\le d_2\le d_1\): \(d_3\) is the largest \(m\le k\) with
\(q\equiv0\pmod{p^m}\), \(d_2\) the largest depth of a rank-two summand, and
\(d_1\) the largest \(m\le k\) with \(q(v)\equiv0\pmod{p^m}\) for some
primitive \(v\). Counting levels,
\begin{equation}
 W(q)=\sum_{m=1}^k(3-w(m))=3k-d_1(q)-d_2(q)-d_3(q).
 \label{gap:W-depths}
\end{equation}

\begin{lemma}[Nested flags give the exact value]
\label{gap:flag}
Suppose there are direct summands \(Z\subset P\) of ranks one and two with
\(q(Z)\subseteq p^{d_1}\Z/p^k\) and \(q(P)+B_q(P,P)\subseteq p^{d_2}\Z/p^k\),
\(d_r=d_r(q)\). Then \(\crk(G,S_q)=p^{W(q)}\).
\end{lemma}

\begin{proof}
The lower bound is Lemma~\ref{gap:sym-crk}(a). Choose a basis with
\(Z=\langle f_1\rangle\), \(P=\langle f_1,f_2\rangle\), and put
\(c_r=k-d_r\). The conditions of Lemma~\ref{gap:adapted} with \(\delta=0\)
hold, so \(\bigoplus_ap^{c_a}\Z f_a\) kills \(S_q\), and its index is
\(p^{W(q)}\) by \eqref{gap:W-depths}.
\end{proof}

Let now \(p\) be odd. Then \(q\) is diagonalizable:
\(q\circ\varphi=u_1p^{a_1}x_1^2+u_2p^{a_2}x_2^2+u_3p^{a_3}x_3^2\) for some
\(\varphi\in\Aut G\), units \(u_i\) and \(0\le a_1\le a_2\le a_3\le k\)
(\(a_i=k\) when the coefficient vanishes); since \(d_r\) and \(\crk(G,S_q)\)
are invariant, we may assume \(q\) diagonal. Call \(\{1,2\}\)
\emph{isotropic} if \(a_2<k\), \(a_1\equiv a_2\pmod2\) and \(-u_1u_2\) is a
square mod \(p\); call \(q\) \emph{anisotropic} if \(a_3<k\), the \(a_i\) do
not all have the same parity, and \(-u_iu_j\) is a non-square mod \(p\) for
the two indices \(i\ne j\) with \(a_i\equiv a_j\pmod2\).

\begin{theorem}[The Jordan formula]
\label{gap:jordan}
Let \(p\) be odd, \(G=(\Z/p^k)^3\), and \(q\) diagonal as above. Then
\(d_3=a_1\), \(d_2=a_3\) if \(\{1,2\}\) is isotropic and \(d_2=a_2\)
otherwise, \(d_1=a_3\) if \(q\) is anisotropic and \(d_1=k\) otherwise, and
\(\crk(G,S_q)=p^{W(q)}\) with \(W(q)=3k-d_1-d_2-d_3\). Consequently, for
\(\alpha=s[t_{123}]+S_q\) with \(o(\alpha)=p^\mu\),
\[
 \crk(G,\alpha)=p^{\max(\mu,W(q))},\qquad
 \Kos(G,\alpha)=p^{\,W(q)+\max(0,\ \mu-k+a_1)} .
\]
\end{theorem}

\begin{proof}
We work with lifts to \(\Z_p^3\); write \(B'=B_q/2\), so
\(B'(x,y)=\sum_iu_ip^{a_i}x_iy_i\), and for a sublattice \(P\) let
\(\delta(P)\) be the least valuation of \(B'\) on \(P\times P\); the depth of
a summand is \(\min(k,\delta(P))\).

\emph{Two valuation facts.} (V1) If \(a_i\not\equiv a_j\pmod2\), or
\(a_i\equiv a_j\) and \(-u_iu_j\) is a non-square, then
\(v(u_ip^{a_i}x^2+u_jp^{a_j}y^2)=\min(a_i+2v(x),a_j+2v(y))\): if the two
valuations differ, which is always the case when \(a_i\not\equiv a_j\pmod2\),
this is clear; if both equal \(e\), the sum is \(p^e(u_ix'^2+u_jy'^2)\)
with units \(x',y'\), and \(u_ix'^2+u_jy'^2\not\equiv0\pmod p\) because
\(-u_iu_j\) is a non-square. (V2) If \(q\) is
anisotropic, \(v(q(x))=\min_i(a_i+2v(x_i))\): the pair of equal parity
contributes by (V1) a valuation \(\equiv a_i\pmod2\), and the third term has
the other parity.

\(d_3=a_1\), because the coefficients of \(q\) and \(B'\) are the
\(u_ip^{a_i}\).
\emph{\(d_1\).} If \(q\) is anisotropic, (V2) gives \(v(q(v))\le a_3\) for
primitive \(v\), and \(q(e_3)=u_3p^{a_3}\). Otherwise there is a primitive
\(v\) with \(q(v)=0\): take \(e_3\) if \(a_3=k\); if the \(a_i\) all have the
same parity, \(q(p^{e_1}y_1,p^{e_2}y_2,y_3)=p^{a_3}f(y)\),
\(e_i=(a_3-a_i)/2\), with \(f\) unimodular, whose smooth conic has a point
with \(\bar y_3\ne0\) (at most two of its \(p+1\) points lie on \(y_3=0\)),
lifting by Hensel's lemma; in the remaining case the pair \(i,j\) of equal
parity, \(a_i\le a_j\), has \(-u_iu_j\) a square, \(u_it^2=-u_j\) for a unit
\(t\), and \(v=p^{(a_j-a_i)/2}t\,e_i+e_j\).

\emph{\(d_2\), lower bounds.} \(\langle e_2,e_3\rangle\) has depth
\(\min(k,a_2)\). If \(\{1,2\}\) is isotropic, \(v_0=p^{(a_2-a_1)/2}te_1+e_2\)
with \(u_1t^2=-u_2\) has \(q(v_0)=0=B'(v_0,e_3)\), so
\(\langle v_0,e_3\rangle\) has depth \(\min(k,a_3)\).

\emph{\(d_2\), upper bounds.} Let \(P\) be saturated of rank two. (a)
\(P\cap\langle e_1,e_2\rangle\) contains a primitive \(v=xe_1+ye_2\); if
\(\{1,2\}\) is not isotropic and \(a_2<k\), (V1) gives \(v(q(v))\le a_2\).
(b) If \(a_3<k\) and \(\delta(P)\ge a_3+1\), take primitive
\(v=xe_1+ze_3\), \(w=ye_2+z'e_3\) in \(P\); if \(p\mid z\), then \(x\) is a
unit and \(v(q(v))=a_1\le a_3\); so \(z\), and likewise \(z'\), are units,
and \(B'(v,w)=u_3p^{a_3}zz'\) has valuation \(a_3<\delta(P)\), a
contradiction.

\emph{A nested flag.} If \(a_2=k\), take \(\langle e_3\rangle\subset
\langle e_2,e_3\rangle\). If \(\{1,2\}\) is isotropic, then \(d_1=k\) and
\(\langle v_0\rangle\subset\langle v_0,e_3\rangle\) works. Let \(\{1,2\}\) be
non-isotropic and \(a_2<k\), so \(d_2=a_2\). If \(d_1=a_3\) or \(a_3=k\),
take \(\langle e_3\rangle\subset\langle e_2,e_3\rangle\). Otherwise \(q\) has
a primitive zero \(v\); then \((v_2,v_3)\) is primitive (else \(v_1\) is a
unit and \(v(q(v))=a_1\)), and for \(w=w_2e_2+w_3e_3\) with
\(v_2w_3-v_3w_2\) a unit, \(\langle v\rangle\subset\langle v,w\rangle\) has
depths \((k,a_2)\).

Lemma~\ref{gap:flag} gives \(\crk(G,S_q)=p^{W(q)}\); as
\(\ord S_q=p^{k-a_1}\), Proposition~\ref{gap:closed} gives the rest.
\end{proof}

\subsection{Inhomogeneous groups}

On \((\Z/p^k)^3\) the last inequality of Proposition~\ref{gap:split} is an
equality (Proposition~\ref{gap:closed}). On general rank-three groups the
largest gap can exceed the homogeneous one.

\begin{lemma}[The envelope count]
\label{gap:envelope}
Let \(G=\bigoplus_a\Z/p^{k_a}e_a\) with \(k_{\max}=\max k_a\), embedded as
\(G_0=\bigoplus_ap^{k_{\max}-k_a}\Z e_a\le F_0=(\Z/p^{k_{\max}})^3\), and for
\(\sigma=\sum_{a\le b}k_{ab}\psi_a\psi_b\) put
\(\tilde q=\sum_{a\le b}k_{ab}x_ax_b\). Let \(L\le G_0\), and for
\(0\le t<k_{\max}\) let \(w_t(L)\) be the largest rank of a direct summand
\(P\) of \(F_0\) with \(p^tP\subseteq L\) and
\(\tilde q(P)+B_{\tilde q}(P,P)\subseteq p^{k_{\max}-t}\Z/p^{k_{\max}}\). Then
\(\crk(L,\res_LS_\sigma)\ge p^{\sum_t(3-w_t(L))}/[F_0:L]\).
\end{lemma}

\begin{proof}
The coordinate character of \(F_0\) restricts to \(\psi_a\) on \(G_0\), so
\(S_\sigma=\res_{G_0}S_{\tilde q}\). Let \(H\le L\) kill \(S_\sigma\); then
\(H\) kills \(S_{\tilde q}\). Write \(H=\bigoplus p^{c_a}\Z f_a\) in a stacked
basis of \(F_0\) and let \(P_t\) be spanned by the \(f_a\) with \(c_a\le t\).
As in Lemma~\ref{gap:sym-crk}(a), \(P_t\) is \(p^{k_{\max}-t}\)-isotropic, and
\(p^tf_a\in L\); so \(\operatorname{rk}P_t\le w_t(L)\) and
\(\log_p[F_0:H]\ge\sum_t(3-w_t(L))\).
\end{proof}

\begin{theorem}[Two inhomogeneous families with the largest possible gap]
\label{gap:envelope-family}
Let \(p\) be odd, \(k\ge2\), and let \(G\) be
(I) \(\Z/p^{k+1}\oplus\Z/p^{k}\oplus\Z/p^{k}\) or
(II) \(\Z/p^{k+1}\oplus\Z/p^{k+1}\oplus\Z/p^{k}\), with basis \(e_0,e_1,e_2\)
in this order, so \(\exp\Lambda^3G=p^k\). Let \(u_0,u_1,u_2\) be units such
that \(-u_1u_2\) (I), resp.\ \(-u_0u_1\) (II), is a non-square mod \(p\). For
\(1\le b\le k-1\) put
\(\sigma_b=p^{k-b+1}u_0\psi_0^2+p^{k-b}(u_1\psi_1^2+u_2\psi_2^2)\) (I), resp.\
\(\sigma_b=p^{k-b+1}(u_0\psi_0^2+u_1\psi_1^2)+p^{k-b}u_2\psi_2^2\) (II), and
\(\alpha_b=[t_{012}]+S_{\sigma_b}\). Then \(\crk(G,S_{\sigma_b})=p^{3b}\),
\(\crk(G,\alpha_b)=p^{\max(k,3b)}\) and \(\Kos(G,\alpha_b)=p^{k+2b}\). With
\(b=\lfloor(k+1)/3\rfloor\) the ratio is \(p^{\lfloor2k/3\rfloor}\), the bound
of Corollary~\ref{gap:bound3}; for \(k=3m\) this is \(p^{2m}\), whereas on
\((\Z/p^{k})^3\) the largest ratio is \(p^{2m-1}\).
\end{theorem}

\begin{proof}
Here \(\ord\sigma_b=p^b\) and \(o(\alpha_b)=p^k\). Put \(k_{\max}=k+1\); then
\([F_0:G_0]=p^2\) (I), resp.\ \(p\) (II), and \(pF_0\subseteq G_0\). The form
\(\tilde q\) is diagonal with exponents \(k-b+1,k-b,k-b\) (I), resp.\
\(k-b+1,k-b+1,k-b\) (II), anisotropic in the sense of
Theorem~\ref{gap:jordan}, with non-isotropic pair of smallest exponents; so
on \(F_0\), \(d_3=k-b\), \(d_1=k-b+1\), \(d_2=k-b\) (I), resp.\ \(k-b+1\) (II),
and \(w(i)\) is \(3\) for \(i\le k-b\), \(1\) (I) resp.\ \(2\) (II) at
\(i=k-b+1\), and \(0\) for \(k-b+2\le i\le k\).

\emph{The restriction index.} For \(t\ge1\), \(w_t(G_0)=w(k_{\max}-t)\). For
\(t=0\), a primitive vector of \(F_0\) in \(G_0\) has \(\tilde q\) of
valuation exactly \(k-b+1<k_{\max}\), so \(w_0(G_0)=0\).
Lemma~\ref{gap:envelope} gives
\(\log_p\crk(G,S_{\sigma_b})\ge3+(3-w(k-b+1))+3(b-1)-\log_p[F_0:G_0]=3b\).
Conversely \(p^bG\) kills \(S_{\sigma_b}\) (Lemma~\ref{gap:dual}: each term
of \(\sigma_b\) is \((p^{k_a-b}\psi_a)(c\psi_a)\) with
\(p^{k_a-b}\psi_a\in\widehat G[p^b]\)), and \([G:p^bG]=p^{3b}\). By
Proposition~\ref{gap:split}, \(\crk(G,\alpha_b)=\max(p^k,p^{3b})\).

\emph{The Koszul index.} Proposition~\ref{gap:split} gives
\(\Kos\le p^{3b}p^k/p^b\). For the lower bound,
Corollary~\ref{gap:kos-formula}(d) and Proposition~\ref{gap:split}(a) give
\(\Kos\ge p^k\min_\chi\crk(L_\chi,\res S_{\sigma_b})\), \(L_\chi=\ker\chi\)
for the surjections \(\chi:G_0\to\Z/p^k\). As
\(\log_p[F_0:L_\chi]=k+2\) (I), resp.\ \(k+1\) (II), it suffices to gain
\(k-b\) levels over the count above. For \(t\ge1\) put \(\chi'(x)=\chi(px)\).
If \(\chi'\not\equiv0\pmod p\), a summand \(P\) with \(p^tP\subseteq
L_\chi\), \(1\le t\le k\), reduces into the plane \(\ker\bar\chi'\), so
\(w_t(L_\chi)\le2\), gaining \(1\) at the \(k-b\) levels with
\(w(k_{\max}-t)=3\). If \(\chi'\equiv0\pmod p\), then
\(\chi(p^tx)=p^t\chi_0(x)\) for a primitive \(\chi_0\), and for
\(1\le t\le k-1\) a summand with \(p^tP\subseteq L_\chi\) reduces into
\(\ker\bar\chi_0\), gaining \(1\) at the \(k-b-1\) levels
\(b+1\le t\le k-1\); one more is gained at \(t=b\): in case I the
\(p^{k-b+1}\)-isotropic lines are spanned by vectors with
\(x_1,x_2\in p\Z\) and \(x_0\) a unit (anisotropy of \(u_1x_1^2+u_2x_2^2\)
mod \(p\)), on which \(\chi_0\) is a unit, so \(w_b(L_\chi)=0\); in case II the
\(p^{k-b+1}\)-isotropic planes reduce to \(\{\bar x_2=0\}\), on which
\(\bar\chi_0\) does not vanish, so \(w_b(L_\chi)\le1\). Hence
\(\Kos\ge p^{k+2b}\), and \(\min(2b,k-b)=\lfloor2k/3\rfloor\) for
\(b=\lfloor(k+1)/3\rfloor\).
\end{proof}

For \(p=3\), \(k=3\), \(b=1\), type (I) is \(\Z/81\oplus(\Z/27)^2\) with
\(\crk=27\) and \(\Kos=243\), whereas the largest ratio on \((\Z/27)^3\) is
\(3\); so the largest ratio is not a function of \(\exp\Lambda^3G\).

\subsection{The largest gap in rank three}

\begin{theorem}[\(\exp\Lambda^3G\le p^2\)]
\label{gap:small-k1}
Let \(G\) be an abelian \(p\)-group of rank three with
\(\exp\Lambda^3G=p^{k_1}\). If \(k_1=1\), then \(\Kos=\crk\) for every class;
if \(k_1=2\), then \(\max_\alpha\Kos/\crk=p\).
\end{theorem}

\begin{proof}
For \(k_1=1\) use Theorem~\ref{ab:squarefree}. For \(k_1=2\),
Corollary~\ref{gap:bound3} gives \(\Kos/\crk\le p\), and \(\alpha_C\) of
Theorem~\ref{ab:converse-class} has ratio \(p\).
\end{proof}

\begin{proposition}[Reduction of the search]
\label{gap:search}
Let \(G\) be an abelian \(p\)-group of rank three, \(\exp\Lambda^3G=p^{k_1}\),
and \(r\ge1\). If \(\Kos(G,\alpha)\ge p^r\crk(G,\alpha)\), then
\(\res_{p^{k_1-r}G}\alpha=0\) and \(o(\alpha)\ge p^{r+\lceil r/2\rceil}\). For
\(k_1=3m\), a class with ratio \(p^{2m}\) has
\(\crk(G,\alpha)=o(\alpha)=p^{3m}\), and \(p^mG\) is its only
\(\crk\)-minimizing subgroup.
\end{proposition}

\begin{proof}
Let \(H\) be \(\crk\)-minimizing and \(e=e(H)\). By
Corollary~\ref{gap:bound3}, \(p^r\le o/e\), so \(p^{k_1-r}G\le eG\le H\);
and \(p^re\le o\le[G:H]\le e^3\) gives \(e\ge p^{\lceil r/2\rceil}\). For
\(k_1=3m\), \(r=2m\): \(e\le p^m\), \(o\ge p^{3m}\), so \(o=p^{3m}\),
\(e=p^m\) and \(H=p^mG\).
\end{proof}

\begin{remark}[Two conjectures]
\label{gap:conj-max}
Proposition~\ref{gap:search} makes the question whether some class reaches
the ratio \(p^r\) a finite search. We conjecture: if \(3\nmid k_1\), the largest ratio \(\Kos/\crk\) on a
rank-three abelian \(p\)-group with exponents \(k_1\le k_2\le k_3\) is
\(p^{\lfloor2k_1/3\rfloor}\); if \(k_1=3m\ge3\), it is \(p^{2m}\) when
\(k_3=k_1+1\) (and, for \((p,k_1)=(2,3)\), also when \(k_3=k_1\)), and
\(p^{2m-1}\) otherwise. Theorems~\ref{gap:max}, \ref{gap:small-k1}
and~\ref{gap:envelope-family} prove this for homogeneous \(G\), for
\(k_1\le2\), and, for odd \(p\), for every \(G\) with \(k_3=k_1+1\). Second, for \(p=2\) we conjecture that
\(\crk((\Z/2^k)^3,S_q)=2^{W(q)}\) for every ternary form \(q\), that is, that
an optimal line can be chosen inside an optimal plane, as
Theorem~\ref{gap:jordan} and Lemma~\ref{gap:flag} show for odd \(p\).
\end{remark}
\section{Non-central kernels: a polylogarithmic bound and an unbounded gap}
\label{arb:section}

By Corollary~\ref{abc:ecent}, \(\efin(G,\alpha)=\Kos(G,\alpha)\) holds exactly
when no cover with kernel of order less than \(\Kos(G,\alpha)\) kills
\(\alpha\), and by Corollary~\ref{abc:outer} such a cover would have to act
on its kernel by outer automorphisms. In this section we use a simple
module of degree \(d\) of the twisted kernel algebra to turn any killing
cover into a twisted row completion of \(d\alpha\) whose crossed map
vanishes on the block stabilizer (Lemma~\ref{unb:det}). The block stabilizer
bounds \(\Kos\) through Corollary~\ref{gap:kos-formula}, and the order of the
crossed map is bounded using the cyclotomic factors of norm maps
(Lemma~\ref{unb:levels}). In rank at
most three this gives \(\Kos\le8p\max(1,\log_p(\Kos/o))^3\,\efin\), and the
ratio \(\efin/\crk\) is unbounded on abelian \(p\)-groups for every prime
\(p\) (Corollary~\ref{unb:unbounded}). Section~\ref{urb:section} proves
\(\efin=\Kos\) in rank at most three (Theorem~\ref{urb:rank-three}).

\subsection{The determinant twist}
\label{unb:det-sub}

We use the notation of Section~\ref{block:section} additively, with
\(\ee(x)=\exp(2\pi ix)\) for \(x\in\T\). Let \(\rho:E\to G\) be a finite
cover with kernel \(K\) killing \(\alpha=[\omega]\), \(G\) any finite group,
\(\tau\) a completion, \(\gamma=\tau_K\), and
\(U_x\star U_y=\ee(-\tau(x,y))U_{xy}\). For \(x\in E\), the rule
\(U_x\star b=T_x(b)\star U_x\) defines an algebra automorphism \(T_x\) of
\(\mathcal B_\gamma=\C^{\gamma^{-1}}[K]\), and \eqref{eq:star-product} gives
\begin{equation}
 T_x(U_k)=\ee(\theta_x(k))\,U_{xkx^{-1}},\qquad
 \theta_x(k)=\tau(xkx^{-1},x)-\tau(x,k).
 \label{unb:theta}
\end{equation}
Since \(T_{kx}\) and \(T_x\) differ by an inner automorphism, the action of
\(T_x\) on simple blocks depends only on \(\rho(x)\). For a simple
\(\mathcal B_\gamma\)-module \(V\), with \(U_k\) acting by \(\pi(k)\), let
\(x\cdot V\) be \(V\) with \(U_k\) acting by \(\pi(T_x^{-1}U_k)\), and let
\(L_V=\{g\in G:s(g)\cdot V\cong V\}\) be its block stabilizer. By
Theorem~\ref{thm:block-vanishing} and Proposition~\ref{prop:weighted-blocks},
\begin{equation}
 \res_{L_V}\alpha=0,\qquad [G:L_V]\,(\dim V)^2\le|K| .
 \label{unb:block}
\end{equation}
For a normalized \(\nu\in C^1(E,\T)\),
\(D\nu(xkx^{-1},x)-D\nu(x,k)=\nu(xkx^{-1})-\nu(k)\), so
\begin{equation}
 \theta^{\tau+D\nu}_x(k)=\theta^{\tau}_x(k)+\nu(xkx^{-1})-\nu(k).
 \label{unb:gauge}
\end{equation}
For \(m\ge1\) and an endomorphism \(B\) put \(N_m(B)=\sum_{i=0}^{m-1}B^i\).

\begin{lemma}[Determinant twist]
\label{unb:det}
Let \(G\) be a finite group, \(\rho:E\twoheadrightarrow G\) a finite cover
with kernel \(K\) killing \(\alpha=[\omega]\), \(\tau\) a completion, and
\(V\) a simple \(\mathcal B_\gamma\)-module of dimension \(d\). Fix a
normalized section \(s\), with factor set \(f(g,h)=s(g)s(h)s(gh)^{-1}\), and
let \(G\) act on \(K^{\mathrm{ab}}=K/[K,K]\) by conjugation. Then there are a
map \(\eta:G\to\Hom(K,\T)=\widehat{K^{\mathrm{ab}}}\) satisfying
\eqref{ab:crossed} for \(K^{\mathrm{ab}}\), and a normalized
\(\tau_0\in C^2(G,\T)\), such that
\[
 d\,\omega=\mathcal L_\eta+D\tau_0,\qquad \mathcal L_\eta(g,h,l)=\eta(g)\bigl(f(h,l)\bigr),
 \qquad \eta(g)=0\ \text{ for } g\in L_V .
\]
In particular \(d\alpha=[\mathcal L_\eta]\) is killed by the twisted row completion
\(E/[K,K]\to G\), and \(\ord(d\alpha)\) divides the order of the class of
\(\eta\) in \(H^1(G,\widehat{K^{\mathrm{ab}}})\).
\end{lemma}

\begin{proof}
Write \(\det\pi(k)=\ee(\delta(k))\). Taking determinants in
\(\pi(k)\pi(k')=\ee(-\gamma(k,k'))\pi(kk')\) gives \(D\delta=-d\gamma\) for
the normalized cochain \(\delta\) on \(K\). Let \(x\in E\) with
\(\rho(x)\in L_V\). By \eqref{unb:theta}, the determinant of \(U_k\) on
\(x\cdot V\) is \(\ee(\delta(x^{-1}kx)-d\theta_x(x^{-1}kx))\); isomorphic
modules have equal determinants, so
\begin{equation}
 \delta(xkx^{-1})-\delta(k)=-d\,\theta_x(k)\qquad(\rho(x)\in L_V,\ k\in K).
 \label{unb:invariance}
\end{equation}
Extend \(\delta\) to \(\tilde\delta(k\,s(g))=\delta(k)\) and put
\(\tau_1=d\tau+D\tilde\delta\). Then \(\tau_1\) is normalized,
\(D\tau_1=\rho^*(d\omega)\), \(\tau_1\) vanishes on \(K\times K\), and by
\eqref{unb:gauge} \(\theta^{\tau_1}_x(k)=d\theta_x(k)+\delta(xkx^{-1})
-\delta(k)\), which vanishes when \(\rho(x)\in L_V\).

The rest is the proof of Lemma~\ref{ab:twisted-row}(ii) with \(\nu=0\),
which uses only that \(K\) is normal. The face \(D\tau_1(k,k',y)=0\) and
\(\tau_1(k,k')=0\) give \(\tau_1(kk',y)=\tau_1(k',y)+\tau_1(k,k'y)\); with
\(\nu_1(k\,s(g))=\tau_1(k,s(g))\), which vanishes on \(K\),
\(\tau_1(k,y)=\nu_1(ky)-\nu_1(y)\). So \(\tau'=\tau_1+D\nu_1\) vanishes on
\(K\times E\), and \(D\tau'=\rho^*(d\omega)\). The identities
\eqref{ab:R1}--\eqref{ab:R3} hold for \(\tau'\); hence
\(k\mapsto\tau'(x,k)\) is a homomorphism \(K\to\T\) depending only on
\(\rho(x)\), \(\eta(g)=\tau'(s(g),\cdot\,)\) satisfies \eqref{ab:crossed} for
the conjugation action on \(K^{\mathrm{ab}}\), and
\(\tau'(a\,s(g),b\,s(h))=\tau_0(g,h)+\eta(g)(b)\) with
\(\tau_0(g,h)=\tau'(s(g),s(h))\). Since
\(a\,s(g)\,b\,s(h)=a\,(g\cdot b)\,f(g,h)\,s(gh)\) and each \(\eta(g)\) is a
homomorphism on \(K\), the computation in the proof of
Lemma~\ref{ab:twisted-row}(i) gives \(D\tau'=\rho^*(\mathcal L_\eta+D\tau_0)\), so
\(d\omega=\mathcal L_\eta+D\tau_0\).

Since \(\nu_1\) vanishes on \(K\), \eqref{unb:gauge} gives
\(\theta^{\tau'}_x=\theta^{\tau_1}_x\) on \(K\); as \(\tau'\) vanishes on
\(K\times E\), \eqref{unb:theta} gives \(\theta^{\tau'}_x(k)=-\tau'(x,k)\).
For \(g\in L_V\) we get \(\eta(g)=-\theta^{\tau_1}_{s(g)}=0\). Finally,
for the kernel \(K^{\mathrm{ab}}\) of \(E/[K,K]\) and the image of \(f\),
Lemma~\ref{ab:twisted-row}(i) shows that \(E/[K,K]\) kills \([\mathcal L_\eta]\),
and Lemma~\ref{ab:twisted-row}(iii) that \([\mathcal L_\eta]\) depends only on the
class of \(\eta\).
\end{proof}

For \(d=1\) and \(K\) abelian with \(\gamma\) a coboundary, this is
Lemma~\ref{ab:twisted-row}(ii) with Remark~\ref{ab:block-action}. The case
\(d=1\) in general is the following reduction.

\begin{corollary}[Abelianization]
\label{arb:abelianization}
Let \(\rho:E\twoheadrightarrow G\) kill \(\alpha\), with kernel \(K\) not
necessarily abelian, and suppose that \(\tau_K\) is a coboundary for some
completion \(\tau\). Then \(E/[K,K]\to G\), whose kernel is
\(K^{\mathrm{ab}}\), kills \(\alpha\), and \(\alpha=[\mathcal L_\eta]\) for a
twisted row completion with kernel \(K^{\mathrm{ab}}\).
\end{corollary}

\begin{proof}
If \(\gamma=\tau_K=D\nu'\), then \(U_k\mapsto\ee(-\nu'(k))\) is a
one-dimensional module of \(\mathcal B_\gamma\); apply
Lemma~\ref{unb:det} with \(d=1\).
\end{proof}

Conversely, a one-dimensional module \(U_k\mapsto c(k)\in\C^\times\) exhibits
\(\gamma\) as a coboundary: \(|c|\) is a homomorphism from \(K\) to
\(\mathbb R_{>0}\), hence trivial, so \(c\) takes values in \(\T\). For an
abelian group \(G\) and \(\alpha\in H^3(G,\T)\) let \(\etw(G,\alpha)\) be the
least order of a finite abelian \(G\)-module \(K\) for which some extension
\(K\times_fG\) and some \(\eta\) satisfying \eqref{ab:crossed} have
\([\mathcal L_\eta]=\alpha\). Then
\(\efin\le\eab\le\etw\le\Kos\), the last inequality by
Lemma~\ref{ab:central-rows}(i).

\begin{proposition}[Abelian reduction]
\label{arb:abelian-reduction}
Let \(G\) be a finite group, \(\alpha\in H^3(G,\T)\), and let
\(\rho:E\twoheadrightarrow G\) be a finite cover killing \(\alpha\) whose
kernel \(K\ne1\) satisfies \(|K|<q^2\crk(G,\alpha)\), \(q\) the least prime
divisor of \(|K|\).
\begin{enumerate}[label=\textup{(\roman*)}]
\item \(K\) is abelian, and \(\tau_K\) is a coboundary for every completion
 \(\tau\) of every normalized representative of \(\alpha\).
\item For every normalized section, with \(G\) acting on \(K\) by
 conjugation, \(\alpha=[\mathcal L_\eta]\) for some \(\eta\) satisfying
 \eqref{ab:crossed}.
\item For such \(\eta\), \(g*\chi=g\cdot(\chi+\eta(g))\) is an action of
 \(G\) on \(\widehat K\); the stabilizer \(L_\chi\) of every \(\chi\) kills
 \(\alpha\), so every orbit has at least \(\crk(G,\alpha)\) points.
\item If \(G\) is an abelian \(p\)-group, then
 \(\efin(G,\alpha)=\eab(G,\alpha)=\etw(G,\alpha)\) or
 \(\efin(G,\alpha)\ge p^2\crk(G,\alpha)\).
\end{enumerate}
\end{proposition}

\begin{proof}
(i) By Theorem~\ref{main:weighted-compression},
\(|K|=\sum_j[G:L_j]d_j^2\) with \([G:L_j]\ge\crk(G,\alpha)\). If some
\(d_j>1\), then \(d_j\ge q\) (Lemma~\ref{block:degrees}) and
\(|K|\ge q^2\crk(G,\alpha)\). So all \(d_j=1\), \(\mathcal B_\gamma\) is
commutative, and as in Proposition~\ref{ab:rigidity}(i), \(K\) is abelian and
\(\tau_K\) is symmetric, hence a coboundary.
(ii) Lemma~\ref{ab:twisted-row}(ii).
(iii) As in Proposition~\ref{ab:rigidity}(iii), the stabilizer of \(0\)
kills \(\alpha\). For \(\chi\in\widehat K\), the map \(\eta'\) of
Lemma~\ref{ab:twisted-row}(iii) has \([\mathcal L_{\eta'}]=\alpha\), and its action
is \(g*'\psi=g*(\psi+\chi)-\chi\), whose stabilizer of \(0\) is \(L_\chi\).
(iv) Let \(\rho\) attain \(\efin\) with \(E\) a \(p\)-group
(Lemma~\ref{ab:primary}(iv)). If some completion restricts to a coboundary on
\(K\), Corollary~\ref{arb:abelianization} gives \(\etw\le\efin\). Otherwise no
block has degree one, every \(d_j\) is a power of \(p\)
(Lemma~\ref{block:degrees}), and \(|K|\ge p^2\crk\).
\end{proof}

If \(G\) and \(K\) are \(p\)-groups and \(|K|<p^2\crk(G,\alpha)\), the orbit
sizes in (iii) are powers of \(p\) adding up to \(|K|\); so either
\(|K|=\crk(G,\alpha)\) and the action is transitive, or
\(|K|=p\,\crk(G,\alpha)\) and there are one orbit or \(p\) orbits of
\(\crk(G,\alpha)\) points.

\subsection{Cyclotomic levels}
\label{unb:levels-sub}

For \(i\ge1\) let \(\Phi_{p^i}\) be the cyclotomic polynomial and
\(\mathcal O_i=\Z_p[x]/(\Phi_{p^i}(x))\cong\Z_p[\zeta_{p^i}]\), a discrete
valuation ring with uniformizer \(\zeta_{p^i}-1\), residue field \(\F_p\) and
ramification index \(\varphi(p^i)\). We have
\(N_{p^j}(x)=\prod_{i=1}^j\Phi_{p^i}(x)\) and
\(N_{p^j}(x^{p^t})=\prod_{i=t+1}^{t+j}\Phi_{p^i}(x)\).

\begin{lemma}[Cyclotomic levels]
\label{unb:levels}
Let \(M\) be a finite abelian \(p\)-group, \(B\) an endomorphism of \(M\),
and \(\lambda\in M\) with \(M=\Z_p[B]\lambda\). Let \(I\) be a finite set of
positive integers with \(\prod_{i\in I}\Phi_{p^i}(B)\lambda=0\), let
\(\varepsilon\ge1\) be an integer with \(\varepsilon\le\varphi(p^i)\) for
every \(i\in I\), and let \(p^b=\ord(\lambda)\).
\begin{enumerate}[label=\textup{(\alph*)}]
\item If \(b\ge|I|\), then \(\log_p|M|\ge\varepsilon b-(\varepsilon-1)|I|\).
\item If the \(p\)-rank of \(M\) is less than \(\varepsilon\), then
 \(b\le|I|\).
\end{enumerate}
\end{lemma}

\begin{proof}
Induction on \(|I|\), with \(\varepsilon\) fixed; for \(I=\emptyset\),
\(\lambda=0\). Let \(i_0=\max I\), \(\lambda_1=\Phi_{p^{i_0}}(B)\lambda\) and
\(M_1=\Phi_{p^{i_0}}(B)M=\Z_p[B]\lambda_1\), killed by
\(\prod_{i\in I\setminus\{i_0\}}\Phi_{p^i}(B)\). The quotient \(M/M_1\) is a
finite cyclic \(\mathcal O_{i_0}\)-module, so
\(M/M_1\cong\mathcal O_{i_0}/(\zeta-1)^{s}\) with \(|M/M_1|=p^s\). The image
of \(\lambda\) has order \(p^{a}\), \(a=\lceil s/\varphi(p^{i_0})\rceil\), so
\(s\ge(a-1)\varepsilon+1\) if \(a\ge1\). Also \(p^a\lambda\in M_1\), so
\(b\le a+b_1\), where \(p^{b_1}=\ord(\lambda_1)=\exp M_1\).

(a) If \(a=0\), then \(M=M_1\) and the claim for \(I\setminus\{i_0\}\) is
stronger. Let \(a\ge1\). If \(b_1\ge|I|-1\), induction gives
\(\log_p|M|=s+\log_p|M_1|\ge(a-1)\varepsilon+1+\varepsilon b_1
-(\varepsilon-1)(|I|-1)=\varepsilon(a+b_1)-(\varepsilon-1)|I|\). If
\(b_1=|I|-1-u\) with \(u\ge1\), then \(|M_1|\ge p^{b_1}\) and \(a\ge b-b_1\)
give \(\log_p|M|\ge(b-b_1-1)\varepsilon+1+b_1
=\varepsilon b-(\varepsilon-1)|I|+u(\varepsilon-1)\).

(b) The \(p\)-rank of \(\mathcal O_{i_0}/(\zeta-1)^s\) is
\(\min(s,\varphi(p^{i_0}))\), and quotients and subgroups of \(M\) have
\(p\)-rank at most that of \(M\). So \(s<\varepsilon\), \(a\le1\), and
induction applied to \(M_1\) gives \(b_1\le|I|-1\); hence \(b\le|I|\).
\end{proof}

\begin{corollary}
\label{unb:norm}
Let \(N\) be a finite abelian \(p\)-group of \(p\)-rank \(r\), \(B\) an
endomorphism of \(N\), \(\lambda\in N\), \(j\ge0\), and
\(N_{p^j}(B)\lambda=0\).
\begin{enumerate}[label=\textup{(\alph*)}]
\item If \(r\le p-2\) or \(|N|<p^{j+p-1}\), then \(p^j\lambda=0\).
\item If \(B=B_0^{p^t}\) with \(t\ge0\), then, with
 \(\varepsilon_t=\varphi(p^{t+1})\),
 \(\ord(\lambda)\le p^{j}\bigl(|N|/p^{j}\bigr)^{1/\varepsilon_t}\).
\item Let a finite \(p\)-group \(P\) act on \(N\), and
 \(\lambda\in Z^1(P,N)\). If \(|N|\le p^{p-1}\), then
 \(\exp(P)\,\lambda=0\); if \(|N|\le p^p\), then \(p\exp(P)\,\lambda=0\).
\end{enumerate}
\end{corollary}

\begin{proof}
(a) Let \(M=\Z_p[B]\lambda\), \(I=\{1,\dots,j\}\), \(\varepsilon=p-1\),
\(p^b=\ord\lambda\). If \(r\le p-2\), apply Lemma~\ref{unb:levels}(b). If
\(b>j\), Lemma~\ref{unb:levels}(a) gives
\(\log_p|N|\ge(p-1)b-(p-2)j\ge j+p-1\).
(b) Let \(M=\Z_p[B_0]\lambda\), \(I=\{t+1,\dots,t+j\}\),
\(\varepsilon=\varepsilon_t\). If \(b\ge j\), Lemma~\ref{unb:levels}(a)
gives \(b\le j+(\log_p|M|-j)/\varepsilon_t\). If \(b<j\le\log_p|M|\), the
claimed bound (with \(|M|\) for \(|N|\)) is at least \(p^j\); if
\(|M|<p^j\), it equals \(p^{j(1-1/\varepsilon_t)}|M|^{1/\varepsilon_t}\ge
|M|\ge p^b\). Finally \(|M|\le|N|\).
(c) Let \(g\in P\), \(p^j=\exp P\ge p\), and let \(B\) be the action of
\(g\); then \(N_{p^j}(B)\lambda(g)=\lambda(p^jg)=0\). The first claim is
(a). For the second, if \(\ord\lambda(g)=p^b\) with \(b\ge j+2\),
Lemma~\ref{unb:levels}(a) with \(\varepsilon=p-1\) gives
\(\log_p|N|\ge(p-1)(j+2)-(p-2)j=j+2p-2>p\).
\end{proof}

Part~(a) is sharp: multiplication by \(\zeta_p\) on
\(\mathcal O_1/(\zeta_p-1)^s\) has \(N_p=0\), \(p\)-rank \(p-1\) (for
\(s\ge p-1\)), and elements of order \(p^{\lceil s/(p-1)\rceil}\). The
condition \(r+1<p\) is the one of \cite[Theorem~1]{FCC} and
\cite[Theorem~2.5]{Bachiller}, and the example is the computation of
\cite[Fact~5.1]{CDC}: for \(s=k(p-1)\) it gives braces of additive rank
\(p-1\) in which every element outside a maximal subgroup has additive order
\(p^k\) and multiplicative order \(p\) \cite[Proposition~2.10]{CDC}.

\subsection{The polylogarithmic bound}
\label{unb:polylog-sub}

In this subsection \(G\) is an abelian \(p\)-group of rank at most three,
\(o=o(\alpha)=\ord(\alt\alpha)\), and \(\rho:E\to G\) is a cover by a
\(p\)-group killing \(\alpha\), with kernel \(K\) of order \(n\). Fix a
completion \(\tau\), a simple \(\mathcal B_\gamma\)-module \(V\) of dimension
\(d\), and \(\eta\) as in Lemma~\ref{unb:det}; put \(L=L_V\) and
\(p^j=\exp(G/L)\). For \(G\) abelian, \eqref{ab:crossed} reads
\(\eta(g+h)=\eta(h)+h^{\mathsf T}\eta(g)\), with
\((h^{\mathsf T}\chi)(k)=\chi(h\cdot k)\), and \(h\mapsto h^{\mathsf T}\) is a
homomorphism; so \(\eta(mg)=N_m(g^{\mathsf T})\eta(g)\). Since
\(p^jG\le L\) and \(\eta(L)=0\),
\begin{equation}
 N_{p^j}(g^{\mathsf T})\,\eta(g)=\eta(p^jg)=0\qquad(g\in G).
 \label{unb:norm-eq}
\end{equation}
By \eqref{unb:block} and Corollary~\ref{gap:kos-formula}(c), applied to
\(H=L\), either
\begin{equation}
 \begin{aligned}
 &\Kos(G,\alpha)\le[G:L]\le n/d^2,\quad\text{or}\\
 &p^j<o\quad\text{and}\quad
 p^j\le[G:L]\,o/\Kos(G,\alpha)\le n\,o/\bigl(d^2\Kos(G,\alpha)\bigr).
 \end{aligned}
 \label{unb:dichotomy}
\end{equation}

\begin{theorem}
\label{unb:small-rank}
In this setting, suppose that \(K^{\mathrm{ab}}\) has \(p\)-rank at most
\(p-2\) or order at most \(p^{p-1}\). Then \(\Kos(G,\alpha)\le[G:L_V]\,d\),
hence \(|K|\ge d\,\Kos(G,\alpha)\ge\Kos(G,\alpha)\).
\end{theorem}

\begin{proof}
\(\Hom(K,\T)\cong K^{\mathrm{ab}}\). If \(j=0\), then \(\eta=0\). Otherwise
\eqref{unb:norm-eq} and Corollary~\ref{unb:norm}(a) give
\(p^j\eta(g)=0\) for every \(g\). So \(p^jd\alpha=[\mathcal L_{p^j\eta}]=0\) and
\(o\le\ord(\alpha)\le p^jd\); hence \(\max(1,o/\exp(G/L))\le d\), and
Corollary~\ref{gap:kos-formula}(c) gives \(\Kos\le[G:L]d\). Finally
\([G:L]d^2\le|K|\) by \eqref{unb:block}.
\end{proof}

\begin{theorem}
\label{unb:polylog}
In this setting, let \(t\ge0\) be an integer with
\(\varepsilon_t=\varphi(p^{t+1})\ge2\) (any \(t\ge0\) if \(p\) is odd, any
\(t\ge1\) if \(p=2\)). Then
\[
 |K|\ \ge\ p^{-3t}\,o^{1/\varepsilon_t}\,
 \Kos(G,\alpha)^{1-1/\varepsilon_t}\,d^{\,1-2/\varepsilon_t}.
\]
Consequently \(\efin(G,\alpha)\ge p^{-3t}\,o^{1/\varepsilon_t}
\Kos(G,\alpha)^{1-1/\varepsilon_t}\); for odd \(p\) and \(t=0\),
\(\efin(G,\alpha)^{p-1}\ge o\,\Kos(G,\alpha)^{p-2}\).
\end{theorem}

\begin{proof}
In the first case of \eqref{unb:dichotomy}, \(n\ge d^2\Kos\), which is at
least the right side because \(o\le\Kos\). In the second, let
\(g=p^tg_0\in p^tG\); then \(g^{\mathsf T}=(g_0^{\mathsf T})^{p^t}\), and
\eqref{unb:norm-eq} with Corollary~\ref{unb:norm}(b) gives
\(\ord\eta(g)\le p^j(n/p^j)^{1/\varepsilon_t}\), as
\(|\Hom(K,\T)|\le n\). Through \(\lambda(g)=g\cdot\eta(g)\)
(Subsection~\ref{ab:twisted}), \(\eta\) defines a class in
\(H^1(G,\Hom(K,\T))\); its restriction to \(p^tG\) is killed by
\(\max_{g\in p^tG}\ord\eta(g)\), and \(\cor\circ\res\) is multiplication by
\([G:p^tG]\le p^{3t}\). So the class has order at most
\(p^{3t}\max_{g\in p^tG}\ord\eta(g)\), and \(\ord(d\alpha)\) divides it
(Lemma~\ref{unb:det}). With \(\ord(d\alpha)\ge o/d\) and
\(X=no/(d^2\Kos)\ge p^j\),
\[
 \frac od\le p^{3t}p^{j(1-1/\varepsilon_t)}n^{1/\varepsilon_t}
 \le p^{3t}X^{1-1/\varepsilon_t}n^{1/\varepsilon_t}
 =p^{3t}\,n\Bigl(\frac{o}{d^2\Kos}\Bigr)^{1-1/\varepsilon_t},
\]
which rearranges to the claim. For the consequence use
Lemma~\ref{ab:primary}(iv) and \(d^{1-2/\varepsilon_t}\ge1\).
\end{proof}

\begin{corollary}
\label{unb:polylog-cor}
Let \(G\) be an abelian \(p\)-group of rank at most three,
\(\alpha\in H^3(G,\T)\), and \(\Delta=\log_p(\Kos(G,\alpha)/o(\alpha))\). Then
\(\Kos(G,\alpha)\le8p\max(1,\Delta)^3\,\efin(G,\alpha)\).
\end{corollary}

\begin{proof}
Let \(t\) be the least admissible integer with \(\varepsilon_t\ge\Delta\).
Then \((o/\Kos)^{1/\varepsilon_t}\ge p^{-1}\), and Theorem~\ref{unb:polylog}
gives \(\efin\ge p^{-3t-1}\Kos\). If \(t\) is the least admissible integer
(\(0\) for odd \(p\), \(1\) for \(p=2\)), then \(p^{3t+1}\le8p\). Otherwise
\(t-1\) is admissible and \(p^{t-1}(p-1)<\Delta\), so
\(p^t<p\Delta/(p-1)\le2\Delta\) and \(p^{3t+1}<8p\Delta^3\).
\end{proof}

\begin{remark}
\label{unb:any-rank}
Without the rank hypothesis the same arguments apply with \(3t\) replaced by
\(t\cdot\operatorname{rank}G\), \(o\) by \(\ord(\alpha)\), and \(\Kos\) by
\(\Kos'(G,\alpha)=\min\{[G:H]\max(1,\ord(\alpha)/\exp(G/H)):
\res_H\alpha=0\}\). Always \(\Kos'\le\Kos\), by \eqref{ab:cup-elementary},
and \(\Kos'=\Kos\) in rank at most three (Corollary~\ref{gap:kos-formula}(c)).
\end{remark}

\begin{corollary}
\label{unb:exact}
Let \(G\) be an abelian \(p\)-group of rank at most three and
\(\alpha\in H^3(G,\T)\).
\begin{enumerate}[label=\textup{(\alph*)}]
\item \(\efin(G,\alpha)\ge\min\{\Kos(G,\alpha),p^p\}\). In particular, if
 \(\Kos(G,\alpha)\le p^p\), then \(\efin=\eab=\ecent=\Kos\) for \(\alpha\).
\item If \(\log_p(\Kos(G,\alpha)/o)+\frac12\log_p(\Kos(G,\alpha)/
 \crk(G,\alpha))\le p-\frac32\), then \(\efin=\eab=\ecent=\Kos\) for
 \(\alpha\).
\end{enumerate}
\end{corollary}

\begin{proof}
By Lemma~\ref{ab:primary}(iv) and Corollary~\ref{abc:ecent} it suffices to
exclude a cover by a \(p\)-group with \(n=|K|<\Kos\), in (a) also with
\(n<p^p\). Take any \(V\). (a) Here \(|K^{\mathrm{ab}}|\le n\le p^{p-1}\), and
Theorem~\ref{unb:small-rank} gives \(n\ge\Kos\). (b) Since
\(\exp(K^{\mathrm{ab}})\,\eta=0\),
\(\exp K^{\mathrm{ab}}\ge\ord(d\alpha)\ge o/d\), and \(d^2\le n/\crk\) by
\eqref{unb:block}. As \(n\le\Kos/p\), the \(p\)-rank of \(K^{\mathrm{ab}}\) is
at most \(1+\log_p(|K^{\mathrm{ab}}|/\exp K^{\mathrm{ab}})\le1+\log_p(nd/o)\le
\log_p(\Kos/o)+\frac12\log_p(\Kos/\crk)-\frac12\le p-2\), and
Theorem~\ref{unb:small-rank} gives \(n\ge\Kos\).
\end{proof}

Corollaries~\ref{unb:polylog-cor} and~\ref{unb:exact}(a) combine to a bound
that does not depend on \(p\).

\begin{corollary}[A bound uniform in \(p\)]
\label{unb:uniform}
Let \(G\) be an abelian \(p\)-group of rank at most three and
\(0\ne\alpha\in H^3(G,\T)\). Then
\(\Kos(G,\alpha)\le8\bigl(\log_2\Kos(G,\alpha)\bigr)^4\,\efin(G,\alpha)\).
\end{corollary}

\begin{proof}
As \(\alpha\ne0\), \(\Kos\ge\crk\ge2\), so \(8(\log_2\Kos)^4\ge8\). If
\(\Kos\le p^p\), then \(\efin=\Kos\) by Corollary~\ref{unb:exact}(a).
Otherwise \(\log_2\Kos>p\log_2p\ge p\ge2\), and
\(\Delta=\log_p(\Kos/o)\le\log_p\Kos\le\log_2\Kos\); so
\(p\max(1,\Delta)^3\le(\log_2\Kos)^4\), and
Corollary~\ref{unb:polylog-cor} gives the claim.
\end{proof}

\subsection{The gap is unbounded}

\begin{corollary}
\label{unb:homogeneous}
Let \(G=(\Z/p^k)^3\) with \(p\ge3k\). Then \(\efin=\eab=\ecent=\Kos\) for
every class, and \(\max_\alpha\efin(G,\alpha)/\crk(G,\alpha)
=p^{\lfloor(2k-1)/3\rfloor}\).
\end{corollary}

\begin{proof}
\(\Kos(G,\alpha)\le|G|=p^{3k}\le p^p\) (Corollary~\ref{ab:summand}), so
Corollary~\ref{unb:exact}(a) applies; the maximum is Theorem~\ref{gap:max},
whose exceptional case \((p,k)=(2,3)\) does not occur.
\end{proof}

In the same way, for odd \(p\ge3k+2\) every class of
\(\Z/p^{k+1}\oplus(\Z/p^k)^2\) and of \((\Z/p^{k+1})^2\oplus\Z/p^k\) has
\(\efin=\Kos\), and the largest value of \(\efin/\crk\) there is
\(p^{\lfloor2k/3\rfloor}\), by Theorem~\ref{gap:envelope-family} and
Corollary~\ref{gap:bound3} for \(k\ge2\) and by Theorem~\ref{ab:squarefree}
for \(k=1\). By Theorem~\ref{urb:rank-three} the restriction on \(p\) is
not needed: both statements hold for every odd \(p\).

\begin{corollary}
\label{unb:unbounded}
Let \(p\) be a prime, \(b\ge2\), \(k=3b-1\), \(G=(\Z/p^k)^3\), and let
\(\alpha_b=[t_{123}]+S_{p^{k-b}q_0}\) be the class of
Lemma~\ref{gap:family}. Then \(\crk(G,\alpha_b)=o(\alpha_b)=p^{3b-1}\),
\(\Kos(G,\alpha_b)=p^{5b-2}\), and for every admissible \(t\)
\[
 \frac{\efin(G,\alpha_b)}{\crk(G,\alpha_b)}\ \ge\
 p^{(2b-1)(1-1/\varepsilon_t)-3t}.
\]
For odd \(p\) and \(t=0\) the right side is \(p^{(2b-1)(p-2)/(p-1)}\); for
\(p=2\) and \(t=1\) it is \(2^{(2b-1)/2-3}\). In particular, for every prime
\(p\), \(\efin/\crk\) is unbounded on the groups \((\Z/p^k)^3\), \(k\ge1\).
\end{corollary}

\begin{proof}
Lemma~\ref{gap:family} gives \(\crk=p^{\max(k,3b-1)}=p^{3b-1}\) and
\(\Kos=p^{k+2b-1}=p^{5b-2}\), and \(o=p^k\) since the coefficient of
\([t_{123}]\) is a unit. Theorem~\ref{unb:polylog} gives
\(\efin/\crk\ge p^{-3t+(3b-1)/\varepsilon_t+(5b-2)(1-1/\varepsilon_t)-(3b-1)}\),
which is the claim.
\end{proof}

For \(p=2\) the bound of Corollary~\ref{unb:unbounded} exceeds \(1\) only for
\(b\ge4\), that is, from \((\Z/2^{11})^3\) on: for \(t=1\) this needs
\((2b-1)/2>3\), and larger \(t\) need larger \(b\). For small \(k\) the exact
values are better: \(\efin/\crk=4\) for the classes \(\alpha_u\) on
\((\Z/8)^3\) (Theorem~\ref{zc:main}). By
Corollary~\ref{urb:homogeneous}(iii), in fact
\(\efin(\alpha_b)/\crk(\alpha_b)=p^{2b-1}\) for every \(p\) and \(b\ge2\).

\begin{remark}[The growth of the largest ratio]
\label{unb:growth}
On \(G=(\Z/p^k)^3\) the largest value of \(\efin/\crk\) is
\(p^{\lfloor(2k-1)/3\rfloor}\) (\(4\) for \((p,k)=(2,3)\)) by
Corollary~\ref{urb:homogeneous}. The methods of this section alone give it
up to a polylogarithmic factor. Indeed \(\efin\le\Kos\), so it is at most
\(p^{\lfloor(2k-1)/3\rfloor}\) (\(4\) for \((p,k)=(2,3)\)) by
Theorem~\ref{gap:max}. Conversely, for every class
\(\Delta=\log_p(\Kos/o)\le\log_p|G|=3k\) (Corollary~\ref{ab:summand}), so
Corollary~\ref{unb:polylog-cor} gives \(\efin\ge\Kos/(216pk^3)\); applied to
a class with the largest \(\Kos/\crk\), this gives
\(\max_\alpha\efin/\crk\ge p^{\lfloor(2k-1)/3\rfloor}/(216pk^3)\). So
\(\log_p\max_\alpha\efin/\crk=\lfloor(2k-1)/3\rfloor-O(\log_pk)\) for
every fixed \(p\).
\end{remark}

For odd \(p\), the classes \(\alpha_m\) of Theorem~\ref{gap:envelope-family}
with \(k=3m\) and \(b=m\), on \(\Z/p^{3m+1}\oplus(\Z/p^{3m})^2\), have
\(\crk=o=p^{3m}\) and \(\Kos=p^{5m}\); Theorem~\ref{unb:polylog} with
\(t=0\) gives \(\efin/\crk\ge p^{2m(p-2)/(p-1)}\), and for \(p\ge3m+2\)
Corollary~\ref{unb:exact}(b) gives \(\efin=\Kos=p^{2m}\crk\). By
Theorem~\ref{urb:rank-three}, \(\efin=\Kos=p^{2m}\crk\) for every odd
\(p\).
\section{Exactness in rank three}
\label{tw:section}

In this section we prove that, on an abelian \(p\)-group \(G\) of rank at
most three, a twisted row completion with kernel \(K\) kills only classes
\([\mathcal L_\eta]\) with \(\Kos\le|K|\), for every prime \(p\) and every
exponent of \(G\) (Theorem~\ref{tw3:main} and
Corollary~\ref{tw3:cor}(i)). Hence \(\etw=\Kos\),
\(\efin\ge\min\{\Kos,p^2\crk\}\), and \(\efin=\Kos\) for every class with
\(\Kos\le p^2\crk\), in particular whenever \(\exp\Lambda^3G\le p^4\)
(Corollary~\ref{tw3:cor}). The argument uses a ring structure. The submodule
of \(\widehat K\) spanned by the orbit of \(0\) under the affine action is a
commutative nilpotent ring, the acting group maps to its circle group, and
the order of the crossed homomorphism is bounded in terms of the exponent of
that circle group.

\subsection{Regular orbits and radical rings}

\begin{lemma}[Regular abelian subgroups of holomorphs]
\label{arb:radical}
Let \(N\) be a finite abelian \(p\)-group and \(T\) an abelian \(p\)-subgroup
of \(\Hol(N)=N\rtimes\Aut(N)\) acting simply transitively on \(N\). For
\(a\in N\) let \(r_a\in T\) be the element with \(r_a(0)=a\), and write
\(r_a(x)=A_ax+a\) with \(A_a\in\Aut(N)\).
\begin{enumerate}[label=\textup{(\roman*)}]
\item The product \(ab=A_ab-b\) makes \(N\) a commutative, associative,
 nilpotent ring, and \(r_ar_b=r_{a+b+ab}\).
\item In the unitalization \(N^+=\Z/p^s\oplus N\), \(p^s=\exp N\), the map
 \(r_a\mapsto1+a\) is an isomorphism of \(T\) onto the group \(1+N\);
 so \((1+a)^{\exp T}=1\), and \(N/N^2\cong(1+N)/(1+N^2)\) is a quotient of
 \(T\).
\item Let \(\lambda:T\to N\), \(r_a\mapsto a\), be the crossed homomorphism
 of the affine action. For an integer \(m\), \(m[\lambda]=0\) in
 \(H^1(T,N)\) if and only if \(ma=a\varphi\) for some \(\varphi\in N\) and
 all \(a\in N\).
\item If \(N^j=N^{j+1}\), then \(N^j=0\); hence \(N^{r+1}=0\) if
 \(|N|=p^r\). If \(N/N^2\) is cyclic, generated by the image of \(x\), then
 \(N\) is spanned by \(x,x^2,x^3,\dots\), and \(\exp(T)[\lambda]=0\).
\end{enumerate}
\end{lemma}

Parts (i) and (ii) are \cite[Proposition~2]{FCC}, which extends the
elementary abelian case of Caranti, Dalla Volta and Sala \cite{CDVS}; we
include the short argument. For the relation between radical rings and braces see
\cite{Rump}. A finite nilpotent ring \(R\) is a radical ring in the sense of
Jacobson, and \((R,+,\circ)\) is then a two-sided brace
\cite[Proposition~2.6]{CJO}. Left braces with additive group \(N\)
correspond to regular subgroups of \(\Hol(N)\)
\cite[Proposition~2.3]{Bachiller} (for skew braces see
\cite[Theorem~4.2 and Proposition~4.3]{GV}), and to groups with a bijective
crossed homomorphism into a module \cite[Section~5]{CJO};
Lemma~\ref{arb:radical} is the case of an abelian regular subgroup \(T\),
where by part~(i) the brace comes from a commutative nilpotent ring.

\begin{proof}
(i) \(r_ar_b(0)=a+b+ab\). Commutativity of \(T\) gives \(ab=ba\), and
\(ab\) is additive in \(b\), hence in \(a\). Since \(r_a\mapsto A_a\) is a
homomorphism, \(A_{a+b+ab}c=A_aA_bc\), and expanding gives
\((ab)c=a(bc)\). Each \(A_a\) is an automorphism of \(p\)-power order
of the \(p\)-group \(N\), hence unipotent, so multiplication by \(a\) is
nilpotent; a finite commutative ring all of whose elements are nilpotent is
nilpotent. (ii) \((1+a)(1+b)=1+a+b+ab\), and \(1+x\mapsto x+N^2\) is a
homomorphism of \(1+N\) onto \(N/N^2\) with kernel \(1+N^2\). (iii)
\(m\lambda\) is principal iff \(ma=A_a\varphi-\varphi=a\varphi\) for all
\(a\). (iv) If \(N^j=N^{j+1}\), then \(N^j=N^{j+k}\) for all \(k\), which is
\(0\) for large \(k\). If \(N=M+N^2\), \(M\) the span of the powers of
\(x\), then \(N=M+N^k\) for all \(k\). Put \(e=\exp T\) and
\(\varphi=-\sum_{j\ge2}\binom ejx^{j-1}\); then \((1+x)^e=1\) gives
\(ex=x\varphi\), hence \(ex^k=x^{k-1}(ex)=x^k\varphi\), and (iii) applies.
\end{proof}

If a finite abelian \(p\)-group \(P\) acts on \(N\) with a bijective crossed
homomorphism \(\lambda:P\to N\), then \(g\mapsto(x\mapsto g\cdot x+\lambda(g))\)
embeds \(P\) in \(\Hol(N)\) as such a \(T\), with crossed homomorphism
\(\lambda\); so (i)--(iv) apply, and \((N,\circ)\),
\(a\circ b=a+b+ab\), is isomorphic to \(P\).

\begin{lemma}[Truncated logarithm]
\label{tw:trunc-log}
Let \(R\) be a finite commutative nilpotent ring of \(p\)-power order, \(p\)
any prime, and \(I=pR+R^p\). Then
\(1+r\mapsto\log(1+(r+I))\), with
\(\log(1+x)=\sum_{k<p}(-1)^{k+1}x^k/k\), is a homomorphism of the group
\(1+R\cong(R,\circ)\) onto \((R/I,+)\) with kernel \(1+I\). In particular
\(u^p\in1+I\) for every \(u\in1+R\), and \(\dim_{\F_p}R/I\) is at most the
rank of \((R,\circ)\).
\end{lemma}

\begin{proof}
Reduction modulo \(I\) maps \(1+R\) onto \(1+R/I\), with kernel \(1+I\). The
ring \(R/I\) has characteristic \(p\) and \((R/I)^p=0\), so the truncated
logarithm is a homomorphism from \(1+R/I\) to \((R/I,+)\): in
\(\mathbb Q[[a,b]]\) the identity \(\log((1+a)(1+b))=\log(1+a)+\log(1+b)\)
holds, its homogeneous components of degree less than \(p\) involve only the
terms with \(k<p\) and have \(p\)-integral coefficients, and the components
of degree at least \(p\) vanish on \(R/I\). It is injective, since
\(\log(1+r)\equiv r\) modulo \((R/I)^{j+1}\) for \(r\in(R/I)^j\), hence
bijective. The last assertions hold because \((R/I,+)\) is elementary
abelian.
\end{proof}

\begin{lemma}[Exponent of a radical ring]
\label{tw:brace-exponent}
Let \(p\ge5\) and let \(R\) be a finite commutative nilpotent ring of
\(p\)-power order whose circle group \((R,\circ)\) has rank at most three.
Then \(eR=0\), where \(e=\exp(R,\circ)\).
\end{lemma}

\begin{proof}
Put \(I=pR+R^p\), an ideal. By Lemma~\ref{tw:trunc-log}, the elementary
abelian group \(R/I\) is a quotient of \((R,\circ)\), and
\(\dim_{\F_p}R/I\le3\). The
powers of the nilpotent ring \(R/I\) decrease strictly until they vanish, so
\((R/I)^4=0\), that is, \(R^4\subseteq pR+R^p\). Multiplying by \(R^{m-4}\)
gives \(R^m\subseteq pR+R^{m+p-4}\) for \(m\ge4\); as \(p-4\ge1\) and \(R\) is
nilpotent, \(R^4\subseteq pR\), and then \(R^{4t}\subseteq p^tR\) for
\(t\ge0\).

Let \(a\in R\). Since \(e\) is a power of \(p\) and \((1+a)^e=1\),
\(0=\sum_{k=1}^{e}\binom ek a^k\). Let \(k\ge2\), \(v=v_p(k)\le v_p(e)\), and
write \(\binom ek=\frac{e}{p^v}\cdot\frac{p^v}{k}\binom{e-1}{k-1}\) with
\(p^v/k\) \(p\)-integral. If \(v=0\), then \(\binom eka^k\in e\,aR\). If
\(v\ge1\), then \(k\ge p^v\) and
\(a^{k-1}\in p^{\lfloor(k-1)/4\rfloor}R\subseteq p^vR\), because
\(\lfloor(p^v-1)/4\rfloor\ge v\) for \(p\ge5\); so again
\(\binom eka^k\in e\,aR\). Hence \(e\,a(1+r)=0\) for some \(r\in R\), and
\(ea=0\) because \(1+r\) is a unit of the unitalization.
\end{proof}

The hypothesis \(p\ge5\) is needed. Let \(\mathcal O=\Z_3[\zeta_3]\),
\(\varpi=1-\zeta_3\), so that \(3=-\zeta_3^2\varpi^2\), and
\(R=\varpi\mathcal O/9\mathcal O=\varpi\mathcal O/\varpi^4\mathcal O\), of
order \(27\). For \(x=\varpi y\in R\),
\((1+x)^3-1=3x+3x^2+x^3=\varpi^3(y^3-\zeta_3^2y)+3x^2\in\varpi^4\mathcal O\),
because \(y^3\equiv y\) and \(\zeta_3\equiv1\) modulo \(\varpi\); so
\((R,\circ)\) is elementary abelian of rank three, while \(3\varpi\ne0\) in
\(R\). Here \((R,+)\cong\Z/9\oplus\Z/3\) has rank \(2=p-1\), and elements of
additive order \(9\) have multiplicative order \(3\); braces with the same
behavior, built from \(\Z_p[\zeta_p]\) but with non-abelian multiplicative
group, are given in \cite[Proposition~2.10 and Section~5]{CDC}.

\begin{remark}[Relation to braces]
\label{tw:fcc}
Lemma~\ref{tw:brace-exponent} is a special case of known results on braces.
By \cite[Proposition~2.6]{CJO}, \((R,+,\circ)\) is a two-sided brace of
\(p\)-power order, and \((R,\circ)\) is abelian. For an abelian \(p\)-group
the rank is the largest \(r\) such that the group has an elementary abelian
subgroup of order \(p^r\), which is the rank of \cite[Definition~2.1]{CDC}.
As \(3<p-1\), \cite[Theorem~2.2]{CDC} shows that \((R,+)\) and \((R,\circ)\)
have the same rank and the same number of elements of each order; in
particular \(\exp(R,+)=e\), that is, \(eR=0\). The first paragraph of the
proof above gives the rank bound of \cite[Theorem~2.2]{CDC} directly for
commutative \(R\):
\(R^p\subseteq R^4\subseteq pR\), so \(I=pR\) and \((R,+)\) has \(p\)-rank
\(\dim_{\F_p}R/pR\le3\). Given this bound, \(eR=0\) also follows from
\cite[Theorem~1]{FCC} (a finite abelian \(p\)-group of \(p\)-rank \(m\) with
\(m+1<p\) is isomorphic to every regular abelian subgroup of its holomorph),
applied to the regular action \(x\mapsto a\circ x=a+(1+a)x\) of \((R,\circ)\)
on \(R\), or from \cite[Theorem~2.5]{Bachiller}, which extends this to all
finite left braces of \(p\)-power order whose additive group has \(m\)
cyclic factors with \(m+2\le p\). We keep the short proof because it is self-contained and uses
only Lemma~\ref{tw:trunc-log}, which is needed again in the proof of
Theorem~\ref{rr:all}, and because its binomial argument is the model for
case~(b) of that proof.
\end{remark}

\begin{lemma}[Elementary regular structures for \(p=2\)]
\label{arb:regular-small}
In the setting of Lemma~\ref{arb:radical}, let \(p=2\) and let \(T\) be
elementary abelian of rank at most three. Then \(2[\lambda]=0\).
\end{lemma}

\begin{proof}
Let \(d\) be the rank of \(V=N/N^2\), a quotient of \(T\); the case \(d=1\)
is Lemma~\ref{arb:radical}(iv). Here \(|N|\le8\). Let \(d\ge2\). Then
\(|N^2|\le2\), \(N^3=0\), and \((1+a)^2=1\) gives
\(2a=-a^2\). If \(N^2=0\), take \(\varphi=0\) in
Lemma~\ref{arb:radical}(iii). Otherwise \(N^2=\{0,z\}\) with
\(2z=-z^2=0\), so \(2a=a^2\), and \(\mathfrak b(\bar a,\bar b)=ab\) is a symmetric
bilinear form on \(V\) with values in \(N^2=\F_2\). The map
\(\bar a\mapsto\mathfrak b(\bar a,\bar a)\) is additive and vanishes on the radical
of \(\mathfrak b\), so it equals \(\mathfrak b(\cdot,\bar\varphi)\) for some
\(\bar\varphi\in V\); for a lift \(\varphi\), \(a\varphi=a^2=2a\).
\end{proof}

\subsection{Twisted row completions in rank three}
\label{tw3:section}

Let \(G\) be an abelian \(p\)-group of rank at most three. By
Proposition~\ref{arb:abelian-reduction}, a cover by a \(p\)-group with kernel
of order less than \(p^2\crk(G,\alpha)\) that kills \(\alpha\) is a twisted
row completion. In this subsection we show that a twisted row completion
with kernel \(K\) kills only classes \([\mathcal L_\eta]\) with
\(\Kos\le|K|\) (Theorem~\ref{tw3:main} when \(K\) is a \(p\)-group, and
Corollary~\ref{tw3:cor}(i) in general); no assumption is made on the sizes
of the orbits of the affine action. The proofs are by hand.

A \emph{radical ring} is a finite commutative, associative ring \(R\),
without unit, of \(p\)-power order, all of whose elements are nilpotent; then
\(R\) is nilpotent (proof of Lemma~\ref{arb:radical}(i)). Its \emph{circle
group} \(U(R)=(R,\circ)\), \(a\circ b=a+b+ab\), is identified with the
group \(1+R\) of units of \(R^+=\Z/p^s\oplus R\), \(p^s=\exp(R,+)\), as in
Lemma~\ref{arb:radical}(ii). Let \(\mathfrak n(R)\) be the least integer
\(n\ge1\) such that \(na=a\varphi\) for one \(\varphi\in R\) and all
\(a\in R\). The group \(U(R)\) acts simply transitively on \(R\) by
\(x\mapsto a\circ x=a+(1+a)x\), with crossed homomorphism \(a\mapsto a\), and
the ring of Lemma~\ref{arb:radical}(i) for this action is \(R\) itself. So
Lemma~\ref{arb:radical}(iii) identifies \(\mathfrak n(R)\) with the order of
the class of this crossed homomorphism, and Lemma~\ref{arb:radical}(iv) gives
\(\mathfrak n(R)\mid\exp U(R)\) when \(R/R^2\) is cyclic.

\begin{lemma}
\label{rr:nu}
Let \(R\) be a radical ring.
\begin{enumerate}[label=\textup{(\roman*)}]
\item The integers \(n\) such that \(na=a\varphi\) for some
 \(\varphi\in R\) and all \(a\in R\) are the multiples of \(\mathfrak n(R)\);
 in particular \(\mathfrak n(R)\mid\exp(R,+)\).
\item If \(J\) is an ideal of \(R\), then
 \(\mathfrak n(R/J)\mid\mathfrak n(R)\mid\exp(J,+)\,\mathfrak n(R/J)\).
\item If \(S\) is a subring of \(R\) and \(p^jR\subseteq S\), then
 \(\mathfrak n(R)\mid p^j\mathfrak n(S)\).
\end{enumerate}
\end{lemma}

\begin{proof}
(i) The set of such \(n\) is closed under sums and integer multiples (add
the elements \(\varphi\)), and it contains \(\exp(R,+)\), with
\(\varphi=0\). (ii) The first divisibility is clear. If
\(n'=\mathfrak n(R/J)\) and \(n'a-a\varphi'\in J\) for all \(a\), then
\(\exp(J,+)\,n'a=a\,(\exp(J,+)\varphi')\). (iii) If
\(\mathfrak n(S)s=s\psi\) for all \(s\in S\), with \(\psi\in S\), then
\(\mathfrak n(S)p^ja=(p^ja)\psi=a\,(p^j\psi)\) for \(a\in R\).
\end{proof}

\begin{lemma}[The ring of a crossed homomorphism]
\label{tw3:ring}
Let \(G\) be a finite abelian \(p\)-group, \(N\) a finite \(G\)-module of
\(p\)-power order, and \(\lambda\in Z^1(G,N)\),
\(\lambda(gh)=\lambda(g)+g\lambda(h)\), such that \(\lambda(G)\) generates
\(N\).
\begin{enumerate}[label=\textup{(\roman*)}]
\item There is a unique bilinear product on \(N\) with
 \(\lambda(g)\,x=gx-x\) for all \(g\in G\) and \(x\in N\). It makes \(N\) a
 radical ring \(R_\lambda\), on which \(g\) acts as multiplication by
 \(1+\lambda(g)\in R_\lambda^+\).
\item \(\lambda:G\to U(R_\lambda)\) is a homomorphism with kernel
 \(\{g:\lambda(g)=0\}\), and its image \(\lambda(G)\) generates \((N,+)\).
\item For an integer \(m\), \(m[\lambda]=0\) in \(H^1(G,N)\) if and only if
 \(ma=a\varphi\) for some \(\varphi\in N\) and all \(a\in N\). So
 \([\lambda]\) has order \(\mathfrak n(R_\lambda)\).
\end{enumerate}
\end{lemma}

\begin{proof}
(i) For \(g,h\in G\), the crossed homomorphism identity gives
\((g-1)\lambda(h)=\lambda(gh)-\lambda(g)-\lambda(h)\), which is symmetric in
\(g\) and \(h\). For \(x=\sum_ic_i\lambda(g_i)\) with \(c_i\in\Z\) put
\(T_x=\sum_ic_i(g_i-1)\in\operatorname{End}(N)\). If \(x=0\), then
\(T_x\lambda(h)=\sum_ic_i(h-1)\lambda(g_i)=(h-1)x=0\) for every \(h\in G\), so
\(T_x=0\), because the \(\lambda(h)\) generate \(N\). Hence \(x\mapsto T_x\) is
a well-defined additive map, and \(xy=T_x(y)\) is the unique bilinear product
with \(\lambda(g)x=(g-1)x\). It is commutative, since
\(\lambda(g)\lambda(h)=(g-1)\lambda(h)\) is symmetric in \(g,h\). For
\(x=\lambda(g)\) and \(y=\lambda(h)\) we have
\(xy=\lambda(gh)-\lambda(g)-\lambda(h)\), so
\(T_{xy}=(gh-1)-(g-1)-(h-1)=T_xT_y\); by bilinearity \(T_{xy}=T_xT_y\) for all
\(x,y\), which is associativity. Each \(g\in G\) acts on the \(p\)-group \(N\)
by an automorphism of \(p\)-power order, which is unipotent, so \(g-1\) is
nilpotent; the \(T_x\) commute, so every \(T_x\) is nilpotent, and
\(x^{k+1}=T_x^k(x)=0\) for large \(k\).
(ii) \(\lambda(gh)=\lambda(g)+\lambda(h)+(g-1)\lambda(h)
=\lambda(g)\circ\lambda(h)\).
(iii) \(m[\lambda]=0\) means \(m\lambda(g)=g\varphi-\varphi=\lambda(g)\varphi\)
for some \(\varphi\in N\) and all \(g\); both sides are additive in
\(\lambda(g)\), and the \(\lambda(g)\) generate \(N\).
\end{proof}

For a regular structure (\(\lambda\) bijective) this is the ring of
Lemma~\ref{arb:radical}. If \(\lambda\) is injective, then \(\lambda(G)\cong G\)
is a subgroup of index \(|N|/|G|\) of \(U(R_\lambda)\).

\begin{lemma}[Additive and circle exponents]
\label{tw3:exp}
Let \(R\) be a radical ring of \(p\)-power order. For \(y\in R\), the order of
\(py\) in \(U(R)\) equals its additive order. Hence \(\exp(R,+)\) divides
\(p\exp U(R)\).
\end{lemma}

\begin{proof}
Let \(k\ge1\), \(y\in R\) and \(z=p^ky\). In \(R^+\),
\[
 (1+z)^p-1=\sum_{i=1}^{p-1}\binom pi z^i+z^p=p^{k+1}y\,w,
\]
where \(w=1+\sum_{i=2}^{p-1}\frac1p\binom pi z^{i-1}+p^{kp-k-1}y^{p-1}\) and
\(kp-k-1\ge0\); so \(w\in1+R\) is a unit of \(R^+\). Applying this with
\(k=j+1\) and \(yw_j\) in place of \(y\), induction on \(j\) gives
\((1+py)^{p^j}=1+p^{j+1}y\,w_j\) with \(w_j\in1+R\). Hence
\((1+py)^{p^j}=1\) if and only if \(p^j(py)=0\). With
\(p^j=\exp U(R)\) this gives \(p^{j+1}y=0\) for every \(y\in R\).
\end{proof}

\begin{lemma}
\label{tw3:index}
Let \(P\le U\) be finite abelian \(p\)-groups. Then \(\exp U\) divides
\([U:P]\exp P\). If \(\operatorname{rank}P\le3<\operatorname{rank}U\), then
\(p\exp U\) divides \([U:P]\exp P\).
\end{lemma}

\begin{proof}
For \(u\in U\), \(u^{[U:P]}\in P\), which gives the first assertion. Let the
cyclic factors of \(U\) and \(P\) have orders \(p^{b_1}\ge p^{b_2}\ge\cdots\)
and \(p^{a_1}\ge p^{a_2}\ge\cdots\), with \(b_i=0\), \(a_i=0\) beyond the
ranks. For every \(k\ge0\), \(p^kP\le p^kU\), so the number of \(i\) with
\(a_i>k\), which is the rank of \(p^kP\), is at most the number of \(i\) with
\(b_i>k\); hence \(a_i\le b_i\) for all \(i\). If \(\operatorname{rank}P\le3\),
then \([U:P]\exp P=p^{\sum_ib_i-a_2-a_3}\), and
\(\sum_ib_i-a_2-a_3\ge b_1+b_4\ge b_1+1\) when \(\operatorname{rank}U\ge4\).
\end{proof}

For \(p=2\) we use the rings
\(\mathcal O_t=\Z_2[x]/(\Phi_{2^t}(x))\cong\Z_2[\zeta_{2^t}]\), \(t\ge1\), of
Subsection~\ref{unb:levels-sub} (with \(p=2\) and \(i=t\)): a discrete
valuation ring with uniformizer \(\varpi=\zeta_{2^t}-1\), residue field
\(\F_2\) and ramification index \(\ell=2^{t-1}\), so that
\(2=u\varpi^\ell\) with \(u\) a unit. Here \(\zeta_{2^t}\) is the image of
\(x\).

\begin{lemma}[Square-zero lemma for \(p=2\)]
\label{rr:sqzero}
Let \(R\) be a radical ring of \(2\)-power order and \(t\ge1\), and suppose
that \(U(R)\) has exponent dividing \(2^t\) and rank at most \(2^{t-1}\). Then
\(2\bigl((1+a)^{2^{t-1}}-1\bigr)=0\) for every \(a\in R\).
\end{lemma}

\begin{proof}
Let \(\ell=2^{t-1}\), \(g=1+a\), \(w=g^{\ell}-1\in R\), and let
\(R_0\subseteq R^+\) be the subring generated by \(1\) and \(a\). Since
\(g^{2^t}=1\), \(w(w+2)=0\), that is \(w^2=-2w\), and
\(w+2=g^\ell+1=\Phi_{2^t}(g)\). As \(R^+\) is finite of \(2\)-power order,
\(f\mapsto f(g)\) is a ring homomorphism of \(\Z_2[x]\) onto \(R_0\), and
\(\Phi_{2^t}(g)\) annihilates the cyclic \(R_0\)-module \(wR_0\). So \(wR_0\)
is a cyclic module over \(\Z_2[x]/(\Phi_{2^t}(x))=\mathcal O_t\), generated
by \(w\), and as \(\mathcal O_t\) is a discrete valuation ring there are
\(k\ge0\) and an isomorphism of \(\mathcal O_t\)-modules
\[
 \psi:\mathcal O_t/\varpi^k\mathcal O_t\to wR_0,\qquad
 f(\zeta_{2^t})+\varpi^k\mathcal O_t\mapsto w\,f(g)\quad(f\in\Z_2[x]).
\]
Since \(w^2=-2w\), \(\psi(y)\psi(y')=-2\psi(yy')\); so \(wR_0\subseteq R\)
is closed under multiplication, and \(\psi(y)\circ\psi(y')=\psi(y\star y')\)
with \(y\star y'=y+y'-2yy'\). Hence \(1+wR_0\) is a subgroup of \(U(R)\), and
\(\psi\) is an isomorphism of \((\mathcal O_t/\varpi^k\mathcal O_t,\star)\)
onto \((wR_0,\circ)\). As \((1-2y)(1-2y')=1-2(y\star y')\), the map
\(y\mapsto1-2y\) induces an isomorphism of
\((\mathcal O_t/\varpi^k\mathcal O_t,\star)\) onto
\((1+2\mathcal O_t)/(1+2\varpi^k\mathcal O_t)
=(1+\varpi^\ell\mathcal O_t)/(1+\varpi^{\ell+k}\mathcal O_t)\). It is well
defined because \(1-2(y+\varpi^kz)=(1-2y)\bigl(1-2\varpi^kz(1-2y)^{-1}\bigr)\)
for \(y,z\in\mathcal O_t\), injective because
\(1-2y\in1+2\varpi^k\mathcal O_t\) if and only if
\(y\in\varpi^k\mathcal O_t\), and clearly onto. Suppose that \(2w\ne0\).
Then \(\psi(2)\ne0\), so \(2\notin\varpi^k\mathcal O_t\) and \(k\ge\ell+1\),
and \((wR_0,\circ)\) maps onto
\((1+\varpi^\ell\mathcal O_t)/(1+\varpi^{2\ell+1}\mathcal O_t)\). This
group has order \(2^{\ell+1}\) and is elementary abelian:
\((1+\varpi^\ell z)^2=1+\varpi^{2\ell}z(u+z)\), and
\(z(u+z)\in\varpi\mathcal O_t\) because \(\mathcal O_t/\varpi\mathcal
O_t=\F_2\). So the subgroup \(1+wR_0\) of \(U(R)\) has rank at least
\(2^{t-1}+1\), a contradiction.
\end{proof}

\begin{theorem}[Radical rings of rank at most three]
\label{rr:all}
Let \(R\) be a radical ring of \(p\)-power order whose circle group
\(U=U(R)\) has rank at most three. Then \(\mathfrak n(R)\) divides
\(\exp U\).
\end{theorem}

\begin{proof}
Put \(e=\exp U\). If \(R/R^2\) is cyclic, \(\mathfrak n(R)\mid e\) by
Lemma~\ref{arb:radical}(iv) (see the paragraph before Lemma~\ref{rr:nu}); so
let \(R/R^2\) be non-cyclic.

\emph{Odd \(p\).} We argue by induction on \(|R|\). Put \(I_1=pR+R^p\),
\(d=\dim_{\F_p}R/(pR+R^2)\), \(r_1=\dim_{\F_p}R/I_1\) and
\(r=\operatorname{rank}U\). By Lemma~\ref{tw:trunc-log}, \(U^p\le1+I_1\) and
\(r_1\le r\); also \(d\le r_1\), as \(I_1\subseteq pR+R^2\), and \(d\ge2\),
as \(R/R^2\) is not cyclic.

(a) If \(r_1=r\), then \(U^p\) and \(1+I_1\) have the same index
\(p^r\) in \(U\), so \(U^p=1+I_1=U(I_1)\). This circle group has rank at
most three and exponent \(e/p\), and \(I_1\ne R\). By induction
\(\mathfrak n(I_1)\mid e/p\), and Lemma~\ref{rr:nu}(iii), with
\(pR\subseteq I_1\), gives \(\mathfrak n(R)\mid e\).

(b) If \(r_1=d\), then \(I_1=pR+R^2\), that is, \(R^2\subseteq pR+R^p\). As
\(R^p=R^{p-2}R^2\) and \(p-2\ge1\), this gives
\(R^2\subseteq pR+R^{2+m(p-2)}\) for every \(m\ge0\), so \(R^2\subseteq pR\)
because \(R\) is nilpotent; then \(R^k\subseteq p^{k-1}R\) for \(k\ge1\). Let
\(a\in R\). In \(0=(1+a)^e-1=\sum_{k\ge1}\binom eka^k\), let \(k\ge2\), and
write \(k=p^vk'\) with \(p\nmid k'\). Then \(a^{k-1}\in p^vR\): this is clear
if \(v=0\), and if \(v\ge1\), then \(k\ge p^v\ge v+2\) and
\(a^{k-1}\in p^{k-2}R\subseteq p^vR\). Write \(a^{k-1}=p^vb\) with \(b\in R\).
From \(k\binom ek=e\binom{e-1}{k-1}\) we get
\(\binom eka^k=\binom ek p^v\,ab=e\binom{e-1}{k-1}k'^{-1}ab\in e\,aR\), where
\(k'^{-1}\) is an inverse of \(k'\) modulo \(p^s\). Hence \(e\,a(1+r')=0\) for
some \(r'\in R\), so \(ea=0\). Thus \(eR=0\) and \(\mathfrak n(R)\mid e\) by
Lemma~\ref{rr:nu}(i).

Since \(2\le d\le r_1\le r\le3\), (a) or (b) applies. For \(p\ge5\),
Lemma~\ref{tw:brace-exponent} gives \(eR=0\) directly.

\emph{\(p=2\).} Let \(e=2^t\); we argue by induction on \(t\). If \(t=0\),
then \(R=0\); if \(t=1\), Lemma~\ref{arb:regular-small}, applied to the
action of \(U\) on \(R\), gives \(\mathfrak n(R)\mid2\). Let \(t\ge2\) and
\(W=\{(1+a)^{2^{t-1}}-1:a\in R\}\). Suppose first that \(2W=0\). Then the
ideal \(J=\Z W+RW\) generated by \(W\) satisfies \(2J=0\), and the circle
group \(U/(1+J)\) of \(R/J\) has rank at most three and exponent dividing
\(2^{t-1}\). By induction \(\mathfrak n(R/J)\mid2^{t-1}\), and
Lemma~\ref{rr:nu}(ii) gives \(\mathfrak n(R)\mid2^t\). By
Lemma~\ref{rr:sqzero}, \(2W=0\) whenever \(t\ge3\) (as \(3\le2^{t-1}\)), and
whenever \(t=2\) and \(U\) has rank at most two.

It remains to treat \(t=2\), \(U\) of rank three, and an element
\(w=(1+a)^2-1\in W\) with \(2w\ne0\). Let \(I_1=2R+R^2\), of index \(2^d\)
in \(R\); then \(d\ge2\), as \(R/R^2\) is not cyclic, and
\(U/(1+I_1)\cong R/I_1\) by Lemma~\ref{tw:trunc-log}. Let \(R_0\) be the
subring of \(R^+\) generated by \(1\) and \(a\). By the proof of
Lemma~\ref{rr:sqzero} (with \(t=2\), \(\ell=2\)),
\(wR_0\cong\mathcal O_2/\varpi^k\mathcal O_2\) with \(k\ge3\), so
\(|wR_0|\ge8\), and \(S=1+wR_0\) is a subgroup of \(U\) mapping onto an
elementary abelian group of order \(8\). So \(S\) has rank three, like
\(U\), and the subgroup \(U[2]\) of elements of order at most two of \(U\)
has order \(8\) and lies in \(S\). As \(\exp U=4\), \((1+x)^2=1+w_x\) with
\(w_x=2x+x^2\) lies in \(U[2]\), so \(w_x\in wR_0\), for every \(x\in R\).
Since \(w^2=-2w\), we get \(w\,w_x=-2w_x\), hence
\(xw^2=-(2x)w=-(w_x-x^2)w=2w_x+wx^2\) and
\begin{equation}
 4x=2w_x-2x^2=xw^2-(w+2)x^2\qquad(x\in R).
 \label{rr:four}
\end{equation}
So \(\mathfrak q(x)=(w+2)x^2\) is additive in \(x\), and
\(\mathfrak b(x,y)=(w+2)xy\) is a symmetric biadditive map with
\(2\mathfrak b=0\) and \(\mathfrak b(x,x)=\mathfrak q(x)\). Its values lie
in \(M=(w+2)I_1\), and \(|M|\le[I_1:wR_0]\) because \((w+2)w=0\) and
\(wR_0\subseteq I_1\) (as \(w=2a+a^2\in I_1\)). As \(\exp U=4\), squaring
maps \(U\) into \(U[2]\), and it induces an injective homomorphism
\(U/S\to U[2]/S^2\): if \(u^2\in S^2\), then \(u\in S\,U[2]=S\). Since
\(|S^2|=|S|/|U[2]|=|wR_0|/8\), this gives \([U:S]\le64/|wR_0|\le8\), hence
\([I_1:wR_0]=[U:S]/2^d\le2\) and \(|M|\le2\). If \(M=0\), \eqref{rr:four}
gives \(4x=xw^2\) for all \(x\). Otherwise \(M\cong\F_2\), \(2R\) lies in the
radical of \(\mathfrak b\), and \(\mathfrak b\) induces a nondegenerate
symmetric form on the \(\F_2\)-space \(R/\operatorname{rad}\mathfrak b\);
the additive map \(\mathfrak q\) vanishes on \(\operatorname{rad}\mathfrak
b\), so \(\mathfrak q=\mathfrak b(\cdot,y_0)\) for some \(y_0\in R\). Then
\(\varphi=w^2-(w+2)y_0\in R\) satisfies \(x\varphi=xw^2-\mathfrak q(x)=4x\)
for all \(x\in R\) by \eqref{rr:four}. In all cases \(\mathfrak n(R)\mid4\).
\end{proof}

\begin{proposition}
\label{tw3:X}
Let \(R\) be a radical ring of \(p\)-power order and \(P\le U(R)\) a subgroup
of rank at most three. Then \(\mathfrak n(R)\) divides \([U(R):P]\exp P\).
Equivalently, if an abelian \(p\)-group \(P\) of rank at most three acts on a
finite abelian \(p\)-group \(N\) and \(\lambda\in Z^1(P,N)\) is injective
with generating image, then the order of \([\lambda]\) in \(H^1(P,N)\)
divides \((|N|/|P|)\exp P\).
\end{proposition}

\begin{proof}
Suppose first that \(U(R)\) has rank at least four. Then \(\mathfrak n(R)\)
divides \(\exp(R,+)\) by Lemma~\ref{rr:nu}(i), which divides
\(p\exp U(R)\) by Lemma~\ref{tw3:exp}, which divides \([U(R):P]\exp P\) by
Lemma~\ref{tw3:index}. Otherwise \(\mathfrak n(R)\)
divides \(\exp U(R)\) (Theorem~\ref{rr:all}), which divides
\([U(R):P]\exp P\) (Lemma~\ref{tw3:index}). The second form follows by
Lemma~\ref{tw3:ring} and the paragraph after it, applied to \(R_\lambda\) and
its subgroup \(\lambda(P)\cong P\) of index \(|N|/|P|\). Conversely, the
second form implies the first: given \(P\le U(R)\), let \(S\) be the
additive span of \(\{x:1+x\in P\}\). Since \((1+x)(1+y)=1+x+y+xy\), \(S\) is
a subring of \(R\) and a \(P\)-submodule, and \(\lambda(1+x)=x\) is an
injective crossed homomorphism \(P\to S\) with generating image and
\(R_\lambda=S\). So \(\mathfrak n(S)\) divides \((|S|/|P|)\exp P\)
(Lemma~\ref{tw3:ring}(iii)), and Lemma~\ref{rr:nu}(iii), with
\(p^j=\exp(R/S)\), which divides \([R:S]\), gives
\(\mathfrak n(R)\mid[R:S]\,\mathfrak n(S)\), which divides
\([U(R):P]\exp P\).
\end{proof}

\begin{theorem}[Twisted row completions in rank three]
\label{tw3:main}
Let \(G\) be an abelian \(p\)-group of rank at most three, \(K\) a finite
abelian \(p\)-group with an action of \(G\), \(f\in Z^2(G,K)\) normalized,
\(\eta\) a map satisfying \eqref{ab:crossed}, and
\(\alpha=[\mathcal L_\eta]\). Let \(\lambda(g)=g\cdot\eta(g)\), and let
\(N_0\le\widehat K\) be the subgroup generated by \(\lambda(G)\). Then
\(\alpha\in\im c_H\) for a subgroup \(H\) of \(L=\{g\in G:\eta(g)=0\}\) with
\([G:H]\le|N_0|\). In particular \(\Kos(G,\alpha)\le|N_0|\le|K|\).
\end{theorem}

\begin{proof}
Since \(g\cdot\lambda(h)=\lambda(gh)-\lambda(g)\), \(N_0\) is a submodule
and \(\lambda\in Z^1(G,N_0)\); let \(R=R_\lambda\) be the radical ring on
\(N_0\) of Lemma~\ref{tw3:ring}. As \(\lambda(g)=0\) if and only if
\(\eta(g)=0\), the homomorphism \(\lambda:G\to U(R)\) has kernel \(L\) and
image \(P=\lambda(G)\cong G/L\); so \([G:L]=|P|\), \(e(L)=\exp P\), and \(P\)
has rank at most three. The cocycle \(\mathcal L_\eta(g,h,l)=\eta(g)(f(h,l))\)
vanishes for \(g\in L\), so \(\res_L\alpha=0\). By
Lemma~\ref{tw3:ring}(iii), \(\mathfrak n(R)[\lambda]=0\) in
\(H^1(G,N_0)\), hence in \(H^1(G,\widehat K)\), and by the paragraph after
Lemma~\ref{ab:twisted-row}, \(\mathfrak n(R)\alpha=0\). So \(o=o(\alpha)\)
divides \(\mathfrak n(R)\), and
Proposition~\ref{tw3:X} gives \(o\le[U(R):P]\,e(L)=(|N_0|/|P|)\,e(L)\). If
\(o\mid e(L)\), then \(\alpha\in\im c_L\) by
Corollary~\ref{gap:kos-formula}(b), and \([G:L]=|P|\le|N_0|\). Otherwise
\(G\) has rank three, and the proof of Corollary~\ref{gap:kos-formula}(c)
gives \(H\le L\) with \(\alpha\in\im c_H\) and
\([L:H]\le o/e(L)\le|N_0|/|P|\), so \([G:H]\le|N_0|\).
\end{proof}

\begin{corollary}
\label{tw3:cor}
Let \(G\) be an abelian \(p\)-group of rank at most three and
\(\alpha\in H^3(G,\T)\).
\begin{enumerate}[label=\textup{(\roman*)}]
\item \(\etw(G,\alpha)=\Kos(G,\alpha)\).
\item \(\efin(G,\alpha)\ge\min\{\Kos(G,\alpha),\,p^2\crk(G,\alpha)\}\);
 more precisely, either \(\efin(G,\alpha)=\eab(G,\alpha)=\Kos(G,\alpha)\)
 or \(\efin(G,\alpha)\ge p^2\crk(G,\alpha)\).
\item If \(\Kos(G,\alpha)\le p^2\crk(G,\alpha)\), for instance if
 \(\exp\Lambda^3G\le p^4\), then
 \(\efin(G,\alpha)=\eab(G,\alpha)=\ecent(G,\alpha)=\Kos(G,\alpha)\).
\item If a cover with kernel of order \(\crk(G,\alpha)\) kills \(\alpha\),
 then \(\Kos(G,\alpha)=\crk(G,\alpha)\).
\end{enumerate}
\end{corollary}

\begin{proof}
(i) Let a twisted row completion with kernel \(K\) and data \(f,\eta\) have
\([\mathcal L_\eta]=\alpha\). Write \(K=K_p\oplus K'\) with \(K'\) of order prime
to \(p\); both summands are \(G\)-stable, and \(f\), \(\eta\) split into
components \(f_p,f'\) and \(\eta_p,\eta'\) satisfying \eqref{ab:crossed}, with
\(\mathcal L_\eta=\mathcal L_{\eta_p}+\mathcal L_{\eta'}\). The class
\([\mathcal L_{\eta'}]\) is killed by \(\exp K'\)
(Lemma~\ref{ab:twisted-row}(iii)) and lies in the \(p\)-group
\(H^3(G,\T)\), so it is zero. Theorem~\ref{tw3:main} for \((K_p,f_p,\eta_p)\)
gives \(\Kos(G,\alpha)\le|K_p|\le|K|\). Hence \(\Kos\le\etw\), and
\(\etw\le\Kos\) by Lemma~\ref{ab:central-rows}(i). (ii) This is
Proposition~\ref{arb:abelian-reduction}(iv) with (i). (iii) If
\(\Kos\le p^2\crk\), the second alternative of (ii) gives
\(\efin\ge p^2\crk\ge\Kos\ge\efin\); and \(\ecent=\Kos\) by
Corollary~\ref{abc:ecent}. In rank three,
\(\Kos\le p^{\lfloor2k_1/3\rfloor}\crk\le p^2\crk\) when \(k_1\le4\)
(Corollary~\ref{gap:bound3}); in rank at most two
Theorem~\ref{ab:classification} applies. (iv) In that case
\(\efin(G,\alpha)\le\crk(G,\alpha)\), and \(\crk(G,\alpha)\le\efin(G,\alpha)\)
by Theorem~\ref{main:weighted-compression}; so
\(\efin(G,\alpha)=\crk(G,\alpha)<p^2\crk(G,\alpha)\), and (ii) gives
\(\Kos(G,\alpha)=\efin(G,\alpha)=\crk(G,\alpha)\).
\end{proof}

For example, every class of \(\Z/p^a\oplus\Z/p^b\oplus\Z/p^2\) with
\(a,b\ge2\) has \(\efin=\Kos\), and some of them have \(\efin>\crk\)
(Theorem~\ref{ab:classification}); and every class of \((\Z/p^k)^3\) with
\(k\le4\) has \(\efin=\Kos\), so by Theorem~\ref{gap:max} the largest value
of \(\efin/\crk\) there is \(p^{\lfloor(2k-1)/3\rfloor}\), or \(4\) for
\((p,k)=(2,3)\). Part (iv) is a rigidity statement: in rank at most three,
\(\efin=\crk\) holds only when \(\Kos=\crk\), for every prime and on groups
of every exponent.

Suppose that a cover with kernel \(K\) kills a class \(\alpha\) on an
abelian \(p\)-group \(G\) of rank at most three, with \(|K|<\Kos\). No completion \(\tau\) has \(\tau_K\) a coboundary, since
otherwise Corollary~\ref{arb:abelianization} and part (i) would give
\(\Kos\le|K^{\mathrm{ab}}|\le|K|\); so its twisted kernel algebra has no
block of degree one, as a one-dimensional module would exhibit \(\tau_K\) as a
coboundary (the remark after Corollary~\ref{arb:abelianization}). If \(K\)
is a \(p\)-group, every block degree is then a power of \(p\) greater than
one (Lemma~\ref{block:degrees}), and
Theorem~\ref{main:weighted-compression} gives \(|K|\ge p^2\crk\); for any
\(K\), \(|K|\ge\efin\ge p^2\crk\) follows from part (ii), as
\(\efin\le|K|<\Kos\). By part (ii) and Corollary~\ref{unb:exact}(a) the
class has \(\Kos>\max(p^p,p^2\crk)\), so \(\exp\Lambda^3G\ge p^5\)
(Corollary~\ref{gap:bound3}).

Corollary~\ref{tw3:cor} thus settles every cover whose kernel has order
less than \(p^2\crk\), by part (ii), and every cover, of any kernel order,
with a completion \(\tau\) such that \(\tau_K\) is a coboundary, by
Corollary~\ref{arb:abelianization} and part (i): all of these have
\(|K|\ge\Kos\). For the remaining covers by \(p\)-groups,
\(|K|\ge p^2\crk\) and \(\tau_K\) represents a nonzero class of the Schur
multiplier \(H^2(K,\T)\) for every completion \(\tau\); such a cover can have
kernel order below \(\Kos\) only for a class with \(\Kos>\max(p^p,p^2\crk)\), hence only
when \(\exp\Lambda^3G\ge p^5\). We call this range of classes the
\emph{multiplier regime}. Section~\ref{upm:section} strengthens these
necessary conditions, and Section~\ref{urb:section} shows that no such
cover exists (Theorem~\ref{urb:rank-three}).

\begin{corollary}[The ratio \(p^2\) for every prime]
\label{unb:step-one}
For every prime \(p\) there is a class \(\alpha\) on an abelian \(p\)-group
of rank three with
\(\efin(\alpha)=\eab(\alpha)=\ecent(\alpha)=\Kos(\alpha)=p^2\crk(\alpha)\).
\end{corollary}

\begin{proof}
For \(p=2\) take the classes of Theorem~\ref{zc:main}. For odd \(p\) take
\(\alpha_1\) of Theorem~\ref{gap:envelope-family} with \(k=3\), \(b=1\), on
\(\Z/p^4\oplus(\Z/p^3)^2\), where \(\crk=p^3\) and \(\Kos=p^5\); since
\(\exp\Lambda^3G=p^3\), Corollary~\ref{tw3:cor}(iii) applies. (For
\(p\ge5\) also Corollary~\ref{unb:exact}(a) applies, as
\(\Kos=p^5\le p^p\).)
\end{proof}

\begin{remark}
\label{rr:remark}
(a) The rank hypothesis of Theorem~\ref{rr:all} cannot be dropped: on
\(R=\Z/4\,u\oplus\Z/4\,v\) with \(u^2=2u\), \(v^2=2v\), \(uv=2u+2v\) (so
\(R^3=0\)), every \(x=au+bv\) has \(2x+x^2=2(a+a^2)u+2(b+b^2)v=0\), so
\(U(R)\cong(\Z/2)^4\), while \(2x=x\varphi\) for \(x\in\{u,v\}\) has no
solution \(\varphi\in R\), so \(\mathfrak n(R)=4\). By Lemma~\ref{tw3:exp} such a
failure is at most a factor \(p\), and Proposition~\ref{tw3:X} does not need
the rank-three statement in rank four.
(b) Lemma~\ref{rr:sqzero} is sharp: for \(t=2\) and \(a=\varpi\) it fails on
\(R=\varpi\mathcal O_2/8\varpi\mathcal O_2\), whose circle group is
\((\Z/4)^3\), as \(w=(1+\varpi)^2-1=-2\) has \(2w\ne0\). This is why the
case \(\exp U=4\) of Theorem~\ref{rr:all} needs a separate argument.
\end{remark}
\section{Twist classes and the rank-three ring problem}
\label{upm:section}

In this section \(G\) is an abelian \(p\)-group of rank at most three,
\(\alpha=[\omega]\in H^3(G,\T)\), and
\(o=o(\alpha)=\ord(\alt\alpha)\). A cover
\(\rho:E\twoheadrightarrow G\) is by a \(p\)-group, has kernel \(K\),
and kills \(\alpha\). We use the completion \(\tau\), the twisted kernel
algebra \(\mathcal B_\gamma\), and the block action from
Subsection~\ref{unb:det-sub}. By Lemma~\ref{ab:primary}, restricting to
covers by \(p\)-groups does not change the minimum.

\subsection{Twisting a simple block by a character}
\label{upm:twist-subsection}

Put \(X=\Hom(K,\T)=\widehat{K^{\mathrm{ab}}}\), with the action
\((x\cdot\chi)(k)=\chi(x^{-1}kx)\) for \(x\in E\). Since \(K\) acts
trivially on \(X\), this is a \(G\)-action. If \(V\) is a simple
\(\mathcal B_\gamma\)-module, with \(U_k\) acting by \(\pi(k)\), write
\(V\otimes\chi\) for the simple module on which \(U_k\) acts by
\(\ee(\chi(k))\pi(k)\). Its \emph{twist class} is
\(X\cdot V=\{V\otimes\chi:\chi\in X\}\), with modules identified up
to isomorphism. Define
\[
 \begin{aligned}
 S_V&=\{\chi\in X:V\otimes\chi\cong V\},\\
 G_1(V)&=\{g\in G:s(g)\cdot V\cong V\otimes\chi
                   \text{ for some }\chi\in X\}.
 \end{aligned}
\]
Thus \(G_1(V)\) is the stabilizer of the twist class, whereas \(L_V\)
is the stabilizer of the individual block.

\begin{lemma}[Twist classes and determinants]
\label{upm:twist-lemma}
Let \(d=\dim V\) and \(L=L_V\).
\begin{enumerate}[label=\textup{(\roman*)}]
\item For \(x\in E\),
 \(x\cdot(V\otimes\chi)\cong(x\cdot V)\otimes(x\cdot\chi)\).
 Also \(dS_V=0\) and \(|S_V|\le d^2\).
\item \(G_1=G_1(V)\) is a subgroup containing \(L\), and \(S_V\) is
 \(G_1\)-stable. For choices
 \(s(g)\cdot V\cong V\otimes\chi_g\), the map
 \[
  c:G_1\longrightarrow X/S_V,\qquad c(g)=\chi_g+S_V
 \]
 is a crossed homomorphism. Its kernel is \(L\), and
 \(c(g)=c(h)\) if and only if \(g-h\in L\).
\item The block dimensions give
 \[
  [G:G_1]\cdot |X/S_V|\cdot d^2\le |K|,
  \qquad [G:G_1]\cdot |X|\le |K|.
 \]
\item Let \(\eta\) be the determinant twist of
 Lemma~\ref{unb:det} and put \(\lambda(g)=s(g)\cdot\eta(g)\).
 For \(g\in G_1\) one has \(\lambda(g)=d\chi_g\). Consequently,
 if \(m[c]=0\) in \(H^1(G_1,X/S_V)\), then
 \(m[\lambda|_{G_1}]=0\) in \(H^1(G_1,X)\).
\end{enumerate}
\end{lemma}

\begin{proof}
From \eqref{unb:theta},
\(T_x^{-1}(U_k)=\ee(-\theta_x(x^{-1}kx))U_{x^{-1}kx}\).
On \(V\otimes\chi\) this acquires the additional factor
\(\ee(\chi(x^{-1}kx))\), proving the equivariance in (i).
Write \(\det\pi(k)=\ee(\delta(k))\). Twisting by \(\chi\) changes this
determinant by \(\ee(d\chi(k))\), so \(d\chi=0\) for \(\chi\in S_V\).
For each \(\chi\in S_V\), choose a nonzero intertwiner
\(A_\chi\) with
\(A_\chi\pi(k)A_\chi^{-1}=\ee(\chi(k))\pi(k)\).
These intertwiners are eigenvectors of the conjugation operators on
\(\operatorname{End}V\), with distinct systems of eigenvalues as
\(\chi\) varies. They are linearly independent: for any finite set of
distinct systems, a linear combination of the conjugation operators
separates them, after avoiding finitely many proper hyperplanes in its
coefficient space. Hence \(|S_V|\le\dim\operatorname{End}V=d^2\).

The block action factors through \(G\), and
\((xy)\cdot V\cong x\cdot(y\cdot V)\), since \(T_{xy}\) and
\(T_xT_y\) differ by an inner automorphism. Equivariance therefore gives
\[
 s(g+h)\cdot V\cong V\otimes(\chi_g+g\cdot\chi_h).
\]
It also gives \(S_{x\cdot V}=x\cdot S_V\), whereas
\(S_{V\otimes\chi}=S_V\). These identities prove that \(G_1\) is a
subgroup, that \(S_V\) is stable, and that \(c\) is well defined and
crossed. Moreover, \(c(g)=c(h)\) means
\(s(g)\cdot V\cong s(h)\cdot V\), equivalently \(g-h\in L\).

The \([G:G_1]\) translates of \(X\cdot V\) are pairwise disjoint
sets of simple modules. Each contains \(|X/S_V|\) modules of dimension
\(d\). Their contribution to
\(\dim\mathcal B_\gamma=|K|\) proves the first inequality in (iii);
the second follows from \(|S_V|\le d^2\).

For (iv), the construction in Lemma~\ref{unb:det} gives
\[
 \eta(g)(k)=-d\theta_{s(g)}(k)
             -\delta(s(g)ks(g)^{-1})+\delta(k).
\]
On the other hand, equality of the determinants on
\(s(g)\cdot V\) and \(V\otimes\chi_g\), followed by replacing \(k\)
with \(s(g)ks(g)^{-1}\), identifies the right side with
\(d\chi_g(s(g)ks(g)^{-1})\). Thus \(\lambda(g)=d\chi_g\).
If \(mc(g)=g\cdot\varphi-\varphi\) in \(X/S_V\), lift \(\varphi\)
to \(\tilde\varphi\in X\). Multiplication by \(d\) removes the
ambiguity from \(S_V\) and gives
\(m\lambda(g)=g\cdot(d\tilde\varphi)-d\tilde\varphi\).
\end{proof}

\begin{lemma}[Restriction of the alternating order]
\label{upm:alternating-restriction}
For \(H\le G\),
\[
 o(\res_H\alpha)\ge \frac{o(\alpha)}{[G:H]}.
\]
\end{lemma}

\begin{proof}
For rank at most two the numerator is one. In rank three write
\(G=\Z/n_1\oplus\Z/n_2\oplus\Z/n_3\), with \(n_1\mid n_2\mid n_3\).
Then \(\Lambda^3G\cong\Z/n_1\) and
\(\bar G=G/n_1G\cong(\Z/n_1)^3\). Put
\(\bar H=(H+n_1G)/n_1G\). In a basis of \(\bar G\), this subgroup
has generators \(p^{c_1}f_1,p^{c_2}f_2,p^{c_3}f_3\). If
\([\bar G:\bar H]<n_1\), their exterior product shows that the image
of \(\Lambda^3H\) in \(\Lambda^3G\) has index
\([\bar G:\bar H]\le[G:H]\). If \([\bar G:\bar H]\ge n_1\),
the index of that image is in any case at most \(n_1\le[G:H]\).
Restriction of a character of order \(o\) on a cyclic group to a
subgroup of index \(m\) has order \(o/\gcd(o,m)\ge o/m\).
Apply this to \(\alt\alpha\).
\end{proof}

\begin{theorem}[The twist bound]
\label{upm:twist}
For every completion and every simple \(\mathcal B_\gamma\)-module
\(V\) of dimension \(d\),
\[
 \Kos(G,\alpha)\le [G:G_1(V)]\frac{|K|}{d}.
\]
\end{theorem}

\begin{proof}
Put \(G_1=G_1(V)\), \(L=L_V\), \(e=\exp(G/L)\),
\(e_1=\exp(G_1/L)\), \(\alpha_1=\res_{G_1}\alpha\), and
\(o_1=o(\alpha_1)\). Let \(N\le X/S_V\) be the additive subgroup
generated by \(c(G_1)\). It is \(G_1\)-stable by the crossed identity,
and it has \(p\)-power order because \(K\) is a \(p\)-group.
Lemma~\ref{tw3:ring} makes it a radical ring \(R_c\), and the image
of \(c\) in its circle group is
\(P_1\cong G_1/L\), of rank at most three. In particular
\([U(R_c):P_1]=|N|/[G_1:L]\). Proposition~\ref{tw3:X} gives
\[
 \mathfrak n(R_c)\le \frac{|N|e_1}{[G_1:L]}.
\]
The order of \([c]\) with coefficients in \(N\) is
\(\mathfrak n(R_c)\); its order after passing to \(X/S_V\) divides
this number. Restricting \(d\omega=\mathcal L_\eta+D\tau_0\) of
Lemma~\ref{unb:det} to \(G_1\) shows that \(d\alpha_1\) is the class
\([\mathcal L_{\eta|G_1}]\) of the twisted row completion
\(\rho^{-1}(G_1)/[K,K]\to G_1\). Lemma~\ref{upm:twist-lemma}(iv),
together with the determinant twist, therefore implies
\[
 \ord(d\alpha_1)\le \mathfrak n(R_c).
\]
Here the last implication can also be read directly from
Lemma~\ref{ab:twisted-row}(iii): if \(m\lambda(g)=g\varphi-\varphi\),
then \(m\eta(g)=\varphi-g^{-1}\varphi\), so the corresponding twisted
row class is killed by \(m\).

Since \(o_1/d\le\ord(d\alpha_1)\),
Lemma~\ref{upm:twist-lemma}(iii) yields
\[
 \frac{o_1}{d}
 \le\frac{|X/S_V|e_1}{[G_1:L]}
 \le\frac{|K|e}{[G:G_1]d^2[G_1:L]}
 =\frac{|K|e}{d^2[G:L]}.
\]
By Lemma~\ref{upm:alternating-restriction},
\(o\le[G:G_1]o_1\). Since \(\res_L\alpha=0\),
Corollary~\ref{gap:kos-formula}(c) now gives
\[
 \Kos(G,\alpha)
 \le [G:L]\max(1,o/e)
 \le\max\left([G:L],[G:G_1]\frac{|K|}{d}\right).
\]
Finally \([G:L]d^2\le|K|\) by \eqref{unb:block}, so both terms in
the maximum are at most the asserted bound.
\end{proof}

\begin{corollary}[Abelian kernels in rank three]
\label{upm:abelian}
If \(K\) is abelian, then
\(\Kos(G,\alpha)\le |K|/d\) for every block degree \(d\) of every
completion. Consequently,
\[
 \eab(G,\alpha)=\Kos(G,\alpha)
\]
for every finite abelian group whose Sylow subgroups have rank at most
three. Thus a cover with kernel smaller than the Koszul index must
have nonabelian kernel.
\end{corollary}

\begin{proof}
Suppose first that \(G\) is a \(p\)-group and \(K\) is abelian. Let
\(D\) be the radical of the alternating bicharacter of \(\gamma\).
The elements \(U_r\), \(r\in D\), span the center of
\(\mathcal B_\gamma\). A simple module is determined by the scalars
by which these central elements act. The quotient of two such systems
of scalars is a character of \(D\). Every character of \(D\) extends
to \(K\), since \(\T\) is divisible. Hence twisting by \(X\) is
transitive on the simple modules, and \(G_1(V)=G\). Apply
Theorem~\ref{upm:twist}. This proves \(\eab\ge\Kos\); the reverse
inequality follows from \(\eab\le\ecent=\Kos\),
Corollary~\ref{abc:ecent}. The assertion for general finite abelian
\(G\) follows from Lemma~\ref{ab:primary} and
Corollary~\ref{gap:kos-formula}(a).
\end{proof}

\subsection{The ring carried by a counterexample block}
\label{upm:ring-subsection}

For an integer \(a\ge1\), let \(I_{p,a}\) be the augmentation ideal
of \(\Z_p[(\Z/p^a)^3]\), where \(\Z_p\) denotes the \(p\)-adic
integers. A finite quotient ring of \(I_{p,a}\) is a commutative
nilpotent ring without identity. For such a ring put
\[
 \mathfrak n(R)=\min\{n\ge1:\text{there is }\varphi\in R
             \text{ with }nx=x\varphi\text{ for every }x\in R\}.
\]
This agrees with Lemmas~\ref{rr:nu} and~\ref{tw3:ring}.
For \(t\ge0\), define
\begin{equation}
 s_{p,a}(t)=\min\{\log_p|R|:R\text{ a finite quotient of }I_{p,a},
                            \ \mathfrak n(R)\ge p^t\},
 \label{upm:s-definition}
\end{equation}
with value \(+\infty\) when the set is empty. The zero ring has order
one and \(\mathfrak n=1\).

\begin{proposition}[Necessary shape of a cover below the Koszul index]
\label{upm:shape}
Suppose \(|K|<\Kos(G,\alpha)\). For every completion and every simple
block \(V\), write
\[
 d=\dim V=p^\delta,\quad L=L_V,\quad
 e=\exp(G/L)=p^a,\quad o=p^j,\quad t=j-\delta.
\]
Then \(\delta\ge1\), \(a\ge2\), and
\begin{equation}
 a+1+2\delta\le j\le3a,\qquad t\ge a+2.
 \label{upm:shape-parameters}
\end{equation}
There is a finite quotient ring \(R_V\) of \(I_{p,a}\) such that
\begin{equation}
 \mathfrak n(R_V)\ge p^t,\qquad
 |R_V|\le\frac{|K|}{pd}\le p^{2a+t-2}.
 \label{upm:row}
\end{equation}
In particular, a counterexample requires
\(s_{p,a}(t)\le2a+t-2\) for some \(a\ge2\), \(t\ge a+2\).
No minimality assumption on the cover is required.
\end{proposition}

\begin{proof}
Block degrees are powers of \(p\), by Lemma~\ref{block:degrees}.
If \(d=1\), then \(V\) exhibits \(\gamma\) as a coboundary (the remark
after Corollary~\ref{arb:abelianization}), and
Corollary~\ref{arb:abelianization} gives a twisted row completion of
\(\alpha\) with kernel \(K^{\mathrm{ab}}\). Theorem~\ref{tw3:main}
would give \(\Kos\le|K^{\mathrm{ab}}|\le|K|\), a contradiction.
Thus \(\delta\ge1\). The twist bound implies
\([G:G_1(V)]>d\); since both are powers of \(p\),
\begin{equation}
 [G:G_1(V)]\ge pd.
 \label{upm:twist-index}
\end{equation}

Put \(P=G/L\). The block identities and the rank-three Koszul formula
give
\[
 |P|d^2\le|K|<\Kos(G,\alpha)
       \le |P|\max(1,o/e).
\]
Hence \(e<o\) and \(|P|d^2\le|K|<|P|o/e\).
Also \(o\le|P|\): for example restriction to \(L\) is zero, and
transfer shows that \(|P|\alpha=0\). As \(P\) has rank at most three
and exponent \(e\), \(|P|\le e^3\). Taking \(p\)-adic orders gives
\(a+1+2\delta\le j\le3a\). In particular \(a\ge2\), and
\(t=j-\delta\ge a+1+\delta\ge a+2\).

Let \(\eta\) be the determinant twist and
\(\lambda(g)=s(g)\cdot\eta(g)\in X\). In the left action on \(X\),
the crossed rule for \(\eta\) becomes
\(\lambda(gh)=\lambda(g)+g\cdot\lambda(h)\).
Let \(R_V\le X\) be the additive subgroup generated by \(\lambda(G)\).
The crossed rule makes it a \(G\)-submodule, and
Lemma~\ref{tw3:ring} supplies its nilpotent ring structure.
The map \(\lambda:G\to U(R_V)\) is a homomorphism with kernel
\(L_\eta=\{g:\eta(g)=0\}\), which contains \(L\).
Thus its image \(P_\eta\cong G/L_\eta\) has rank at most three and
exponent dividing \(p^a\). The ring homomorphism from the group ring
of \(P_\eta\) to the unitization of \(R_V\), sending
\(h\) to \(1+\lambda(h)\), maps its augmentation ideal onto \(R_V\):
its image additively contains every \(\lambda(g)\).
Lifting a generating set along
\((\Z/p^a)^3\twoheadrightarrow P_\eta\) proves that \(R_V\) is a
quotient of \(I_{p,a}\).

Since \(d^2<o/e\), the integer \(d\) divides \(o\), and
\(o(d\alpha)=o/d=p^t\). By Lemma~\ref{unb:det} and the paragraph after
Lemma~\ref{ab:twisted-row}, applied to \(K^{\mathrm{ab}}\), the order of
\(d\alpha\) divides the order of \([\lambda]\) with coefficients in
\(X\). That order divides its order with coefficients in \(R_V\),
which is \(\mathfrak n(R_V)\) by Lemma~\ref{tw3:ring}(iii).
Consequently \(p^t\mid\mathfrak n(R_V)\).

Finally, Lemma~\ref{upm:twist-lemma}(iii) and
\eqref{upm:twist-index} give
\( |R_V|\le|X|\le|K|/(pd)\).
Write \(|P|=p^\pi\), \(|K|=p^\kappa\). From
\(|K|<|P|o/e\) we get
\(\kappa\le\pi+j-a-1\), whereas \(\pi\le3a\). Therefore
\[
 \log_p|R_V|\le\kappa-1-\delta
 \le\pi+j-a-2-\delta\le2a+t-2,
\]
as required.
\end{proof}

Thus the equality \(\efin=\Kos\) in rank at most three follows once
\(s_{p,a}(t)>2a+t-2\) is known for all \(a\ge2\) and \(t\ge a+2\).
Section~\ref{urb:section} proves \(s_{p,a}(t)\ge3t-5\) in this range, for
every prime. Such a bound is only a sufficient condition: a small quotient
of an augmentation ideal does not by itself give a killing cover.
\section{The ring bound and the rank-three equality}
\label{urb:section}

This section proves a lower bound for the orders of the rings in
Proposition~\ref{upm:shape}, for every prime and every exponent. The bound
contradicts the necessary condition \eqref{upm:row}, and so gives
\(\efin=\Kos\) for every class on every abelian \(p\)-group of rank at most
three. The ring bound holds for groups \(P\) of any rank; the rank-three
hypothesis enters only through Section~\ref{upm:section} and the results
cited there.

Throughout this section \(p\) is a prime, \(a\ge1\), and \(\Z_p\) denotes the
ring of \(p\)-adic integers. Let \(P\) be a finite abelian \(p\)-group of
exponent dividing \(p^a\), let \(I_P\) be the augmentation ideal of
\(\Z_p[P]\), and let \(R\) be a finite quotient ring of \(I_P\). Then
\(R\) is commutative and nilpotent, since the augmentation ideal of
\(\F_p[P]\) is nilpotent and some power of \(p\) annihilates \(R\).
As in Section~\ref{upm:section}, we use the invariant
\[
 \mathfrak n(R)=\min\{n\ge1:\ nx=x\varphi
       \text{ for some }\varphi\in R\text{ and every }x\in R\}.
\]
Here a single \(\varphi\) serves for all \(x\), and \(\mathfrak n(0)=1\) for
the zero ring.

\begin{theorem}[The ring bound]
\label{urb:ring-bound}
Let \(P\) be a finite abelian \(p\)-group of exponent dividing \(p^a\), and
let \(R\) be a finite quotient ring of \(I_P\). If
\(\mathfrak n(R)=p^n\) with \(n\ge a+2\), then
\[
 |R^2|\ge p^{2n-5}\qquad\text{and}\qquad |R|\ge p^{3n-5}.
\]
In particular, the function \(s_{p,a}\) of \eqref{upm:s-definition}
satisfies
\begin{equation}
\label{urb:claim}
 s_{p,a}(t)\ge3t-5\ge2a+t-1\qquad(t\ge a+2).
\end{equation}
\end{theorem}

The proof occupies the next three subsections. It uses an ideal bound for
\(\mathfrak n\), a count in cyclic modules annihilated by a norm polynomial,
and descent along one cyclic ideal.

\subsection{An ideal bound}

\begin{lemma}
\label{urb:fitting}
For every ideal \(M\) of \(R\),
\begin{equation}
\label{urb:fitting-equation}
 \mathfrak n(R)\mid\mathfrak n(R/M)\,|M/RM|.
\end{equation}
In addition,
\begin{equation}
\label{urb:elementary-nu}
 \mathfrak n(R)\mid\exp(R,+),\qquad
 \exp(R/R^2,+)\mid\mathfrak n(R)\mid|R/R^2|.
\end{equation}
The exponent of \((R,+)\) is the largest order of an image of an element
\(h-1\), \(h\in P\).
\end{lemma}

\begin{proof}
The integers \(n\) such that \(nx=x\varphi\) for all \(x\), for some
\(\varphi\), form an ideal of \(\Z\).  This ideal contains
\(\exp(R,+)\), by taking \(\varphi=0\), and its positive generator is
\(\mathfrak n(R)\).  This proves the first divisibility in
\eqref{urb:elementary-nu}.  Reducing \(nx=x\varphi\) modulo \(R^2\)
also shows that \(\exp(R/R^2,+)\) divides every such \(n\).

Put \(\Lambda=\Z_p[P]\), with augmentation \(\varepsilon\), and regard
\(M\) as a finite \(\Lambda\)-module through the unitization
\(\Z_p\oplus R\); \(I_P\) acts through \(R\).  There
is an element \(\theta\in\Ann_\Lambda(M)\) such that
\(\varepsilon(\theta)=|M/RM|\).  Here is a direct construction.  Choose
a finite presentation of \(M\) over the noetherian ring \(\Lambda\).
The maximal minors of its relation matrix generate its zeroth Fitting
ideal and annihilate \(M\), by the adjugate identity.  After augmentation
the same matrix presents \(M/I_PM=M/RM\) over \(\Z_p\).  Its maximal
minors generate \(|M/RM|\Z_p\), by Smith normal form.  A linear
combination of the original minors, with coefficients in \(\Z_p\),
therefore has augmentation exactly \(|M/RM|\), as required.

Write \(m_0=|M/RM|\) and \(\theta=m_0+\theta'\), with
\(\theta'\in I_P\).  If \(s\in R\) is the negative of the image of
\(\theta'\), then \(m_0z=zs\) for every \(z\in M\).  Put
\(n=\mathfrak n(R/M)\), and choose \(r\in R\) with
\(nx-xr\in M\) for all \(x\in R\).  Applying the preceding identity to
\(nx-xr\) yields
\[
 m_0nx=x(m_0r+ns-rs)\qquad(x\in R).
\]
Thus \(\mathfrak n(R)\mid m_0n\), proving
\eqref{urb:fitting-equation}.  Taking \(M=R\), and using
\(\mathfrak n(0)=1\), proves the second divisibility in
\eqref{urb:elementary-nu}.  Finally the elements \(h-1\) span \(I_P\)
over \(\Z_p\), so their images span \(R\).  The exponent of a finite
abelian \(p\)-group generated by a set is the largest order among that
set's elements.
\end{proof}

In particular \(\mathfrak n(R)\) is a power of \(p\), and a quotient of
\(R\) by an ideal is again a finite quotient ring of \(I_P\).

\subsection{Cyclic modules annihilated by a norm polynomial}

Put
\[
 N_a(y)=\frac{(1+y)^{p^a}-1}{y}
       =\sum_{j=1}^{p^a}\binom{p^a}{j}y^{j-1}.
\]
For \(1\le j\le p^a\),
\begin{equation}
\label{urb:binomial}
 v_p\binom{p^a}{j}=a-v_p(j).
\end{equation}
To see this, use
\(\binom{p^a}{j}=(p^a/j)\binom{p^a-1}{j-1}\).  The second factor is a
\(p\)-adic unit: in \(\F_p[X]\), the coefficients of
\((1+X)^{p^a-1}=(1+X^{p^a})/(1+X)\) are alternately \(1\) and \(-1\).

\begin{lemma}[Two filtrations]
\label{urb:filtrations}
Let \(M\) be a finite \(\Z_p[y]\)-module on which \(y\) acts nilpotently.
\begin{enumerate}[label=\textup{(\roman*)}]
\item If \(\xi\in M\) and \(y^i\xi\ne0\), then
 \(|\Z_p[y]\xi|\ge p^{i+1}\).
\item Put \(\rho_i=\log_p|p^iM/p^{i+1}M|\) for \(i\ge0\). Then
 \(\rho_0\ge\rho_1\ge\cdots\), and
 \(\log_p|p^iM|=\sum_{l\ge i}\rho_l\).
\end{enumerate}
\end{lemma}

\begin{proof}
(i) Put \(X=\Z_p[y]\xi\). If \(y^lX=y^{l+1}X\) for some \(l\le i\), then
\(y^lX=y^NX=0\) for large \(N\), contrary to \(y^i\xi\ne0\). Thus the
\(i+1\) inclusions \(X\supset yX\supset\cdots\supset y^{i+1}X\) are
strict, and each quotient has order at least \(p\).
(ii) Multiplication by \(p\) maps \(p^iM/p^{i+1}M\) onto
\(p^{i+1}M/p^{i+2}M\).
\end{proof}

\begin{proposition}[The order of \(yv\)]
\label{urb:order}
Let \(A=\Z_p[y]v\) be a finite cyclic module with \(N_a(y)v=0\), and let
\(\ord(v)=p^c\) with \(c\ge a+1\). Then \(y\) acts nilpotently on \(A\).
If \(\ord(yv)\le p^{c-2}\), then
\[
 |yA|\ge p^{2c-3}.
\]
\end{proposition}

\begin{proof}
Since \(yN_a(y)=(1+y)^{p^a}-1\) annihilates \(v\), it annihilates \(A\).
As \((1+y)^{p^a}\equiv1+y^{p^a}\pmod p\), we get
\(y^{p^a}A\subseteq pA\), and \(y\) is nilpotent on \(A\).

Put \(\beta=yv\) and \(M=yA=\Z_p[y]\beta\). Let \(\ord(\beta)=p^w\),
where \(w\le c-2\), and put \(d=c-1-w\ge1\); then \(p^wM=0\). The
relation \(N_a(y)v=0\) reads
\(p^av=-\sum_{j=2}^{p^a}\binom{p^a}{j}y^{j-2}\beta\). Multiplying by
\(p^{c-1-a}\) gives
\begin{equation}
\label{urb:relation}
 p^{c-1}v=-\sum_{j=2}^{p^a}p^{c-1-a}\binom{p^a}{j}\,y^{j-2}\beta ,
\end{equation}
and the left side is nonzero. By \eqref{urb:binomial}, the coefficient
of \(y^{j-2}\beta\) has \(p\)-adic valuation
\(c-1-v_p(j)=w+d-v_p(j)\). The terms with \(v_p(j)\le d\) therefore
vanish. Hence there is an index \(j\) with \(v_p(j)=d+k\), \(k\ge1\),
such that
\[
 p^{w-k}y^{j-2}\beta\ne0 .
\]
Here \(w-k=c-1-v_p(j)\ge c-1-a\ge0\), and \(j\ge p^{d+k}\).

The submodule \(X=p^{w-k}M\) is generated by \(\xi=p^{w-k}\beta\), and
\(y^{j-2}\xi\ne0\). Lemma~\ref{urb:filtrations}(i) gives
\(\log_p|X|\ge j-1\ge p^{d+k}-1\). In the notation of
Lemma~\ref{urb:filtrations}(ii) for \(M\), we have \(\rho_i=0\) for
\(i\ge w\), so \(\log_p|X|=\rho_{w-k}+\cdots+\rho_{w-1}\) is a sum of
\(k\) terms, none larger than \(\rho_{w-k}\). Since
\(p^{d+k}-1\ge2^{k+1}-1>k\), this forces \(\rho_{w-k}\ge2\), and then
\(\rho_i\ge2\) for every \(i\le w-k\). Therefore
\begin{align*}
 \log_p|M|&=\sum_{i<w-k}\rho_i+\log_p|X|
 \ge2(w-k)+p^{d+k}-1\\
 &=2c-3+\bigl(p^{d+k}-2(d+k)\bigr)\ge2c-3,
\end{align*}
because \(p^N\ge2^N\ge2N\) for every integer \(N\ge1\).
\end{proof}

\begin{corollary}
\label{urb:orders}
Let \(A=\Z_p[y]v\) be as in Proposition~\ref{urb:order}.
\begin{enumerate}[label=\textup{(\roman*)}]
\item If \(|yA|<p^{2c-3}\), then \(\ord(yv)\ge p^{c-1}\).
\item If \(c\ge a+2\) and \(|yA|<p^{2c-5}\), then
 \(\ord(yv)=p^w\) with \(w\ge c-1\), and \(\ord(y^2v)\ge p^{w-1}\).
\end{enumerate}
\end{corollary}

\begin{proof}
Part (i) restates the proposition. For (ii), part (i) gives
\(w\ge c-1\ge a+1\). The module \(B=\Z_p[y]\beta\), \(\beta=yv\), is
cyclic, \(N_a(y)\beta=0\), and
\(|yB|\le|yA|<p^{2c-5}\le p^{2w-3}\). Part (i), applied to \(B\) and
\(\beta\), gives \(\ord(y\beta)\ge p^{w-1}\).
\end{proof}

\subsection{Proof of the ring bound}

For an image \(u=h-1\in R\), set
\[
 S_u=u\Z_p[u],\qquad
 A_u=\Z_p[y]/\{f(y):f(u)u=0\}.
\]
The map \(f(y)\mapsto f(u)u\) identifies \(A_u\) with \(S_u\) as a
\(\Z_p[y]\)-module.  Under this identification, \(1\) corresponds to
\(u\), and \(yA_u\) corresponds to \(uS_u=u^2\Z_p[u]\subseteq R^2\).
Since \(h^{p^a}=1\), we have \(uN_a(u)=0\); thus
\(N_a(y)\) annihilates \(A_u\), and the additive order of \(1\in A_u\) is
the additive order of \(u\).

\begin{proof}[Proof of Theorem~\ref{urb:ring-bound}]
By Lemma~\ref{urb:fitting}, \(|R/R^2|\ge p^n\). It therefore suffices to
prove \(r\ge2n-5\), where \(r=\log_p|R^2|\). Suppose instead that
\begin{equation}
\label{urb:thin}
 r\le2n-6 .
\end{equation}

\emph{Step 1: an element of large order in \(R^2\).}
By Lemma~\ref{urb:fitting} there is an image \(u=h-1\) of additive order
\(p^c\) with \(c\ge n\ge a+2\). For \(A=A_u\) we have
\(|yA|=|uS_u|\le|R^2|\le p^{2n-6}<p^{2c-5}\).
Corollary~\ref{urb:orders}(ii) gives
\begin{equation}
\label{urb:two-orders}
 \ord(u^2)=p^w\quad\text{with }w\ge c-1\ge n-1,
 \qquad \ord(u^3)\ge p^{w-1}.
\end{equation}

\emph{Step 2: a cyclic ideal.}
Write \((R^2,+)\cong\bigoplus_i\Z/p^{e_i}\) with
\(e_1\ge e_2\ge\cdots\). Then \(e_1\ge w\ge n-1\), and
\(\sum_ie_i=r\le2n-6\) forces \(n\ge5\) and \(e_i\le n-5\) for
\(i\ge2\). Put
\[
 C=p^{\,n-3}R^2 .
\]
This is an ideal of \(R\). It is a cyclic group of order
\(p^{e_1-n+3}\ge p^2\), and \(p^{n-3}\) annihilates \(R^2/C\).

\emph{Step 3: the action of \(u\) on \(C\).}
Each \(z\in R\) acts on the cyclic group \(C\) as multiplication by an
integer \(\kappa_z\). This integer is divisible by \(p\), because \(z\)
is nilpotent and \(C\ne0\). Hence \(RC\subseteq pC\). The element
\(\xi=p^{n-3}u^2\) lies in \(C\) and has order \(p^{w-n+3}\ge p^2\). By
\eqref{urb:two-orders}, \(\ord(u^3)\ge p^{w-1}\ge p^{n-2}\), so
\(u\xi=p^{n-3}u^3\) has order at least \(p^{w-n+2}=\ord(\xi)/p\). As
\(u\xi=\kappa_u\xi\), this is possible only if \(v_p(\kappa_u)=1\).
Consequently \(uC=pC\), and
\[
 RC=pC,\qquad |C/RC|=p .
\]

\emph{Step 4: descent.}
Lemma~\ref{urb:fitting}, applied to \(M=C\), gives
\(\mathfrak n(R/C)\ge p^{n-1}\ge p^{a+1}\). The ring \(R'=R/C\) is again
a finite quotient of \(I_P\). By Lemma~\ref{urb:fitting} it contains an
image \(x'=h'-1\) of additive order \(p^{c'}\) with
\(c'\ge n-1\ge a+1\). Since \(C\subseteq R^2\), we have
\(R'^2=R^2/C\), and
\[
 |yA_{x'}|=|x'S_{x'}|\le|R'^2|\le p^{2n-6}<p^{2c'-3}.
\]
Corollary~\ref{urb:orders}(i) gives
\(\ord(x'^2)\ge p^{c'-1}\ge p^{n-2}\). But \(x'^2\) lies in \(R^2/C\),
and this group is annihilated by \(p^{n-3}\). This contradiction proves
\(r\ge2n-5\), and then \(|R|=|R/R^2|\,|R^2|\ge p^{3n-5}\).

For \eqref{urb:claim}, let \(R\) be a finite quotient of \(I_{p,a}\)
(the case \(P=(\Z/p^a)^3\)) with \(\mathfrak n(R)\ge p^t\), where \(t\ge a+2\). Then
\(\mathfrak n(R)=p^n\) with \(n\ge t\), so \(\log_p|R|\ge3t-5\); and
\(3t-5-(2a+t-1)=2(t-a-2)\ge0\).
\end{proof}

\begin{remark}
\label{urb:sharp-hypothesis}
The hypothesis \(n\ge a+2\) is used in Step~1, where it gives
\(c\ge a+2\), and in Step~4, where it gives \(c'\ge a+1\). For \(p=2\) it
cannot be weakened to \(n\ge a+1\). For
\(a\ge2\), let \(R_a=\Z x\oplus\Z z\) modulo \(2^{a+2}z=0\) and
\(2^ax=2^{a+1}z\), with products \(z^2=2z\) and \(xz=x^2=0\). In the
unitization,
\((1+\lambda x+\mu z)^{2^a}
 =1+\bigl(2^{a+1}\lambda+((1+2\mu)^{2^a}-1)/2\bigr)z\), so
\(1+x+z\) and \(1+3z\) have order dividing \(2^a\); the elements
\(x+z\) and \(3z\) span \(R_a\), so \(R_a\) is a quotient of \(I_P\) for a
group \(P\) of exponent \(2^a\). Here \(|R_a|=2^{2a+2}\) and
\(\mathfrak n(R_a)=2^{a+1}\), with \(\varphi=2^az\). For \(a\ge5\) this
is smaller than \(2^{3(a+1)-5}\).
\end{remark}

\subsection{The rank-three equality}

\begin{theorem}[Rank three]
\label{urb:rank-three}
Let \(G\) be a finite abelian group whose Sylow subgroups have rank at
most three. Then, for every \(\alpha\in H^3(G,\T)\),
\begin{align*}
 \efin(G,\alpha)&=\eab(G,\alpha)=\ecent(G,\alpha)=\Kos(G,\alpha)\\
 &=\min\{[G:H]:\res_H\alpha=0,\ \exp(G/H)\,\alpha=0\}.
\end{align*}
\end{theorem}

\begin{proof}
Let first \(G\) be a \(p\)-group. If \(\efin(G,\alpha)<\Kos(G,\alpha)\),
then by Lemma~\ref{ab:primary}(iv) a cover by a \(p\)-group kills
\(\alpha\) with kernel order below \(\Kos(G,\alpha)\).
Proposition~\ref{upm:shape}, applied to a completion of this cover and a
simple block, would give integers \(a\ge2\) and \(t\ge a+2\) with
\(s_{p,a}(t)\le2a+t-2\), contrary to \eqref{urb:claim}. Hence \(\efin\ge\Kos\), and
\(\efin\le\eab\le\ecent=\Kos\) by Corollary~\ref{abc:ecent}. For general
\(G\), all four quantities are multiplicative over the primary
decomposition, by Lemma~\ref{ab:primary}(iv) and
Corollary~\ref{gap:kos-formula}(a). The last expression is
Corollary~\ref{gap:kos-formula}(a).
\end{proof}

\begin{corollary}
\label{urb:homogeneous}
Let \(p\) be a prime and \(k\ge1\).
\begin{enumerate}[label=\textup{(\roman*)}]
\item The largest value of \(\efin/\crk\) on \(H^3((\Z/p^k)^3,\T)\) is
 \(p^{\lfloor(2k-1)/3\rfloor}\), except for \((p,k)=(2,3)\), where it is
 \(4\).
\item If \(p\) is odd and \(\alpha=s[t_{123}]+S_q\) is a class on
 \((\Z/p^k)^3\) as in Theorem~\ref{gap:jordan}, with \(a_1\) and \(W(q)\)
 as there and \(o(\alpha)=p^\mu\), then
 \(\efin(\alpha)=p^{\,W(q)+\max(0,\ \mu-k+a_1)}\).
\item For the classes \(\alpha_b\) of Corollary~\ref{unb:unbounded},
 \(\efin(\alpha_b)/\crk(\alpha_b)=p^{2b-1}\).
\end{enumerate}
\end{corollary}

\begin{proof}
Combine Theorem~\ref{urb:rank-three} with Theorem~\ref{gap:max},
Theorem~\ref{gap:jordan} and Corollary~\ref{unb:unbounded}.
\end{proof}
\section{Further questions}
\label{ab:open}

(1) \emph{The cost and the Koszul index.} Does
\(\efin(G,\alpha)=\Kos(G,\alpha)\) hold for every class on every finite
abelian group? Theorem~\ref{urb:rank-three} settles the groups whose
Sylow subgroups have rank at most three, and
Theorem~\ref{ab:classification} settles the groups with squarefree
\(\exp\Lambda^3G\). Lemma~\ref{ab:primary} reduces the
general question to abelian \(p\)-groups and covers by \(p\)-groups.

(2) \emph{Rank four.} The ring bound of Theorem~\ref{urb:ring-bound}
holds in every rank, but the reduction of Section~\ref{upm:section} uses
rank three: in Lemma~\ref{upm:alternating-restriction}, in
Corollary~\ref{gap:kos-formula}(c), in Proposition~\ref{tw3:X}, and in
the bound \(|P|\le e^3\). In rank at least four the Koszul condition is
not an exponent condition (Remark~\ref{gap:rank-four}), and
Remark~\ref{unb:any-rank} gives a polylogarithmic bound with
\(\Kos'\le\Kos\) in place of \(\Kos\). How do these two indices compare
with the cost?

(3) \emph{The ring bound.} Is the exponent \(3n-5\) in
Theorem~\ref{urb:ring-bound} best possible?
Remark~\ref{urb:sharp-hypothesis} shows only that, for \(p=2\), the
hypothesis \(n\ge a+2\) cannot be weakened to \(n\ge a+1\).

(4) \emph{Closed forms at two.} The Jordan formula
(Theorem~\ref{gap:jordan}) determines \(\crk\) and \(\Kos\) on
\((\Z/p^k)^3\) for odd \(p\). For \(p=2\), the conjecture
\(\crk((\Z/2^k)^3,S_q)=2^{W(q)}\) of
Remark~\ref{gap:conj-max} would give a closed form for the symmetric
part. A formula for an odd coefficient of \([t_{123}]\) must also
retain the cubic correction of Lemma~\ref{gap:adapted}, which gives
the exceptional ratio \(4\) on \((\Z/8)^3\). The inhomogeneous
rank-three maximum in Remark~\ref{gap:conj-max} remains a question.

(5) \emph{Nonabelian groups and tensor categories.} The lower bound
\(\crk\le\efin\), its equality rigidity, and the determinant twist hold
for every finite group. What are the exact costs on the nonabelian
groups of order \(p^3\)? In the language of
Remark~\ref{block:categorical}, can one prove
Theorem~\ref{ab:classification} intrinsically in the tensor category,
or explain why \(\efin\) can exceed the least rank of a module category by
an arbitrarily large factor?


\begin{thebibliography}{99}
\raggedright

\bibitem{AngionoGalindo}
I. Angiono and C. Galindo,
Pointed finite tensor categories over abelian groups,
\emph{Internat. J. Math.} \textbf{28} (2017), no.~11, 1750087.
DOI: \href{https://doi.org/10.1142/S0129167X17500872}{10.1142/S0129167X17500872}.
arXiv version: \url{https://arxiv.org/abs/1707.05230v1}; Theorem~3.2
refers to this version.

\bibitem{Bachiller}
D. Bachiller,
Counterexample to a conjecture about braces,
\emph{J. Algebra} \textbf{453} (2016), 160--176.
DOI: \href{https://doi.org/10.1016/j.jalgebra.2016.01.011}
{10.1016/j.jalgebra.2016.01.011}.
arXiv version: \url{https://arxiv.org/abs/1507.02137v2}; Proposition~2.3 and
Theorem~2.5 refer to this version.

\bibitem{BalanCrossed}
A. Balan,
Crossed products and cleft extensions for coquasi-Hopf algebras,
\emph{Arab. J. Sci. Eng. Sect. C Theme Issues} \textbf{33} (2008), no.~2,
53--83.
arXiv version: \url{https://arxiv.org/abs/0805.4204v3}; Theorem~9 refers to
this version.

\bibitem{BenDavidGinosar}
N. Ben David and Y. Ginosar,
On groups of central type, non-degenerate and bijective cohomology classes,
\emph{Israel J. Math.} \textbf{172} (2009), no.~1, 317--335.
DOI: \href{https://doi.org/10.1007/s11856-009-0075-0}{10.1007/s11856-009-0075-0}.
arXiv version: \url{https://arxiv.org/abs/0704.2516v1}; display~(2.4) and
Theorem~A refer to this version.

\bibitem{BreenFunctorial}
L. Breen,
On the functorial homology of abelian groups,
\emph{J. Pure Appl. Algebra} \textbf{142} (1999), no.~3, 199--237.
DOI: \href{https://doi.org/10.1016/S0022-4049(98)00140-6}
{10.1016/S0022-4049(98)00140-6}.

\bibitem{Brown}
K.~S. Brown,
\emph{Cohomology of Groups},
Graduate Texts in Mathematics, vol.~87, Springer-Verlag, New York, 1982.

\bibitem{BrownWensley}
R. Brown and C.~D. Wensley,
On finite induced crossed modules, and the homotopy \(2\)-type of mapping
cones,
\emph{Theory Appl. Categ.} \textbf{1} (1995), no.~3, 54--71.
arXiv version: \url{https://arxiv.org/abs/math/9503202v1}; Theorem~5.4 and
Example~5.6 have the same numbers in the journal version (pp.~68--69),
to which the citations refer.

\bibitem{CDVS}
A. Caranti, F. Dalla Volta, and M. Sala,
Abelian regular subgroups of the affine group and radical rings,
\emph{Publ. Math. Debrecen} \textbf{69} (2006), no.~3, 297--308.
DOI: \href{https://doi.org/10.5486/PMD.2006.3594}{10.5486/PMD.2006.3594}.

\bibitem{CDC}
A. Caranti and I. Del Corso,
On the ranks of the additive and the multiplicative groups of a brace,
\emph{Riv. Mat. Univ. Parma} \textbf{13} (2022), no.~1, 31--46.
arXiv version: \url{https://arxiv.org/abs/2104.03211v1}; Definition~2.1,
Theorem~2.2, Fact~5.1, Proposition~2.10 and Section~5 refer to this
version. In the published version the main theorem (Theorem~2.2 here) is
Theorem~2.3.

\bibitem{CJO}
F. Ced\'o, E. Jespers, and J. Okni\'nski,
Braces and the Yang--Baxter equation,
\emph{Comm. Math. Phys.} \textbf{327} (2014), no.~1, 101--116.
DOI: \href{https://doi.org/10.1007/s00220-014-1935-y}
{10.1007/s00220-014-1935-y}.
arXiv version: \url{https://arxiv.org/abs/1205.3587v1}; Proposition~2.6 and
Section~5 refer to this version.

\bibitem{DavydovSimmons}
A. Davydov and D. Simmons,
Third cohomology and fusion categories,
\emph{Homology Homotopy Appl.} \textbf{20} (2018), no.~1, 275--302.
DOI: \href{https://doi.org/10.4310/HHA.2018.v20.n1.a17}
{10.4310/HHA.2018.v20.n1.a17}.
arXiv version: \url{https://arxiv.org/abs/1704.02401v2}; Lemma~2.2.4 and
Theorem~2.2.5 refer to this version.

\bibitem{DebrayYeYuBuild}
A. Debray, W. Ye, and M. Yu,
How to build anomalous \((3+1)\)d topological quantum field theories,
preprint, arXiv:2510.24834v2 (2026).
DOI: \href{https://doi.org/10.48550/arXiv.2510.24834}{10.48550/arXiv.2510.24834}.
\url{https://arxiv.org/abs/2510.24834v2}; Disclaimer~1.7, Remark~3.4 and
Appendix~F refer to this version.

\bibitem{DebrayYuYeGapped}
A. Debray, M. Yu, and W. Ye,
Symmetric gapped states and symmetry-enforced gaplessness in
\(3\)-dimensions,
preprint, arXiv:2602.12335v2 (2026).
DOI: \href{https://doi.org/10.48550/arXiv.2602.12335}{10.48550/arXiv.2602.12335}.
\url{https://arxiv.org/abs/2602.12335v2}; \S3.3 and Table~2 refer to this
version.

\bibitem{Decoppet}
T.~D. D\'ecoppet,
Drinfeld centers and Morita equivalence classes of fusion 2-categories,
\emph{Compos. Math.} \textbf{161} (2025), no.~2, 305--340.
DOI: \href{https://doi.org/10.1112/S0010437X24007553}{10.1112/S0010437X24007553}.
arXiv version: \url{https://arxiv.org/abs/2211.04917v4}; Lemma~4.2.3 refers
to this version.

\bibitem{DHWSevenTerm}
K. Dekimpe, M. Hartl, and S. Wauters,
A seven-term exact sequence for the cohomology of a group extension,
\emph{J. Algebra} \textbf{369} (2012), 70--95.
DOI: \href{https://doi.org/10.1016/j.jalgebra.2012.07.009}
{10.1016/j.jalgebra.2012.07.009}.
arXiv version: \url{https://arxiv.org/abs/1103.4052v2};
the section locators refer to this version.

\bibitem{DeLazzerMeunier}
A. DeLazzer Meunier,
Arbitrary classes in \(>2\)-degree cohomology of a finite group with
arbitrary coefficients may be trivialized in a finite extension,
preprint, arXiv:2601.04374v1 (2026).
DOI: \href{https://doi.org/10.48550/arXiv.2601.04374}{10.48550/arXiv.2601.04374}.
\url{https://arxiv.org/abs/2601.04374v1}.

\bibitem{deWildPropitius}
M. de Wild Propitius,
\emph{Topological interactions in broken gauge theories},
Ph.D. thesis, University of Amsterdam, 1995.
\url{https://arxiv.org/abs/hep-th/9511195}.

\bibitem{EilenbergMacLaneII}
S. Eilenberg and S. Mac Lane,
On the groups \(H(\Pi,n)\).~II. Methods of computation,
\emph{Ann. of Math. (2)} \textbf{60} (1954), 49--139.
DOI: \href{https://doi.org/10.2307/1969702}{10.2307/1969702}.

\bibitem{EllisLe}
G. Ellis and L.~V. Le,
Homotopy \(2\)-types of low order,
\emph{Experiment. Math.} \textbf{23} (2014), no.~4, 383--389.
DOI: \href{https://doi.org/10.1080/10586458.2014.912059}
{10.1080/10586458.2014.912059}.

\bibitem{EvansGannonReconstruction}
D.~E. Evans and T. Gannon,
Reconstruction and local extensions for twisted group doubles, and
permutation orbifolds,
\emph{Trans. Amer. Math. Soc.} \textbf{375} (2022), no.~4, 2789--2826.
DOI: \href{https://doi.org/10.1090/tran/8575}{10.1090/tran/8575}.
arXiv version: \url{https://arxiv.org/abs/1804.11145v1};
Proposition~3 is on p.~36 of this version.

\bibitem{FCC}
S.~C. Featherstonhaugh, A. Caranti, and L.~N. Childs,
Abelian Hopf Galois structures on prime-power Galois field extensions,
\emph{Trans. Amer. Math. Soc.} \textbf{364} (2012), no.~7, 3675--3684.
DOI: \href{https://doi.org/10.1090/S0002-9947-2012-05503-6}
{10.1090/S0002-9947-2012-05503-6}.

\bibitem{GV}
L. Guarnieri and L. Vendramin,
Skew braces and the Yang--Baxter equation,
\emph{Math. Comp.} \textbf{86} (2017), no.~307, 2519--2534.
DOI: \href{https://doi.org/10.1090/mcom/3161}{10.1090/mcom/3161}.
arXiv version: \url{https://arxiv.org/abs/1511.03171v3}; Theorem~4.2 and
Proposition~4.3 refer to this version.

\bibitem{HochschildSerreOriginal}
G. Hochschild and J.-P. Serre,
Cohomology of group extensions,
\emph{Trans. Amer. Math. Soc.} \textbf{74} (1953), no.~1, 110--134.
DOI: \href{https://doi.org/10.1090/S0002-9947-1953-0052438-8}
{10.1090/S0002-9947-1953-0052438-8}.

\bibitem{HLYYCrelle}
H.-L. Huang, G. Liu, Y. Yang, and Y. Ye,
Finite quasi-quantum groups of diagonal type,
\emph{J. Reine Angew. Math.} \textbf{759} (2020), 201--243.
DOI: \href{https://doi.org/10.1515/crelle-2017-0058}{10.1515/crelle-2017-0058}.
arXiv version: \url{https://arxiv.org/abs/1611.04096v2};
the proposition locators refer to this version.

\bibitem{HuebschmannCrossedPairs}
J. Huebschmann,
Group extensions, crossed pairs and an eight term exact sequence,
\emph{J. Reine Angew. Math.} \textbf{321} (1981), 150--172.
DOI: \href{https://doi.org/10.1515/crll.1981.321.150}
{10.1515/crll.1981.321.150}.

\bibitem{HuebschmannExact}
J. Huebschmann,
Exact sequences in the cohomology of a group extension,
\emph{J. Algebra} \textbf{444} (2015), 297--312.
DOI: \href{https://doi.org/10.1016/j.jalgebra.2015.08.007}
{10.1016/j.jalgebra.2015.08.007}.
arXiv version: \url{https://arxiv.org/abs/1303.3174v2}; display~(1.9) and
\S3.2 refer to this version.

\bibitem{Isaacs}
I.~M. Isaacs,
\emph{Character Theory of Finite Groups},
Pure and Applied Mathematics, vol.~69, Academic Press, New York, 1976.

\bibitem{JonesMemoir}
V.~F.~R. Jones,
Actions of finite groups on the hyperfinite type \(\mathrm{II}_1\) factor,
\emph{Mem. Amer. Math. Soc.} \textbf{28} (1980), no.~237.
DOI: \href{https://doi.org/10.1090/memo/0237}{10.1090/memo/0237}.

\bibitem{Naidu}
D. Naidu,
Categorical Morita equivalence for group-theoretical categories,
\emph{Comm. Algebra} \textbf{35} (2007), no.~11, 3544--3565.
DOI: \href{https://doi.org/10.1080/00927870701511996}{10.1080/00927870701511996}.
arXiv version: \url{https://arxiv.org/abs/math/0605530v2}; Example~2.8 refers
to this version.

\bibitem{OpolkaExtensions1993}
H. Opolka,
Group extensions and cohomology groups,
\emph{J. Algebra} \textbf{156} (1993), 178--182.
DOI: \href{https://doi.org/10.1006/jabr.1993.1068}{10.1006/jabr.1993.1068}.

\bibitem{OpolkaExtensionsII1994}
H. Opolka,
Group extensions and cohomology groups.~II,
\emph{J. Algebra} \textbf{169} (1994), 328--331.
DOI: \href{https://doi.org/10.1006/jabr.1994.1287}{10.1006/jabr.1994.1287}.

\bibitem{OpolkaLifting}
H. Opolka,
Lifting problems in group cohomology and applications,
\emph{J. Math. Sci. (New York)} \textbf{106} (2001), no.~4, 3222--3237.
DOI: \href{https://doi.org/10.1023/A:1011343006889}{10.1023/A:1011343006889}.

\bibitem{OstrikDouble}
V. Ostrik,
Module categories over the Drinfeld double of a finite group,
\emph{Int. Math. Res. Not.} 2003, no.~27, 1507--1520.
DOI: \href{https://doi.org/10.1155/S1073792803205079}{10.1155/S1073792803205079}.

\bibitem{RobbinsSharpeVandermeulen}
D.~G. Robbins, E. Sharpe, and T. Vandermeulen,
Anomalies, extensions, and orbifolds,
\emph{Phys. Rev. D} \textbf{104} (2021), 085009.
DOI: \href{https://doi.org/10.1103/PhysRevD.104.085009}
{10.1103/PhysRevD.104.085009}.
arXiv version: \url{https://arxiv.org/abs/2106.00693v1}; the section
locators refer to this version.

\bibitem{RSVDecomposition}
D.~G. Robbins, E. Sharpe, and T. Vandermeulen,
Anomaly resolution via decomposition,
\emph{Internat. J. Modern Phys.~A} \textbf{36} (2021), no.~29, 2150220.
DOI: \href{https://doi.org/10.1142/S0217751X21502201}{10.1142/S0217751X21502201}.
arXiv version: \url{https://arxiv.org/abs/2107.13552v2}; equation~(3.1)
refers to this version.

\bibitem{Rump}
W. Rump,
Braces, radical rings, and the quantum Yang--Baxter equation,
\emph{J. Algebra} \textbf{307} (2007), no.~1, 153--170.
DOI: \href{https://doi.org/10.1016/j.jalgebra.2006.03.040}
{10.1016/j.jalgebra.2006.03.040}.

\bibitem{SawinWood}
W. Sawin and M.~M. Wood,
Distributions of unramified extensions of global fields,
preprint, arXiv:2602.21032v2 (2026).
DOI: \href{https://doi.org/10.48550/arXiv.2602.21032}{10.48550/arXiv.2602.21032}.
\url{https://arxiv.org/abs/2602.21032v2}; Lemma~6.4 and Remark~6.5 refer to
this version.

\bibitem{Tachikawa}
Y. Tachikawa,
On gauging finite subgroups,
\emph{SciPost Phys.} \textbf{8} (2020), no.~1, 015.
DOI: \href{https://doi.org/10.21468/SciPostPhys.8.1.015}{10.21468/SciPostPhys.8.1.015}.
arXiv version: \url{https://arxiv.org/abs/1712.09542v3}; \S2.7 refers to
this version.

\bibitem{ThorngrenWang}
R. Thorngren and Y. Wang,
Fusion category symmetry. Part~I. Anomaly in-flow and gapped phases,
\emph{J. High Energy Phys.} \textbf{2024}, no.~4, 132.
DOI: \href{https://doi.org/10.1007/JHEP04(2024)132}{10.1007/JHEP04(2024)132}.
arXiv version: \url{https://arxiv.org/abs/1912.02817v1}; Theorem~3 refers to
this version.

\bibitem{VandermeulenPerspectives}
T. Vandermeulen,
Perspectives on anomaly resolution,
\emph{J. High Energy Phys.} \textbf{2023}, no.~7, 183.
DOI: \href{https://doi.org/10.1007/JHEP07(2023)183}{10.1007/JHEP07(2023)183}.
arXiv version: \url{https://arxiv.org/abs/2303.07360v2}; \S1.4,
equations (1.12)--(1.13) and footnote~5 refer to this version.

\bibitem{WanWangFermionic}
Z. Wan and J. Wang,
Anomalous \((3+1)\)d fermionic topological quantum field theories via
symmetry extension,
preprint, arXiv:2512.25038v1 (2025).
DOI: \href{https://doi.org/10.48550/arXiv.2512.25038}{10.48550/arXiv.2512.25038}.
\url{https://arxiv.org/abs/2512.25038v1}.

\bibitem{WangWenWitten}
J. Wang, X.-G. Wen, and E. Witten,
Symmetric gapped interfaces of SPT and SET states: systematic constructions,
\emph{Phys. Rev. X} \textbf{8} (2018), 031048.
DOI: \href{https://doi.org/10.1103/PhysRevX.8.031048}
{10.1103/PhysRevX.8.031048}.
arXiv version: \url{https://arxiv.org/abs/1705.06728v3}; \S5.1 and
Appendix~D refer to this version.

\bibitem{WangYou}
J. Wang and Y.-Z. You,
Symmetric mass generation,
\emph{Symmetry} \textbf{14} (2022), no.~7, 1475.
DOI: \href{https://doi.org/10.3390/sym14071475}{10.3390/sym14071475}.
arXiv version: \url{https://arxiv.org/abs/2204.14271v1}; \S IV.D.2 refers to
this version.

\end{thebibliography}
\end{document}